\documentclass[11pt,reqno,twoside]{amsart}

\usepackage[letterpaper,textwidth=6.12in,textheight=9.03in,headheight=14pt,headsep=17pt,centering]{geometry}
\usepackage{mathtools,amssymb,booktabs,array,adjustbox}
\newcommand{\STF}{\operatorname{STF}}

\newcommand{\op}{\mathrm{op}}

\newcommand{\piece}[1]{\par\medskip\noindent\textit{#1.}\enspace}
\newcommand{\ind}{\mathbf1}
\usepackage[unicode,hidelinks,bookmarksnumbered]{hyperref}
\hypersetup{pdfauthor={Shihao Shao},pdftitle={Central sections, polarity, and the fifth problem of Busemann and Petty},pdfsubject={Convex geometry and spherical harmonic analysis}}
\newtheorem{theorem}{Theorem}[section]
\newtheorem{lemma}[theorem]{Lemma}
\newtheorem{proposition}[theorem]{Proposition}
\newtheorem{corollary}[theorem]{Corollary}
\theoremstyle{definition}
\newtheorem{test}[theorem]{Finite test}
\numberwithin{equation}{section}
\newcommand{\E}{\mathbb E}\newcommand{\R}{\mathbb R}
\newcommand{\F}{\mathcal R}\newcommand{\Id}{\mathrm{Id}}
\newcommand{\tr}{\operatorname{tr}}\newcommand{\Cov}{\operatorname{Cov}}
\newcommand{\Var}{\operatorname{Var}}\newcommand{\vol}{\operatorname{vol}}
\newcommand{\HS}{\mathrm{HS}}\newcommand{\dd}{\,d}
\newcommand{\av}[1]{\langle #1\rangle}
\newcommand{\CC}{\mathcal C}\newcommand{\Kc}{\mathcal K}
\newcommand{\fn}[1]{\texttt{\detokenize{#1}}}
\newcommand{\term}[1]{\par\smallskip\noindent\textit{#1.}\enspace}
\newcommand{\PP}{\mathcal P}\newcommand{\cof}{\operatorname{cof}}
\newcommand{\ds}{\,d\sigma}

\newcommand{\nr}[1]{\lVert #1\rVert_2}

\allowdisplaybreaks[2]
\title[Central sections and polarity]{Central sections, polarity, and the fifth problem\\ of Busemann and Petty}
\author{Shihao Shao}
\email{shihao.shao@ntu.edu.sg, shaoshihao@pku.edu.cn}
\address{College of Computing and Data Science,
Nanyang Technological University, Singapore}
\begin{document}
\begin{abstract}
We resolve the fifth conjecture of Busemann and Petty in every dimension $n\ge3$. A convex body containing the origin in its interior is a centered ellipsoid if and only if the product of its support function and its central section function is constant. The equation compares equatorial averaging with polarity. For $n\ge6$ we obtain a local stability estimate in terms of the oscillation of this product by combining two signed spherical multipliers. In dimension three we relate curvature measures of a polar pair to concentration in degree six. In intermediate dimensions we compare joint harmonic moments in two linear positions. In high dimensions Gaussian transport and a polar volume estimate give opposing bounds for the same volume deficit. The comparison is uniform for $n\ge248$. We use rigorous interval arithmetic to verify the remaining inequalities. The verification code is provided separately.
\end{abstract}
\maketitle
\section{Introduction}\label{intro}

Let $K$ be a convex body in $\R^n$ containing the origin in its interior. For $u\in S^{n-1}$ take the section $K\cap u^\perp$ as the base of a cone and any point maximizing $x\cdot u$ on $K$ as its vertex. Its volume is
$h_K(u)\vol_{n-1}(K\cap u^\perp)/n$. For a ball centered at the origin this volume is independent of $u$. The same holds for every centered ellipsoid since an invertible linear map multiplies all the cone volumes by the same factor. In 1956 Busemann and Petty \cite[Problem 5]{BP} asked for the converse in the origin-symmetric case.

\begin{theorem}\label{mainthm}
Let $n\ge3$ and let $K\subset\R^n$ be a convex body with $0\in\operatorname{int}K$. If
\begin{equation*}
 u\longmapsto h_K(u)\,\vol_{n-1}(K\cap u^\perp)
\end{equation*}
is constant on $S^{n-1}$, then $K$ is an ellipsoid centered at the origin.
\end{theorem}

The section volume is positive and unchanged when $u$ is replaced by $-u$. Constancy therefore makes $h_K$ even, which implies $K=-K$. We use this symmetry from now on.

We use normalized surface measure $\sigma$ and write $\av{\cdot}$ for integration against it. Let $h=h_K$, $\rho=\rho_K$ be the support and radial functions, respectively. Thus $h(u)=\max_{v\in K}u\cdot v$ and $\rho(u)=\max\{s:su\in K\}$. Put $m=n-1$ and let $\kappa_j$ be the volume of the $j$-dimensional unit ball. The Funk transform $\F$ averages over the equator perpendicular to its argument, with probability measure. By polar coordinates the equation becomes
\begin{equation}\label{main}
 h(u)\,\frac{\vol_m(K\cap u^\perp)}{\kappa_m}
     = h(u)\F(\rho^m)(u)=c .
\end{equation}

\subsection{Polarity and the intersection body}
Let $K^\circ=\{v:h_K(v)\le1\}$, with $h_K$ extended by homogeneity. In Lutwak's notation \cite{Lutwak}, the intersection body $IK$ has radial function $\vol_m(K\cap u^\perp)$. Thus \eqref{main} reads
\begin{equation*}
                        IK=\kappa_m c K^\circ .
\end{equation*}
Busemann's convexity theorem \cite{Bu} makes $I$ an operation on origin-symmetric convex bodies. His intersection inequality \cite{Bu53} bounds the volume of $IK$ by that for a ball of the same volume as $K$. The equation above specifies the full radial function of $IK$. In particular, it couples the section in direction $u$ to the supporting hyperplane with that same normal.

The restriction $n\ge3$ is necessary. In the plane, if $R$ denotes a quarter turn, then $IK=2RK$. The equation $RK\propto K^\circ$ characterizes Radon curves \cite[Corollary 1]{Martini}. A regular hexagon centered at the origin is an example, since its polar is a scaled copy rotated by $\pi/6$ and the hexagon is invariant under rotation by $\pi/3$.

The fifth problem concerns one body. The first problem in \cite{BP} compares sections of two bodies and asks for a volume comparison. For that question see \cite{Gardner3,GKS,Zhang} and the accounts in \cite[Chapter 8]{Gardner} and \cite{Koldobsky}. Its extension to sections of higher codimension is studied in \cite{BZ}. The dimensional distinction in the first problem does not enter our argument.

\subsection{Local rigidity and iteration}
Alfonseca, Nazarov, Ryabogin and Yaskin \cite{ANRY} proved the fifth and eighth conjectures in a Banach--Mazur neighborhood of the ball. For the fifth problem, the linearization explains the role of their normalization. At $\rho=1$ a smooth radial variation $g$ induces the same first variation of the support function. Modulo constants, the derivative of the left side of \eqref{main} is $g+m\F g$. By \eqref{funk} its kernel on even functions of mean zero consists precisely of the trace-free quadratics. These are the infinitesimal volume-preserving deformations of the ball through ellipsoids. We use explicit local estimates in the parameters of the global inequalities.

Iteration gives another rigidity criterion. Fish, Nazarov, Ryabogin and Zvavitch \cite{FNRZ} proved local attraction to the ball for the intersection body operator modulo linear maps. Milman, Shabelman and Yehudayoff \cite[Theorem 1.1]{MSY} proved that $I^2K$ is a dilate of $K$ precisely for centered ellipsoids. If the section equation were known for $K^\circ$ as well, homogeneity would give $I^2K\propto I(K^\circ)\propto K$. To work with the single equation on $K$, we use pointwise and differential inequalities between the support and radial functions of $K^\circ$.

\subsection{A quantitative form near the ball}
Polarity determines $1/h$ by a supporting hyperplane, while the section function averages a power of $\rho$ over an equator. We measure the discrepancy between these operations before imposing \eqref{main}. Write $\operatorname{osc} b=\max b-\min b$. For this comparison put $K$ in the position
\begin{equation}\label{stabnorm}
 (n+2)\Cov(\mathrm{Unif}\,K)=s^2\Id,\qquad f=\rho^m,\qquad \av f=1 .
\end{equation}
This fixes the linear image up to orthogonal transformations.

\begin{theorem}[Local stability]\label{obstruction}
Let $n\ge6$. If $K=-K$ satisfies \eqref{stabnorm} and $\|f-1\|_\infty\le1/8$, then
\begin{equation}\label{stable}
 \int_{S^{n-1}}(f-1)^2\ds\le n(n-1)\operatorname{osc}(h\F f).
\end{equation}
\end{theorem}

The proof in Section~\ref{weaksec} uses no finite certificates and requires no regularity of the boundary. It tests the discrepancy twice, once against $f-1$ and once by integration by parts. Keeping both multipliers on each harmonic space gives the stated constant. In particular a solution in this neighborhood is the unit ball in position \eqref{stabnorm}.

\subsection{The degree-six obstruction in dimension three}
Normalize $\av{\rho^m}=1$. The support of $K^\circ$ is $x=1/\rho$ and its radial function is $y=1/h$. Thus
\begin{equation*}
       x=(1+X)^{-1/m},\qquad y=(1+\F X)/c,\qquad X=\rho^m-1 .
\end{equation*}
The inequality $x\ge y$ compares a pointwise nonlinear operation with a linear averaging operator. It has a differential counterpart
\begin{equation*}
              \nabla x\cdot\nabla y\ge y(x-y).
\end{equation*}
The signs of the Funk multipliers enter through this gradient inequality. In dimension three, after allowing for degree two, the largest negative multiplier in absolute value is $5/16$ in degree six. We first show that any nonspherical solution in covariance position would have to put more than $68\%$ of the energy of $X$ in that degree.

To exclude this concentration, we retain \emph{both} nonlinear remainders
\begin{equation*}
 U=x-1+X/2,\qquad T=h-2b+b^2 y=(h-b)^2/h .
\end{equation*}
The parameter $b$ is chosen separately on each interval for $c$. For each positive even degree $j$, the four projections of $x,y,h,\rho^2$ are linear combinations of just $X_j,U_j,T_j$. In particular the gradient pairing of $U$ and $T$ can be used without estimating its magnitude by Cauchy's inequality. The complementary information comes from a change of variables between the normal and radial parametrizations of the two boundaries. On a two-dimensional tangent plane this change of variables exchanges a curvature matrix with its cofactor. The resulting inequalities retain both components even when the two principal radii differ greatly.

\subsection{Two linear positions and the entropy comparison}
Let $I$ and $A$ denote the spherical averages of $\rho^{n-1}$ and $\rho^n$ respectively. The ratio $c/A$ is invariant under linear changes of coordinates. With $I=1$, one can arrange for the degree-two term of either $\rho^{n+2}$ or $\rho^{n-1}$ to vanish. In the covariance position the variance of a one-dimensional marginal is independent of direction. The section equation specifies the product of its height at zero and its support radius. A comparison with densities whose $(n-1)$st roots are piecewise affine then controls the entire support function. In the second position the degree-two term disappears from the equation for $\F f$, where $f=\rho^{n-1}/I$. Choosing the second position by maximization orders the two values of $c$. The proof in intermediate dimensions exploits this order. In Section~\ref{direction} we keep several radial powers in a single quadratic form. Theorem~\ref{introgap} gives an explicit lower bound on the remainder in the corresponding fourth moment inequality, including its off-diagonal entries.

Maximizing $I/A^{m/n}$ controls the angular entropy $H_f=\av{f\log f}$. Of the two deficits $a,p$ defined in \eqref{deficits}, the first measures the loss in log volume at fixed covariance and vanishes precisely for ellipsoids. At the maximizer $H_f\le a$. Dissipation of $H_f$ under spherical heat flow bounds several angular moments at once. The Funk multipliers then give estimates for the spherical derivatives of $\F f$.

For $a>0$, Gaussian transport gives a lower bound on $p/a$. The proof uses the mean position and transport identity of Kipp and Milman \cite{KM} and the quadratic variance bound of Letwin \cite{Letwin}. In the other direction, the section equation identifies $p$ with the support deficit of the polar of the body of radial function $\F f$. A change of variables on a parallel body bounds this deficit in terms of the spherical Hessian of $\F f$ and the difference between support and radius. The two bounds contradict one another directly for $n\ge116$. For $90\le n\le115$ we retain a common error term in the transport and radial estimates and use positive semidefinite matrices of mixed contractions.

\subsection{Organization and computational content}
Parts I and III use two linear positions. Part II develops the transport and volume estimates for Parts III and IV.
\begin{center}
\begin{tabular}{@{}lll@{}}\toprule
Dimension & Sections & Final comparison\\\midrule
$3$ & \ref{local3}--\ref{verification} & Two reciprocal remainders\\
$4,5$ & \ref{positions-sec}--\ref{records}, \ref{verification} & Differential and spectral inequalities\\
$6$--$25$ & \ref{box}--\ref{direction} & Comparison in two positions\\
$26$--$89$ & \ref{medium}--\ref{angularcost} & Joint bounds on directional moments\\
$90$--$115$ & \ref{positionbounds}--\ref{jointfinish} & Joint matrices and transport\\
$116$--$247$ & \ref{positionbounds}--\ref{directfinish} & Direct bounds on $p/a$\\
$\ge248$ & \ref{positionbounds}--\ref{directfinish} & A dimension-uniform bound\\\bottomrule
\end{tabular}
\end{center}
The finite inequalities are part of the proof. Section~\ref{reproduce} describes their verification and the accompanying data. The numerical optimizer supplies candidate multipliers. The residual estimate \eqref{residual} certifies an upper bound without assuming exact attainment or strict feasibility.

\subsection{Notation and changes of scale}
We distinguish the scalar $I=\av{\rho^{n-1}}$ from the intersection body $IK$. We use $\Pi_j$ for the projection onto spherical harmonics of degree $j$.
In Parts I and III we take $I=1$. Part IV uses $\tr C_K=n$, denotes the ratio $c/I$ by $c$ and divides the eigenvalues of $-\Delta_S$ by $n$. Section~\ref{jointfinish} normalizes moments by the deficit $a$ in \eqref{deficits}.
\medskip\centerline{\scshape Principal notation}
\begin{center}\small
\begin{tabular}{@{}ll@{\qquad}ll@{}}\toprule
Symbol&Definition&Symbol&Definition\\\midrule
$A$&$|K|/\kappa_n=\av{\rho^n}$&$C_K$&$(n+2)\Cov(\mathrm{Unif}\,K)$\\
$f$&$\rho^{n-1}/I$&$H_f$&$\av{f\log f}$\\
$z$&$\F f$&$W_j$&$\|\Delta_S\Pi_j z\|_2^2$\\
$\CC$&$Ih_Kz/A$&$J$&Body of radial function $z$\\\bottomrule
\end{tabular}
\end{center}
\medskip
The local estimate and the fourth moment inequality can be read separately. For the former one needs the position in \eqref{stabnorm} and the contact inequality in Lemma~\ref{weak}. For the latter one needs the quadratic variance bound \eqref{letwin} and the power kernels of Section~\ref{direction}. The proof of Theorem~\ref{mainthm} only needs nonnegativity of the fourth moment remainder. Neither quantitative refinement enters a numerical threshold.
\clearpage
\tableofcontents
\clearpage
\part{Central sections and rigidity in dimensions three through five}

\section{Affine normalizations}\label{positions-sec}
For $T\in GL(n)$, set $v=T^\top u/|T^\top u|$. The support at $u$ of $TK$ is $|T^\top u|h(v)$, and the tangential Jacobian from $v^\perp$ to $u^\perp$ is $|\det T|/|T^\top u|$. Thus both $c$ in \eqref{main} and $A$ acquire the factor $|\det T|$. In particular $\CC=c/A$ is invariant. We always have $hz=c/I$.
\begin{lemma}[Two positions]\label{positions}
There is an image with $C_K=s^2\Id$ and $I=1$. In this position, with $g=\rho^{n+2}$,
\begin{equation}\label{cov}
 \Pi_2g=0,\qquad \av g=As^2,\qquad 1\le A\le s,
 \qquad c^n\ge A\av{z^n}\ge A .
\end{equation}
There is also a position with $I=1$ and $\Pi_2 f=0$ whose value of $c$ does not exceed its value at the first position.
\end{lemma}
\begin{proof}
Whiten the covariance and rescale. Polar integration gives
$C_K=n\av{g uu^\top}/A$, and degree two consists of the trace-free quadratic forms. Under $f\,d\sigma$, the first and third moments of $\rho$ are $A$ and $As^2$. Jensen twice proves the bounds on $A$. Since $\rho_{K^\circ}=1/h=z/c$ when $I=1$, the last assertion in \eqref{cov} follows from the Blaschke--Santal\'o inequality \cite{MP} and $\av z=1$.
For the second position maximize $I(TK)=\av{\rho^m/|Tu|}$ over $|\det T|=1$, using the spherical change of variables. Along an escaping sequence the largest singular value diverges after passing to a subsequence with convergent right singular vector. Then $|Tu|^{-1}\to0$ almost everywhere and $\av{|Tu|^{-n}}=1$, hence the integral tends to zero. A maximizer exists. Differentiate at it along $\exp(tB)$ with $B$ symmetric and trace free. This gives $\av{f u^\top Bu}=0$. Dividing lengths by the maximizing value of $I$ raised to $1/m$ gives the comparison of $c$.
\end{proof}
We use two scale-free quantities
\begin{equation}\label{deficits}
 a(K)=\tfrac12\log\det C_K-\log A,\qquad
 p(K)=\tfrac n2\log\av{h^2}-\log A .
\end{equation}
Here $a$ is affine invariant and $p$ depends on the linear position. In covariance position $a=n\log s-\log A$. By comparing the second moment of $C_K^{-1/2}K$ with the ball of the same volume, $a\ge0$ with equality only for an ellipsoid. Indeed the ball minimizes this moment by moving any mass outside its radius to the unfilled interior.
\begin{lemma}[Entropy and scale]\label{scales}
At a maximizer of $I/A^{m/n}$ over any family of linear images containing a whitened image,
\begin{equation*}
 H_f:=\av{f\log f}\le m\log A-n\log I\le a(K).
\end{equation*}
If additionally $\tr C_K=n$, then, with $D=-\log A$ and $\delta=-\tfrac12\log\det C_K$,
\begin{equation*}
 0\le\delta\le D,\qquad a=D-\delta,\qquad
 \av{\rho^{n+2}}=A,\qquad A\le I,\qquad D-n\log(I/A)\le a .
\end{equation*}
\end{lemma}
\begin{proof}
Jensen under $f\,d\sigma$ gives the first inequality. For $C_K=\Id$ the trace identity gives $\av{\rho^{n+2}}=A$. Jensen under $f\,d\sigma$ then gives $(A/I)^3\le A/I$. Thus $I/A^{m/n}\ge A^{1/n}=e^{-a/n}$ there. Compare at the maximizer. Finally use the arithmetic--geometric mean on the eigenvalues, the same trace argument and $m=n-1$.
\end{proof}
\section{Weak differential inequalities and the Funk spectrum}\label{weaksec}
For the rest of Part I set $I=1$. Define
\begin{equation*}
 x=\rho^{-1}=h_{K^\circ},\quad w=cx-z,\quad X=f-1,\quad d=z-1,
 \quad t=\Delta z,\quad Y=\Pi_2f,\quad V=\av{X^2}.
\end{equation*}
Write $V_j=\|\Pi_j X\|_2^2$ for each positive even degree $j$. The Laplacian is nonpositive. Gradients are spherical. The letters $x,d,t,Y$ will also denote independent scalar arguments of quadratic polynomials.
\begin{lemma}\label{weak}
If $L\le h,\rho\le H$, then almost everywhere, with the last inequality understood in distributions,
\begin{equation}\label{weakpair}
 w\ge0,\quad c\nabla x\cdot\nabla z\ge zw,\quad
 |\nabla x|^2\le L^{-2}-x^2,\quad t\le (m-2+2H^2x^2)z .
\end{equation}
We have $\av{Xt}\ge0$ in the weak pairing. If $n\ge4$ then $t\in L^2$.
\end{lemma}
\begin{proof}
The support and radial functions are positive and Lipschitz. We use the support-point formula for convex bodies \cite{Schneider}. At common differentiability points the support points $xu+\nabla x$ and $hu+\nabla h$ have scalar product at most one. Substitute $h=c/z$ and use $h\ge\rho$. Their norms are bounded by $L^{-1}$ and $H$. For either support function $b$, $\Delta b+mb$ is a positive distribution, hence a measure, by convexity of its homogeneous extension. It acts on Lipschitz functions by weak integration by parts, by positive rotation smoothing and convergence uniformly and in $H^1$. Test the inequality for $h$ with $ch^{-2}$ times any nonnegative smooth function. This gives $\Delta z\le(m+2|\nabla h|^2/h^2)z$ in distributions, hence the stated bound.
For even $j$ put $\lambda_j=j(j+n-2)$. The equatorial transform is taken with probability measure, as in the spherical Radon transform of \cite{Funk,Rubin}. Applying the Funk--Hecke formula and evaluating the normalized Gegenbauer recurrence at zero \cite[Chapter 1]{DX} gives
\begin{equation}\label{funk}
 r_0=1,\qquad r_{j+2}=-\frac{j+1}{j+n-1}r_j,\qquad t_j=-\lambda_j r_j .
\end{equation}
These are the multipliers for $\F$ and $\Delta\F$. For $n\ge4$ and $j\ge2$ one has $|r_j|\le1/(j+1)$ by comparison with $n=4$. Thus $\lambda_j r_j^2$ is bounded for each fixed $n$. Since $f\in H^1$, $t\in L^2$. In all dimensions $n\ge3$ one has $\av{Xt}=m\av{x^{-n}\nabla x\cdot\nabla z}\ge0$.
\end{proof}
\subsection{Proof of local stability}
\begin{proof}[Proof of Theorem~\ref{obstruction}]
Write $l=\min\rho$ and $u_*=\max\rho$, so $l\le h\le u_*$. For this proof only, drop \eqref{main}. For $K=-K$ satisfying
\eqref{stabnorm}, the moment identities for $g$ and the inequality $A\ge1$
still hold. Set
\begin{equation*}
 z=\F f,\qquad c_*=\av{1/h}^{-1},\qquad
 y=c_*/h,\qquad E=y-z,\qquad w_*=c_*x-y .
\end{equation*}
Then $c_*\ge A^{1/n}\ge1$ by the polar volume inequality and Jensen.
Write $\delta=\operatorname{osc}(hz)$. Since
$c_*=\av{hz/h}/\av{1/h}$, it lies between the extreme values of $hz$.
Thus $\operatorname{osc} E\le\delta/l$ by $E=(c_*-hz)/h$.
The contact argument in Lemma~\ref{weak} gives
$w_*\ge0$ and $c_*\nabla x\cdot\nabla y\ge y w_*$.

Write $V_j=\|\Pi_jX\|_2^2$ for $j>0$ and $V=\sum V_j$. We may assume $V>0$. To bound $V_2$,
consider the function $G(f)=mf^{1+3/m}/(m+3)$. Its derivative is $\rho^3$.
With $L=(l^3+u_*^3)/2$ we have
\begin{equation*}
 |G(f)-G(1)-LX|\le \tfrac12(u_*^3-l^3)|X|.
\end{equation*}
Project onto degree two and use $\Pi_2 G(f)=0$. Consequently
\begin{equation}\label{secondshare}
 \frac{V_2}{V}\le\left(\frac{u_*^3-l^3}{u_*^3+l^3}\right)^2.
\end{equation}
This is the only degree at which we use covariance.

The derivative of $f^{-1/m}$ is $-\rho^{-n}/m$.
Pair $c_* x=z+E+w_*$ with $X$. Since $X$ is centered, subtract
the midpoint of the range of $E$ in its pairing. We obtain
\begin{equation}\label{firstpair}
 c_*u_*^{-n}V\le -m\av{Xz}+
       \frac m2\sqrt V\operatorname{osc} E+m(1-l^m)\av{w_*}.
\end{equation}
Put $B=u_*(1-l^m)/l^n$. To control the
last term, use weak integration by parts and $y/c_*\ge1/u_*$ to get
\begin{equation}\label{secondpair}
 \frac{m l^n}{u_*}\av{w_*}
 \le m\av{\rho^n\nabla x\cdot\nabla y}
 =\av{X\Delta z}+\av{E\Delta f}.
\end{equation}
Here the last expression is the action of a measure. Indeed, in the
sense of distributions,
\begin{equation*}
 \Delta f=-m\rho^n(\Delta x+mx)+m^2 f+
                    mn\rho^{n+1}|\nabla x|^2 .
\end{equation*}
This follows by testing the measure $\Delta x+mx$ against the product
of a smooth function and $\rho^n$. The measure $\Delta x+mx$ is nonnegative, and
$|\nabla x|^2\le l^{-2}-x^2$. Thus the positive part of $\Delta f$ has
mass at most $mn(u_*/l)^2\av f=mn(u_*/l)^2$. Since $\av{\Delta f}=0$, $\av{E\Delta f}\le mn(u_*/l)^2\operatorname{osc} E$.
In this estimate the defect enters only through its oscillation.

Since $c_*\ge1$, combining \eqref{firstpair} and \eqref{secondpair} gives
\begin{equation}\label{stabcombined}
 u_*^{-n}V\le\sum_{j>0}-(m+B\lambda_j)r_j V_j
 +\left(\tfrac m2\sqrt V+mnB(u_*/l)^2\right)\delta/l .
\end{equation}
The summation runs over even degrees. The positive coefficients occur in degrees $2,6,10,\ldots$. By \eqref{funk},
\begin{equation*}
 \frac{|\lambda_{j+2}r_{j+2}|}{|\lambda_jr_j|}
 =\frac{(j+2)(j+n)(j+1)}{j(j+n-2)(j+n-1)}.
\end{equation*}
For $n\ge7$ this ratio is at most one. It decreases with $n$, and at $n=7$ the denominator exceeds the numerator by $j^2+7j-14$. Hence $|\lambda_jr_j|\le 2n/(n-1)\le 7/3$. At $n=6$ we have $|\lambda_jr_j|=3j(j+4)/((j+1)(j+3))<3$, with value $20/7$ at $j=6$.

As $7/8\le l^m\le u_*^m\le9/8$ and $m\ge5$, taking fifth powers gives
\begin{gather*}
 u_*^{-n}\ge(8/9)^{6/5}>13/15,\qquad 1/l<103/100,\\
 u_*/l\le(9/7)^{1/5}<20/19,\qquad
 B\le\frac{(9/8)^{1/5}}{8(7/8)^{6/5}}<\frac{151}{1000}.
\end{gather*}
In particular \eqref{secondshare} gives $V_2\le V/144$. In degree two the coefficient in \eqref{stabcombined} is bounded by $1+3B$. In degree six it is at most $5/21+20B/7$, since $m|r_6|=15/((n+1)(n+3))$. This last bound holds on every remaining positive degree. Indeed, $m|r_j|$ decreases with $j$, and for $n=6$, $j\ge10$, one can use $15/143+3B\le 5/21+20B/7$.
With $b=151/1000$ and $\sqrt V\le1/8$, we obtain
\begin{equation*}
 \left(\frac{13}{15}-\frac5{21}-\frac{20b}{7}-\frac{1+3b}{144}\right)V
 \le \frac{103}{100}\left(\frac1{96}+b\left(\frac{20}{19}\right)^2\right)mn\delta .
\end{equation*}
The coefficient on the left exceeds $187/1000$ and the one on the right is less than $184/1000$. This proves \eqref{stable}.
\end{proof}

\section{A common local rigidity test}\label{local}
The general criterion applies in either position. For the examples below take covariance position. In this section $n=4,5$ unless otherwise indicated. We first derive a test in arbitrary $n\ge4$, then give two ways of securing its hypotheses.
\begin{proposition}\label{contract}
Suppose $L<1<H$, $L\le\rho,h\le H$, $\|t\|_2\le T\sqrt V$, and $\|Y\|_2^2\le\delta_2 V$. Write
\begin{align*}
 D_m(v)&=(v+\cdots+v^m)^{-1},&
 P_m(v)&=\int_1^v(1-u^m)_+u^{-2}\dd u,\\
 A_0&=D_m(H),& J&=-P_m(L)/(1-L^m),\\
 \ell&=(D_m(L)-A_0)/J,&
 \Gamma&=|r_6|+(|r_2|-|r_6|)\delta_2 .
\end{align*}
If $\Gamma+H^2JT^2/(4\ell)<A_0$, the body is a ball.
\end{proposition}
\begin{proof}
If $V=0$ there is nothing to prove. Otherwise set $P=P_m(\rho)$. We have $1-x=D_m(\rho)X$ and
\begin{equation}\label{primitive}
 P^2\le JXP,\qquad X(1-x)\ge A_0X^2+\ell XP .
\end{equation}
For $L\le v<1$, the ratio $P_m(v)/(v^m-1)$ is the average of the decreasing function $(1-u^m)/(mu^{m+1})$ with weight $mu^{m-1}$ on $[v,1]$. It is at most $J$. The quotient $[1-1/v-A_0(v^m-1)]/P_m(v)$ is the average of $(1-mA_0u^{m+1})/(1-u^m)$ with weight $(1-u^m)/u^2$. Its integrand has derivative of sign $1-A_0u(m+1-u^m)>0$ since $A_0<1/m$. The minimum average is at $L$, equal to $\ell$. Multiply by $XP\ge0$. For $v\ge1$ use monotonicity of $D_m$.
By \eqref{funk}, $\av{Xd}\ge-\Gamma V$. As $\nabla P=-(1-f)_+\nabla x$, \eqref{weakpair} gives
\begin{equation*}
 c\av{X(1-x)}+\av{Xd}=-\av{Xw}
 \le\av{(1-f)_+w}\le H\av{Pt}.
\end{equation*}
Since $c\ge1$, \eqref{primitive} and completion of the square give
$ (A_0-\Gamma)V\le H\av{Pt}-\ell\|P\|_2^2/J\le H^2J\|t\|_2^2/(4\ell)$.
\end{proof}
\term{The degree-two term}
Put $p_0=(n+2)/m$, $d_2=m(n+2)/2$ and $a_g=g-1-p_0X$. Since $1<p_0\le2$, the tangent at one to $f^{p_0-1}$ shows
$0\le a_g\le(p_0-1)X^2$. The $L^2$ norm of a row of the reproducing kernel of degree two is $\sqrt{d_2}$ by rotational invariance and its trace. Consequently
\begin{equation}\label{two}
 \|Y\|_2^2=p_0^{-2}\|\Pi_2a_g\|_2^2
 \le d_2p_0^{-2}\av{a_g}^2\le d_2(1-1/p_0)^2V^2 .
\end{equation}
\term{Gradient control}
Test $\Delta x+mx\ge0$ by $w$ and use $w\le H\nabla x\cdot\nabla z$. With $U=\av{|\nabla f|^2}$ this yields
\begin{align}
 c\av{|\nabla x|^2}&\le(1+mH/L)\av{(1-x)t},\nonumber\\
 U&\le K(L,H)\sqrt V\|t\|_2,\qquad
 K(L,H)=m^2H^{2n}(1+mH/L)D_m(L). \label{grad}
\end{align}
\subsection{Dimension four}
Assume $V\le10^{-6}$ and $.84\le\rho,h\le1.22$. We will derive precisely these bounds from the remaining parameter boxes. Here $|r_j|=1/(j+1)$, so $\|t\|_2^2\le U$. Fix any axis $e$ and write $\xi=u\cdot e=\cos\phi$,
\begin{equation*}
 U_j(\cos\phi)=\sin((j+1)\phi)/\sin\phi,\qquad a_j=\av{XU_j}.
\end{equation*}
The $U_j$ are orthonormal for $(2/\pi)\sin^2\phi\dd\phi$ and are the zonal harmonics with $U_j(1)=j+1$. In particular $a_0=0$ and $a_j^2\le V_j$. All sums over positive degrees in what follows are even. We obtain
\begin{equation}\label{axes}
 z(e)-1=\sum_{j\ge2}(-1)^{j/2}a_j,\qquad
 \F z(e)-1=\sum_{j\ge2}\frac{a_j}{j+1}.
\end{equation}
Indeed each tail of $\sum|a_j|$ is bounded by $\sqrt U$ times the square root of the corresponding tail of $\sum1/[j(j+2)]=1/4$. The series converge uniformly in the axis and represent the continuous transforms everywhere.
Thus $\|z-1\|_\infty\le \sqrt U/2\le K(L,H)/2000=:b$.
As $\min h=\min\rho\le1$, $1\le c\le1+b$. Enclose the updated radii in $[1/(1+b),(1+b)/(1-b)]$. The successive pairs and upper bounds are
\begin{equation*}
\begin{array}{c|rrrr}
 (L,H)&(.84,1.22)&(.947,1.118)&(.981,1.039)&(.991,1.019)\\ \hline
 K(L,H)<&110.659&37.047&17.684&14.506 .
\end{array}
\end{equation*}
In Proposition~\ref{contract} take the last pair, $T=K(L,H)$ and $\delta_2=9\cdot10^{-6}/4$ by \eqref{two}. The ratio of the left side of the contraction test to $A_0$ is less than $.638$.
\subsection{Dimension five}
Suppose $V\le1/25000$. For a fixed axis let $b=|u\cdot e|$ and $\Phi=b^{500}/\av{b^{500}}$. Write
\begin{equation*}
 M_i=\av{(1-b^2)^i}=\prod_{j=0}^{i-1}\frac{4+2j}{5+2j}.
\end{equation*}
Projection onto an equator gives $\F\Phi=(1-b^2)^{250}/M_{250}$, using preservation of the mean. Self-adjointness bounds $|\av{\Phi z}-1|$ by $\sqrt{V(M_{500}/M_{250}^2-1)}<.0173=:e_0$.
Along a longest axis, $h(u)\ge b\max\rho$. Hence by Cauchy
\begin{equation*}
 c/\max\rho\ge(1-e_0)/\sqrt{\av{\Phi b^{-2}}}
 =(1-e_0)\sqrt{499/503}>.978=:b_0.
\end{equation*}
Set $L=.954$. If $\min\rho/c\le L$, along a shortest axis the body $K/c$ lies inside the ball of radius $1/b_0$ cut by a slab of half-width $L$. The support of this intersection as a function of $y=b^2$ is
\begin{equation*}
 G(y)=\begin{cases}
 b_0^{-1},& y\le (b_0L)^2,\\
 L\sqrt{y}+\sqrt{(b_0^{-2}-L^2)(1-y)},& y>(b_0L)^2 .
 \end{cases}
\end{equation*}
It is concave since the derivatives agree at the join. Thus $\av{\Phi z}\ge1/G(501/505)>1+e_0$, a contradiction. This gives $\min\rho>L$ and $\max\rho<1/(b_0L)<1.073=:H$.
The ratio of successive $\lambda_jr_j^2$ is
$(j+2)(j+5)(j+1)^2/[j(j+3)(j+4)^2]<1$ for $j\ge2$.
Check $t_j^2\le23+.07\lambda_j$ through degree 80 and $\lambda_{80}r_{80}^2<.07$ by \eqref{funk}. Hence $\|t\|_2^2\le23V+.07U$. By \eqref{grad}, $T=6.9$ suffices since $T^2>23+.07K(L,H)T$. Now \eqref{two} gives $\delta_2=(18/7)/25000$. The ratio in Proposition~\ref{contract} is less than $.947$. Both local computations use only rational comparisons after squaring positive quantities.
\section{A finite exclusion criterion in covariance position}\label{tests}
For dimensions four and five we separate inequalities on support functions from polynomial tests on unrestricted real variables.
\subsection{Bounds from one-dimensional marginals}
For $Z$ uniform in $K$, divide $Z\cdot e$ by $h(e)$, and normalize its density to have value one at zero. On $[0,1]$ the resulting function $\varphi$ has concave nonincreasing $m$th root, by the Brunn--Minkowski inequality \cite{GardnerBM}. Its integral $Y_0=\kappa_n/(2\kappa_m\CC)$ follows from \eqref{main}. Put
\begin{align*}
 I_i(k)&=\int_0^1 v^i(1-kv)^m\dd v,\qquad I_0(k)=Y_0,\qquad
 b=(nY_0-1)/m,\\
 J_2&=b^3/3+(1-b)\left(\frac{b^2}{n}+
 \frac{2b(1-b)}{n(n+1)}+\frac{2(1-b)^2}{n(n+1)(n+2)}\right).
\end{align*}
Concavity puts $Y_0$ in $[1/n,1]$, so $k\in[0,1]$ is unique. Compare $\varphi^{1/m}$ with $1-kv$ and with $\min(1,(1-v)/(1-b))$, respectively. All three $m$th powers have equal integral. The first difference changes sign at most once from positive to negative by concavity and equality at zero. The second is nonpositive up to $b$, then concave with nonnegative right endpoint, so can only cross upwards. Degenerate endpoints follow by limits. Integration against $v^2$ gives
\begin{equation*}
 J_2/Y_0\le s^2/((n+2)h(e)^2)\le I_2/Y_0,\qquad
 l(k)^2=\frac{Y_0}{(n+2)I_2},\qquad H_0(k)^2=\frac{Y_0}{(n+2)J_2}.
\end{equation*}
Thus $s l(k)\le h,\rho\le s H_0(k)$. Each radius factor increases with $k$. Indeed in each comparison family the ratio of the larger-mass profile to the smaller-mass one is nondecreasing in $v$, so normalized second moments increase with mass.
For a nonball $\min\rho<1<s<\max\rho$ by the strict mean comparisons in \eqref{cov}. In particular $l(k)<1<H_0(k)$ and $s<1/l(k)$. The domain of a box is
\begin{equation*}
 k_0\le k\le k_1,\quad u\le s\le v,\quad c_0\le c\le c_1 .
\end{equation*}
Let $C_-,C_+$ enclose $\kappa_n/(2\kappa_m I_0(k))$ at the two endpoints. Set $c_-=\max(1,C_-,c_0)$, $c_+=\min(vC_+,c_1)$, $z_-=c_-/H$, $z_+=c_+/L$, where $L,H$ are outward bounds from $u l(k_0),v H_0(k_1)$. In a shortest-radius box also intersect $L$ with the specified lower constraint by taking the larger value. Empty intersections may be discarded.
\subsection{A differential upper bound}
Let $B\ge0$ and let $b,y,N,\eta,H_x$ be nonnegative continuous piecewise linear functions of $x$ on a grid containing $[1/H,1/L]$. Let $\psi$ be real piecewise linear on the same grid, also continuous. Put $A_x=m x^{-n}$. Require
\begin{equation}\label{matrix}
 \begin{pmatrix}
 cb+b'w+y'+H_x-BA_x^2 &(c\eta+b+\psi'-N'd)/2\\
 (c\eta+b+\psi'-N'd)/2&N
 \end{pmatrix}\succeq0 .
\end{equation}
Check both sides of each segment, both endpoints of $c$, and $z=z_-,cx$. Along either boundary the matrix is concave in $x$ in the positive semidefinite order, due to $-BA_x^2$. It is affine in $c$ along those boundaries and affine in $z$ between them. This proves \eqref{matrix} at every admissible point. On a knot level set $\nabla x=0$ almost everywhere, so either derivative can be used.
Set
\begin{equation*}
 \mathcal I=\eta zw-mx(bw+y)-H_x(L^{-2}-x^2)+(-\psi+Nd)t.
\end{equation*}
Testing $\Delta x+mx$ by $bw+y\ge0$ and integrating the $t$ term by parts gives
\begin{equation}\label{I}
 \av{\mathcal I}+BU\le0.
\end{equation}
Indeed the first test bounds $-m\av{x(bw+y)}$ above by
$\av{-(cb+b'w+y')|\nabla x|^2+b\nabla x\cdot\nabla z}$.
The last term contributes $\av{(\psi'-N'd)\nabla x\cdot\nabla z-N|\nabla z|^2}$. After \eqref{weakpair}, the integrand is bounded by the negative of \eqref{matrix} evaluated on $(\nabla x,-\nabla z)$.
\subsection{A spectral lower bound}
Here $A_s,D_s$ denote polynomial coefficients. With $K_2=d_2(v^3-1)/p_0^2$, set
\begin{align*}
 M_0={}&U_1(\rho^n-c/C_+)+U_2(c/C_--\rho^n)
       +W_1(g-u^2\rho^n)+W_2(v^2\rho^n-g),\\
 \mathcal Q={}&A_sX^2+RXd+T_sXt-D_s d^2+E_sdt-F_st^2-G_sY^2\\
 &+2Y(P_sX+Q_dd+W_st+J_s(g-1)+O_s)\\
 &+h_X X+h_d d+h_t t+M_0+Z K_2 a_g .
\end{align*}
Use nonnegative $U_i,W_i,Z,\tau,D_s,E_s,F_s$ and $\theta>0$. Only $J_s,O_s,h_X,h_d,h_t$ are interpolated affinely in $c$. Their contributions integrate to zero, including $\av{Yg}=0$ by covariance. We have $\av{M_0}\ge0$, $\av{a_g}\le v^3-1$, and $K_2\av{a_g}\ge\|Y\|_2^2$ by \eqref{two}. Consequently $\av{\mathcal Q}+BU\ge\sum q_j V_j$, where
\begin{align}
 q_j={}&A_s+Rr_j+(T_s-\tau)t_j-D_s r_j^2+E_s r_jt_j-F_s t_j^2+B\lambda_j\nonumber\\
 &+\mathbf1_{j=2}\big[-G_s+Z+2(P_s+Q_dr_2+W_st_2)\big].\label{q}
\end{align}
Here we dropped $\tau\av{Xt}\ge0$. Check $q_j>\theta$ through degree $160$. With $r=|r_{160}|$, $\lambda=\lambda_{160}$, let $M=1$ in dimension four and $M=\lambda r^2$ in dimension five. For every remaining even degree,
\begin{equation*}
 q_j\ge A_s-|R|r+\sigma\lambda_j,\qquad
 \sigma=B-F_s M-|T_s-\tau|r-D_s r^2/\lambda-E_s r^2 .
\end{equation*}
Check $\sigma\ge0$ and $A_s-|R|r+\sigma\lambda>\theta$. For the axial correction below require $\sigma>0$ and $A_s-|R|r\ge\theta$.
\subsection{Additional information in dimension four}\label{axial}
Use an axis $e$ such that $h(e)=\rho(e)=r_*=\min\rho$. In $e^\perp$ one has $K^\circ\cap e^\perp\subseteq (K\cap e^\perp)^\circ$. Applying Blaschke--Santal\'o there and Jensen gives $z(e)(\F z(e))^3\le z(e)\F(z^3)(e)\le c^3$. Therefore \eqref{axes} implies
\begin{equation}\label{twoaxes}
 \sum (-1)^{j/2}a_j=c/r_*-1,\qquad
 -\sum a_j/(j+1)\ge 1-(1+2c)r_*^{1/3}/3 .
\end{equation}
For integers $p,h'\ge0$ with $p+h'\le80$, put $W=\cos^{2p}\phi\sin^{2h'}\phi$, $P=\sin^2\phi\, W$ and set
\begin{equation*}
 M_j=\frac{\int_0^\pi PU_j\dd\phi}{\int_0^\pi P\dd\phi},\quad
 N_j=\frac{\int_0^\pi(D_*P-P'')U_j\dd\phi}{\int_0^\pi P\dd\phi},
 \quad D_*=3+12\frac{H^3(H^2/L^2-1)}{H^3-L^3}.
\end{equation*}
The following tests have finite support through $2(p+h')$,
\begin{equation}\label{circle}
 \sum M_j a_j\ge r_*^3-1,\qquad
 \sum N_j a_j\ge-D_*+(D_*-3)L^3\quad(p,h'\ge1).
\end{equation}
The first uses $f\ge r_*^3$. For the second, along any great circle through the axis $x''+x\ge0$ in measures and $(x')^2\le L^{-2}-x^2$. The weak product rule gives
$f''\le3f+12(f^{5/3}/L^2-f)\le D_* f-(D_*-3)L^3$ by the chord bound. Average over the meridians and test by $P$. Both $P$ and $P'$ vanish at the ends. The functions $P/\sin^2\phi$ and, for the second test, $P''/\sin^2\phi$ are polynomials in $\cos\phi$ of degree at most $2(p+h')$. The integrals are rational ratios by elementary trigonometric expansion.

The identity $\Pi_2 f^2=0$ and $U_2=4\xi^2-1$ give
\begin{equation*}
 a_2+\tfrac32 V=2\av{(1-\xi^2)X^2}
 \ge\tfrac12\sum_{i\ge0}(a_{2i}-a_{2i+2})^2 .
\end{equation*}
Indeed first apply conditional Jensen on each latitude, then use $2\xi U_j=U_{j+1}+U_{j-1}$, with $U_{-1}=0$ and $a_0=0$.
Take any nonnegative combination of \eqref{twoaxes} and \eqref{circle} and denote its right side by $G_0(c,r_*)$. Write $w_0,w_1$ for the two weights in \eqref{twoaxes}. For $q>0$ and $b_i=0$ for $i\ge12$, add $b_{i-1}-b_i+q\mathbf1_{i=1}$ to the coefficient of $a_{2i}$ for each $i\ge1$, obtaining $d^*_{2i}$. The change in twice the left side is bounded below by $-3qV-\sum b_i^2/q$ by completing squares.
Choose an affine $G_*(c)$ with
\begin{equation*}
 G_*(c)\le2G_0(c,r_*)-\sum b_i^2/q-
 \sum_{2\le j\le160}\frac{(d_j^*)^2}{q_j-\theta}
 -\frac{(w_0+w_1/163)^2}{324\sigma}.
\end{equation*}
One may minimize tangent lower bounds for $c/r_*,r_*^3,-r_*^{1/3}$ over the radius interval at each endpoint of $c$, then interpolate. The last cost uses $\sum_{j\ge162}1/\lambda_j=1/324$. Since $V_j\ge a_j^2$, completing squares degree by degree gives
\begin{equation}\label{gain}
 \av{\mathcal Q}+BU\ge\theta V+G_*(c)-3qV .
\end{equation}
For nonaxial records use $q=G_*=0$, which follows directly from \eqref{q}.

\section{Rigidity in dimensions four and five}\label{records}
\begin{test}[Pointwise positivity]\label{pd}
For nonnegative polygonal functions $a_0,\gamma,\mu,\nu,\beta$ of $x$, set $S=m-2+2H^2x^2$. With $z=1+d$ require
\begin{align*}
 \mathcal D={}&\mathcal I-\mathcal Q+\varepsilon\theta+G_*(c)-3qX^2\\
 &-[a_0+\gamma(z-z_-)]w-\mu(z-z_-)-\nu(z_+-z)-\beta(Sz-t)>0
\end{align*}
for every real triple $(d,t,Y)$, every $x$ on the grid segments and both endpoints of the allowed interval of $c$. Here $X=x^{-m}-1$, $g=x^{-n-2}$ and $w=cx-z$.
\end{test}
The expression is affine in $c$ with these arguments fixed. At actual geometric data the four subtracted expressions in the second line are nonnegative by Lemma~\ref{weak}. Hence by \eqref{I} and \eqref{gain}
\begin{equation}\label{closing}
 0<\av{\mathcal D}\le\theta(\varepsilon-V).
\end{equation}
For the records with $\varepsilon=0$ this already excludes the whole box.

\term{Arithmetic}
Form the symmetric matrix in $(1,d,t,Y)$ of the displayed polynomial. Congruence by $\operatorname{diag}(x^{n+2},1,1,1)$ clears all denominators in $x$. The $Y$ pivot is $G_s$ and the next pivot is $F_s-W_s^2/G_s$. The remaining $d$ pivot is affine on each segment. Check these three pivots for strict positivity and check the last two-by-two determinant as follows. On a rescaled segment $0\le u\le1$ let $P(u)=\sum_{i=0}^N p_i u^i$, $s_j=\sum_{i\le j}p_i$. Then
\begin{equation*}
 P(u)=(1-u)\sum_{j<N}s_ju^j+s_Nu^N.
\end{equation*}
Positive partial sums suffice. Bisect if needed. A second calculation uses the variable $\rho$, forms matrix entries by polarization and bounds principal minors in the Bernstein basis \cite{Farouki}. Each of these checks concerns whole intervals.

\term{Coefficient convention}
The table below gives paths relative to \fn{proofs}. The first 28 entries of each nonempty record are
\begin{equation*}
\begin{gathered}
 A_s,R,T_s,D_s,E_s,F_s,G_s,P_s,Q_d,W_s,J_s,O_s,h_X,h_d,h_t,\\
 B,\tau,U_1,U_2,W_1,W_2,Z,2\theta,h_X',h_d',h_t',O_s',J_s'.
\end{gathered}
\end{equation*}
Primes here specify right endpoint values in $c$ and unprimed values the left endpoint. The remaining arrays list grid values in the order $\psi,N,b,y,a_0,\mu,\nu,\beta,\gamma,\eta,H_x$. In the axial records the fields \fn{ax}, \fn{qy}, \fn{bq} specify $(w_0,w_1),q,(b_i)_{i=0}^{11}$. The field \fn{wt} lists the weights in \eqref{circle}, with types 4 and 5 denoting the first and second inequality. Decimal strings are rationals. The interval $3.141592653589793<\pi<3.141592653589794$ follows, for example, from Machin's formula and alternating Taylor sums.

\begin{center}
\begin{tabular}{llrrr}
\toprule
$n$ & Records & Boxes & Radial segments & $\varepsilon$\\\midrule
4 & \fn{four/low4.json}&91&1958&0\\
4 & \fn{four/axial.json}&55&2142&$10^{-6}$\\
5 & \fn{five/five.json}&35&944&$1/25000$\\\bottomrule
\end{tabular}
\end{center}

\begin{proof}[Proof of Theorem~\ref{mainthm} for $n=4,5$]
Suppose $K$ is a nonball in the first position. Testing $H_0(k)>1$ and $l(k)<1$ at the endpoints confines $k$ to $[.22,.57]$ for $n=4$ and $[.20,.53]$ for $n=5$. For each consecutive pair $k',k''$ of box endpoints cover
\begin{equation*}
 \max(1,1/C_+)\le s\le1/l(k'),\qquad
 \max(1,C_-)\le c\le s C_+,\qquad 0\le r_*\le1 ,
\end{equation*}
where $C_\pm$ enclose the two endpoint ratios for this strip. The weaker bound obtained by replacing $s$ on the right by the next strip endpoint in $s$ also suffices. Here $c\le s C_+$ follows from $A\le s$ and $s>1$, $c>1$. Split successively at the $s$ and $c$ endpoints and merge the intervals in $r_*$. The two four-dimensional lists together give 246 strips after these splits, with one geometrically empty box among the original records. The five-dimensional list gives 57. These counts are reproduced by \fn{checks/partitions.py}.

In dimension four the first list leaves at most $[.34746,.38]\times[1,1.02]$ in $(k,s)$. On this set $l(.34746)>.84$ and $1.02H_0(.38)<1.22$. The second list and \eqref{closing} give $V<10^{-6}$ wherever needed. In dimension five \eqref{closing} gives $V<1/25000$. Section~\ref{local} now forces $V=0$ in both dimensions. Continuity gives $\rho=1$ everywhere. Undoing the change of position proves the result.
\end{proof}

\section{A local estimate on the two-sphere}\label{local3}
In Sections~\ref{local3}--\ref{end3} we take $n=3$. We use covariance position and the notation of Lemma~\ref{weak}. In particular $f=\rho^2$, $g=\rho^5$ and $y=z/c$. Set
\begin{equation*}
 a=\nabla x,\quad q=\nabla y,\quad b=\nabla h=-h^2q,\qquad
 G=\av{|a|^2},\quad V_j=\nr{\Pi_j X}^2 .
\end{equation*}
Here $b$ denotes a vector field. We use $m_0$ below for the scalar center of the reciprocal error. The letter $t$ denotes $\Delta z$ in weak pairings. Since $r_{2i}=(-1)^i4^{-i}\binom{2i}{i}$, the estimate $\nr{t}^2\le C\av{|\nabla X|^2}$ used in dimension four is no longer available. Instead we compare the areas of the two polar bodies.

\begin{lemma}[Area identity]\label{arealemma}
If $F$ and $r$ are the support and radial functions of a convex body in $\R^3$ containing the origin in its interior, then
\begin{equation}\label{area3}
 \av{F^2-r^2}=\frac12\av{|\nabla F|^2}
           +\av{\frac{|\nabla r|^2}{1+\sqrt{1+|\nabla r|^2/r^2}}}.
\end{equation}
\end{lemma}
\begin{proof}
Divide the surface area by $4\pi$. Radial parametrization gives $\av{r^2\sqrt{1+|\nabla r|^2/r^2}}$. By Cauchy's projection formula \cite{Gardner,Schneider} the same number is the average area of a plane projection divided by $\pi$. The support of the projection is the restriction of $F$ to the corresponding circle. The plane area formula integrates $F^2-(F')^2$ there with probability measure. At a given direction the average of $(F')^2$ over tangent unit vectors is $|\nabla F|^2/2$. These formulas hold by approximation, or by the area formula and the plane support function formula in \cite{Schneider}. Rationalizing the difference gives \eqref{area3}.
\end{proof}

\begin{proposition}\label{small3}
A solution is a ball in either of the following cases.
\begin{enumerate}
\item $.88\le\rho\le1.19$ and $V\le 5\cdot10^{-7}$.
\item $.997\le\rho\le1.02$.
\end{enumerate}
\end{proposition}
\begin{proof}
Write $p=\nr{\nabla x}$, $b_*=\nr{\nabla y}$ and $\delta=H/(L+H)$ for uniform bounds $L\le\rho,h\le H$. Apply \eqref{area3} to $(x,y)$. Since $y\ge(L/H)x$,
\begin{equation*}
 2\av{x(x-y)}\le 2\delta\av{x^2-y^2}
             \le\delta(p^2+b_*^2).
\end{equation*}
Testing $\Delta x+2x\ge0$ with $x-y$ gives $p^2\le p b_*+\delta(p^2+b_*^2)$. Choose $K_0>0$ with $(1-\delta)K_0^2>K_0+\delta$. Then $p\le K_0 b_*$. With $U_0=\nr{\nabla X}^2$ and $Z_0=\nr{\nabla z}^2$, this gives
\begin{equation*}
 U_0\le4H^6K_0^2 Z_0,\qquad
 \av w\le H\delta(1+K_0^2) Z_0/2 .
\end{equation*}
By \eqref{funk}, $(2j+1)r_j^2$ increases along the even degrees to $4/\pi<32/25$, the limit following from Wallis' formula. In particular $\sqrt{\lambda_j}\,r_j^2\le16/25$. Thus $Z_0\le(16/25)\sqrt{U_0 V}$. Putting $D=8H^3 K_0/5$ gives $U_0\le D^4 V$ and $Z_0\le(16/25)D^2 V$. The addition formula and Cauchy's inequality with weights $1+\lambda_j/D^4$ now yield
\begin{equation}\label{sup3}
 \|z-1\|_\infty^2\le 2V\,\frac{32}{25}\sum_{i\ge1}
    \frac{1}{1+\lambda_{2i}/D^4}
 \le\frac{32}{25}\frac{\pi}{2}D^2 V .
\end{equation}
The last sum is bounded by integrating $(1+4u^2/D^4)^{-1}$ on the positive half-line. The same argument proves uniform convergence of the series of $\F X$.

Set $a_g=g-1-5X/2$. Taylor's formula gives $0\le a_g\le(15H/8)X^2$. The first inequality of \eqref{two}, valid also for $p_0=5/2$, gives $V_2\le5(3H/4)^2V^2$. The smallest multiplier away from degrees zero and two is $r_6=-5/16$. Consequently
\begin{equation*}
 \av{Xd}\ge -5V/16-3V_2/16,\qquad
 c\av{X(1-x)}+\av{Xd}=-\av{Xw}\le(1-L^2)\av w .
\end{equation*}
Use $X(1-x)=X^2/[\rho(\rho+1)]$. For $0<V\le V_*$ it follows that
\begin{equation}\label{contr3}
 \frac1{H(H+1)}-\frac5{16}-\frac{15}{16}(3H/4)^2V_*
 \le (1-L^2)\frac{H\delta}2(1+K_0^2)\frac{16}{25}D^2 .
\end{equation}

For (1) use $V_*=5\cdot10^{-7}$. If the right side of \eqref{sup3} is less than $\epsilon^2<1$, then $1\le c\le1+\epsilon$ by $\min h\le1$, giving the new bounds $(1+\epsilon)^{-1}$ and $(1+\epsilon)/(1-\epsilon)$. The first two rows below each give the next by $\pi<22/7$. The third violates \eqref{contr3}. In (2) use the last row and $V_*=(1-L^2)(H^2-1)$, obtained by averaging $(\rho^2-L^2)(H^2-\rho^2)\ge0$.
\begin{equation*}
\begin{array}{c c c cc}
\toprule
L&H&K_0&\text{left of \eqref{contr3}}&\text{right of \eqref{contr3}}\\\midrule
.88&1.19&2.831& &\\
.992&1.0165&2.445& &\\
.9957&1.0086&2.431&>.1811&<.1534\\
.997&1.02&2.443&>.1727&<.1186\\\bottomrule
\end{array}
\end{equation*}
All comparisons use rational numbers. Thus $V=0$ in each case.
\end{proof}

\section{Curvature identities for a polar pair}\label{transfer}
For a smooth strictly convex body with positive curvature, a normal direction determines the radial direction of the corresponding boundary point. This is the reverse radial Gauss map \cite[Section 2.2]{HLYZ}. We calculate how it transfers the two curvature measures below to the polar body. The identities hold independently of the section equation. Section~\ref{smooth} describes the passage to nonsmooth bodies.

\subsection{Two positive measures}
For a support function $F$ on $S^2$ put
\begin{equation*}
 A_F=\nabla^2 F+F\Id,\quad v=\nabla F,\quad w_F=|v|^2,\quad
 R_F=(F^2+w_F)^{1/2}.
\end{equation*}
Write $dS_F,dP_F,dD_F$ for the measures with densities
$\det A_F$, $v^\top(\cof A_F)v$, $v^\top A_Fv$ relative to $\sigma$. Each is nonnegative. In the following formulas $R=R_F$, $w=w_F$, and subscripts on a test function $\phi(F,R)$ denote partial derivatives with the other variable held fixed.

\begin{proposition}\label{measureid}
For every smooth $\phi$,
\begin{align}
\av{(2F^2-w)\phi-Fw\phi_1}
 &=\int(2\phi+w\phi_2/R)\dd S_F
   +\int\phi_1\dd P_F+\int(F\phi_2/R)\dd D_F, \label{div1}\\
\av{4Fw\phi-w^2\phi_1}
 &=\int\phi\dd P_F+\int(3\phi+w\phi_2/R)\dd D_F. \label{div2}
\end{align}
\end{proposition}
\begin{proof}
Since $\nabla R=A_Fv/R$, integration by parts gives
\begin{equation*}
 \av{\psi\tr A_F}=\av{2F\psi-w\psi_1}-\int(\psi_2/R)\dd D_F .
\end{equation*}
Use $\psi=w\phi$, $w=R^2-F^2$, and $w\tr A_F\ds=dP_F+dD_F$ to get \eqref{div2}. On a two-dimensional tangent space $\cof A_F=(\tr A_F)\Id-A_F$ is divergence free by Codazzi. Hence
\begin{equation*}
 \operatorname{div}((\cof A_F)v)=2\det A_F-F\tr A_F .
\end{equation*}
Multiply by $\phi$ and integrate. The term involving $\nabla R$ uses $(\cof A_F)A_F=(\det A_F)\Id$. Apply the trace formula with $\psi=F\phi$ to obtain \eqref{div1}.
\end{proof}

\begin{proposition}[Polar change of variables]\label{polarmap}
Let $F'$ be the support function of the polar. Under the map $T_F(\theta)=(F\theta+v)/R$,
\begin{align}
 T_F^*dP_{F'}&=\frac{dD_F}{F^2R^4},&
 T_F^*dD_{F'}&=\frac{dP_F}{F^4R^2},\label{swap}\\
 \int\phi(F,R)\dd S_F&=
 \av{\frac{R_{F'}}{(F')^3}\phi(1/R_{F'},1/F')} .\label{Schange}
\end{align}
\end{proposition}
\begin{proof}
At $\nu=T_F(\theta)$ the support point of the polar is $\theta/F$. Thus $F'(\nu)=1/R$, $R_{F'}(\nu)=1/F$, and $T_{F'}$ inverts $T_F$. Choose the first tangent vector along $v$ and parallel translate the frame along the great circle to $\nu$. With $M=\operatorname{diag}(F/R,1)$, differentiation gives
\begin{equation*}
 dT_F=M A_F/R,\qquad \det(dT_F)=F\det A_F/R^3,\qquad
 A_{F'}=(R/F)M^{-1}A_F^{-1}M^{-1}.
\end{equation*}
The last equality uses the inverse differential. In the transported frame $\nabla F'=(-|v|/(FR),0)$. Insert this in each quadratic form and multiply by the Jacobian to obtain \eqref{swap}. At $v=0$ both sides vanish. The Jacobian alone gives \eqref{Schange}.
\end{proof}

\subsection{Five scalar integrals}
Return to $x,h$ and put $\alpha=\av{x|a|^2}$, $\beta=\av{h|b|^2}$. In this section the letter $\alpha$ denotes this integral only. Taking $\phi=F,1/F$ in \eqref{div1}, and $\phi=1$ in \eqref{div2}, yields
\begin{align}
 \PP=\int dP_x&=2\av{x^3-y^3-x|a|^2},&
 P_2=\int x^{-2}\dd P_x&=2\av{y-x+h|q|^2},\nonumber\\
 Q=\int dP_h&=2\av{h^3-\rho^3-h|b|^2},&
 Q_2=\int h^{-2}\dd P_h&=2\av{\rho-h+\rho^3|a|^2},\label{pressures}\\
 D_1=\int dD_h&=(4\beta-Q)/3 .\nonumber
\end{align}
For the polynomial implementation use $D=|\nabla y|^2$ with $y=1/h$. Thus $hD=h^{-3}|\nabla h|^2$ in the second integral, while $h^5D=h|\nabla h|^2$ in the third. This accounts for the different powers in \fn{direct.py}.
The symbol $P_2$ in these formulas is an integral, distinct from the Legendre polynomial $P_2(t)$. In particular
\begin{equation}\label{pressureineq}
 L^2\PP\le P_2\le H^2\PP,\qquad Q/H^2\le Q_2\le Q/L^2,\qquad
 L^4P_2\le D_1\le H^4P_2 .
\end{equation}
For the last pair of inequalities use $T_x^*dD_h/(x^{-2}dP_x)=1/(x^2R_x^2)$ as an identity of weights. We will only need $\PP\ge0$.

\subsection{Four Gram matrices}
Let $\mathcal D_F,\mathcal K_F$ denote the bilinear forms given by integration against $A_F,\cof A_F$. Apply each to the pair $(a,b)$, with $F=x,h$. Write $i_d,i_k,j_d,j_k$ for the respective off-diagonal entries. Put
\begin{equation*}
 A_1=\av{h|a|^2},\quad B_1=\av{x|b|^2},\quad
 I_1=\av{x\,a\cdot b},\quad J_1=\av{h\,a\cdot b}.
\end{equation*}
Since $i_d=I_1-\av{|a|^2\Delta h}/2$ and
$i_k=I_1+\av{|a|^2\Delta h-\nabla^2h(a,a)}$ by integration by parts, we obtain
\begin{align*}
 \mathcal D_h(a,a)&=A_1+3I_1-2i_d-i_k,&
 \mathcal K_h(a,a)&=A_1-I_1+i_k,\\
 \mathcal D_x(b,b)&=B_1+3J_1-2j_d-j_k,&
 \mathcal K_x(b,b)&=B_1-J_1+j_k .
\end{align*}
Moreover $xh\ge1$ implies $2\int x\dd S_h\ge2\int h^{-1}\dd S_h$. By the divergence identity in Proposition~\ref{measureid}, and then by interchange,
\begin{align}
 L_1&:=2\av{xh^2-\rho-\rho^3|a|^2}-B_1-J_1\ge j_k,\nonumber\\
 L_2&:=2\av{hx^2-y-h|q|^2}-A_1-I_1\ge i_k .\label{mixed}
\end{align}
Write $[u,v,w]$ for the symmetric two-by-two matrix with diagonal $(u,v)$ and off-diagonal $w/2$. Suppose $d_1,d_2\ge0$ and each matrix in the following list is positive semidefinite.
\begin{equation*}
 [s,t,2e],\qquad [u,v,e-g+d_2],\qquad [e,f,2t],\qquad [g,k,t-v+d_1].
\end{equation*}
Here the letters are scalar weights. Pair these matrices with the four Gram matrices by trace and add $d_1(L_1-j_k)+d_2(L_2-i_k)$. All four mixed entries cancel, giving
\begin{equation}\label{gram3}
\begin{aligned}
0\le{}&s(4\alpha-\PP)/3+t(B_1+3J_1)+u\PP+v(B_1-J_1)\\
      &+e(A_1+3I_1)+fD_1+g(A_1-I_1)+kQ+d_1L_1+d_2L_2 .
\end{aligned}
\end{equation}
The terms $d_2,d_1$ in the second and fourth matrices are essential for this cancellation.

\subsection{Order of approximation}\label{smooth}
For a general body convolve the support function on the rotation group with a smooth positive approximate identity, and take a convex combination with a ball of radius in $(L,H)$ whose coefficient tends to zero. This preserves the bounds $L,H$ and gives smooth bodies with positive curvature. At each step take the actual polar of the approximating body. Both support functions converge uniformly, and their gradients converge almost everywhere by convexity of the homogeneous extensions and the two-sided difference quotient bounds at points of differentiability. Uniform Lipschitz bounds give strong $H^1$ convergence.

In particular \eqref{pressureineq} and \eqref{gram3}, expressed by the ordinary integrals in \eqref{pressures}, pass to the limit. For \eqref{div1}--\eqref{swap} we will first combine the identities on smooth pairs and discard terms whose signs follow on the fixed triangle of allowed radii. The remaining inequalities again involve only first derivatives and functions evaluated with respect to $\sigma$. This argument requires no convergence of products of a singular measure and a discontinuous gradient. The section equation, the covariance constraints and their harmonic consequences are imposed only on the limiting body.

\section{A joint spectral inequality on the two-sphere}\label{pre3}
Sections~\ref{pre3} and~\ref{physical3} use a shortest direction to bound $\PP$ from above. Section~\ref{end3} applies both changes of variables from Section~\ref{transfer} to exclude the remaining region.

\subsection{The parameters}
Write $r_*=\min\rho$. Use the marginal comparison of Section~\ref{tests} with $I_0(k)=1-k+k^2/3$, so that $\CC=2/(3I_0(k))$. A box specifies intervals for $k,s,r_*$. The unrefined bounds are those of Section~\ref{tests} with $1\le c\le3$. To justify the latter range, $H_0(.22)<1$ and $l(.62)>1$ confine $k$ to $[.22,.62]$, and $c\le\CC/l(k)$ is less than 3 on the contributing strips of this interval, as checked below. Write
\begin{equation*}
 g_1(t)=t+\frac1{1+t},\qquad j_1(t)=\frac{t+1/2}{(1+t)^2}.
\end{equation*}
The identities
\begin{equation*}
 A=1+\av{j_1(\rho)X^2},\qquad
 (s^2-1)A=\av{g_1(\rho)X^2}
\end{equation*}
follow by expansion and $\av X=0$. Since $g_1$ increases and $j_1$ decreases,
\begin{equation}\label{Vbox}
 v_-:=\frac{u^2-1}{g_1(H)-(u^2-1)j_1(H)}\le V\le
 \frac{v^2-1}{g_1(L)-(v^2-1)j_1(L)}=:v_+ .
\end{equation}
We use this formula only with positive denominators. It allows the replacements
$c_-\gets\max(c_-,C_-(1+j_1(H)v_-))$ and
$c_+\gets\min(c_+,C_+(1+j_1(L)v_+))$.
Afterwards we may replace $H$ by $\min(H,c_+/L^2)$ using $z\ge L^2$. These two refinements are selected by the presence of \fn{cross} and the flag \fn{cap}, respectively.

\subsection{Positive kernels on great circles}\label{great}
Let $P_j(t)$ be the Legendre polynomial with $P_j(1)=1$. Use the first kind Chebyshev polynomial $T_i$ to define
\begin{equation*}
 B_{i,d}(t)=\frac{T_i(t)-T_i(d)}{t-d},\qquad
 \mathcal L p=p-tp'+(1-t^2)p'' .
\end{equation*}
The quotient is polynomial, with the removable value at $t=d$.
\begin{lemma}\label{circlepos}
If $W\ge0$ is a nonzero polynomial divisible by $(1-t^2)^2$, then
\begin{equation*}
 \sum_{j\ge0}m_j(W)\|\Pi_j x\|_2^2\ge0,\qquad
 m_j(W)=\frac{\int_{-1}^1 W\mathcal L^2P_j\dd t}{\int_{-1}^1W\dd t}.
\end{equation*}
Here $m_0=1$ and $m_j=0$ above $\deg W$.
\end{lemma}
\begin{proof}
Take $x$ smooth first. Its restriction to a great circle satisfies $(1+\partial_\phi^2)x\ge0$. Average the product of two translates of the restriction over all rotated circles. By the spherical addition formula \cite{Groemer} the correlation at angular separation $\phi$ is $\sum_j\|\Pi_jx\|_2^2P_j(\cos\phi)$. Apply $1+\partial^2$ in each of the two angular variables before averaging. The result is nonnegative, and in the separation variable it is obtained by applying $\mathcal L^2$ with $t=\cos\phi$. Integrate with the indicated weight. The formal adjoint $\mathcal L^*W=(1-t^2)W''-3tW'$ does not raise degree. Both $W$ and $\mathcal L^*W$ vanish at the endpoints, so the two integrations by parts have no boundary terms. Orthogonality makes the sum finite. Rotation smoothing now suffices.
\end{proof}
We take $W=(1-t^2)^2 B_{79,d}^2$, of degree 160. Each multiplier is rounded upwards to a multiple of $10^{-14}$ before being multiplied by the squared norm. This preserves the inequality.

\subsection{A signed test and the coupled spectrum}
Write $U=x-1+X/2$. In the records using $U$, convexity and the two radius bounds give $0\le U\le.1$. Besides nonnegative weights on Lemma~\ref{circlepos}, allow a weight $\gamma\ge0$ on the finite sequence
\begin{equation}\label{signed}
 (m_0^*,m_2^*,m_4^*,m_6^*)=
 \left(1,\frac{320}{101},\frac{19200}{1111},-\frac{10240000}{14443}\right)
\end{equation}
with all other entries zero. Denote the sum of the weights by $\mu$ and the resulting multipliers by $m_j$. Put
\begin{equation*}
 \mathfrak D(x)=\frac{102400}{143}\nr{\Pi_6 x}^2
    -\frac{16}{5}\nr{\Pi_2 x}^2-\frac{192}{11}\nr{\Pi_4 x}^2 .
\end{equation*}
The sequence in \eqref{signed} need not give a nonnegative quadratic form. Keeping its exact contribution and using $(1+\av U)^2\le1+2.1\av U$ gives
\begin{equation}\label{signedout}
 \mu(1+2.1\av U)+\sum_{j>0}m_j\nr{U_j-X_j/2}^2
 \ge\gamma\bigl(\av x^2-\mathfrak D(x)/1.01\bigr).
\end{equation}
Subscripts on functions here denote harmonic projections.

Use $\mathcal Q$ from Section~\ref{tests} with $F_s=W_s=0$, $p_0=5/2$, $d_2=5$ and $K_2=4(v^3-1)/5$. The inequality $K_2\av{a_g}\ge V_2$ uses only $a_g\ge0$, $\av{a_g}\le v^3-1$ and the degree-two projection. The coefficients $D_s,E_s$ may now have either sign. Add to $\mathcal Q$ the expression
\begin{equation*}
 g_0(U-.48(u-1))^2+2U(g_xX+g_dd+g_tt+g_yY)+\mu(1+2.1U).
\end{equation*}
Call the result $\mathcal Q'$. Put
\begin{equation*}
 \mathcal E=B\av{|\nabla X|^2}
   +g_b\av{|\nabla U|^2}+2g_c\av{\nabla X\cdot\nabla U}.
\end{equation*}
Here $g_0\ge0$ and $g_b>0$ in the coupled case. For a scalar test omit $U$, the $g$ coefficients and $m_j$. Allow a signed scalar $\omega$ and a level $\xi$. For each even $j\ge2$ define
\begin{equation}\label{Mj}\begin{gathered}
 M_j=\begin{pmatrix}
 q_j-\theta+\omega(\mathbf1_{j=6}-\xi)-m_j/4 & C_j\\
 C_j & g_0+g_b\lambda_j-m_j
 \end{pmatrix},\\
 C_j=g_x+g_dr_j+g_tt_j+g_c\lambda_j+g_y\mathbf1_{j=2}+m_j/2 ,
\end{gathered}\end{equation}
where $q_j$ is given by \eqref{q}. For a scalar test use just the first entry. By Parseval, \eqref{signedout}, and $\av{Xt}\ge0$,
\begin{equation}\label{spec3}
\begin{aligned}
 \av{\mathcal Q'}+\mathcal E
 &+\omega(V_6-\xi V)+\gamma\bigl(\mathfrak D(x)/1.01-\av x^2\bigr)\\
 &\ge\theta V+\sum_{j\ge2}\av{(X_j,U_j)M_j(X_j,U_j)^\top}.
\end{aligned}
\end{equation}
We discarded $g_0(\av U-.48(u-1))^2$. Pairings with $t$ are weak gradient integrals. No square of $\Delta z$ occurs.

\subsection{Linear terms from a shortest direction}
Choose $e$ with $\rho(e)=r_*$. An inscribed ball touches a supporting plane at $r_* e$, so $h(e)=r_*$. As in Section~\ref{axial}, planar polarity gives $z(e)\F(z^2)(e)\le c^2$. Thus
\begin{equation*}
 z(e)=c/r_*,\qquad \F z(e)\le\sqrt{cr_*}\le (1+c)\sqrt{r_*}/2 .
\end{equation*}
Set $v=e\cdot u$ in the next display only. All the following inequalities are integrated against $W=B_{80,d}^2$ and divided by $\av W$.
\begin{equation*}
\begin{array}{ll}
\toprule
\text{test}&\text{inequality}\\\midrule
\fn{low}&X\ge L^2-1\\
\fn{proj}&U-X/2\ge v^2/r_+-1\\
\fn{cap}&-v^2X\ge v^2-r_+^2\\
\fn{pol}&c_+(U-X/2)-d_z\ge1-c_+\\
\fn{tan}&U-l X\ge F_0(a^2)-l(a^2-1)\\
\fn{chord}&-U+l'X\ge -F_0(L^2)+l'(L^2-1)\\\bottomrule
\end{array}
\end{equation*}
Here $r_+$ is the upper endpoint for $r_*$, $d_z=z-1$, $F_0(s)=s^{-1/2}-1+(s-1)/2$, $l=F_0'(a^2)$ at a specified $a>0$, and $l'$ is its secant slope on $[L^2,H^2]$. These tests follow from $\rho(u)|e\cdot u|\le r_*$, $e/r_*\in K^\circ$, $c_+x\ge z$ and convexity of $F_0$. For \fn{curve} take $W=(1-v^2)B_{78,d}^2$ and use $\av{(\mathcal L^*W)(U-X/2)}\ge-\av W$, by the single-circle inequality.

For $W=v^{2p}(1-v^2)^q$, $p+q\le80$, use $f\ge r_*^2$. If $p,q\ge1$, we also use
\begin{equation*}
 f''\le 2f+6(f^2/L^2-f)\le D_* f-(D_*-2)L^2,\qquad D_*=2+6H^2/L^2.
\end{equation*}
This follows by differentiating $x^{-2}$ along a meridian and using $x''+x\ge0$. Integrate twice by parts against $P=\sin\phi\,W(\cos\phi)$, for which $P=P'=0$ at both ends. Thus the weight on $X$ becomes $D_*W-P''/\sin\phi$ and the lower bound becomes $(D_*-2)L^2-D_*$. These identities can first be integrated for smooth support functions. The polynomial weights after transfer of derivatives have degree at most 160.

To specify the calculation, define
\begin{equation*}
 b_j(F)=\av{F(u)\sqrt{2j+1}\,P_j(e\cdot u)} .
\end{equation*}
A polynomial weight $K$ on $F$ normalized by $\av W$ contributes $\av{KP_j}/\av W$ to the coefficient of $\sqrt{2j+1}\,b_j(F)$. For $z-1$ multiply the coefficient by $r_j$ and apply to $X$. Write $\mathbf v_j$ for the resulting pair of coefficients for $X,U$, after summing the tests with their nonnegative weights. The two point evaluations with weights $w_0,w_1$ contribute $(w_0 r_j-w_1r_j^2,0)$. Their series are valid by the estimate used for \eqref{sup3}. If $u_0$ is the coefficient of the constant projection of $U$, the combined lower bound takes the form
\begin{equation}\label{ax3}
 \sum_{j>0}\sqrt{2j+1}\,\mathbf v_j\cdot (b_j(X),b_j(U))
 \ge l(c)-u_0\av U .
\end{equation}
Here $l(c)$ is an affine minorant of the weighted sum of the right sides. At either endpoint of $c$ the only variable terms on the right have the form
\begin{equation*}
 w_0(c/r_*-1)+w_1(1-(1+c)\sqrt{r_*}/2)+w_2(r_*^2-1).
\end{equation*}
Take tangents for the first and last terms and $\sqrt{r_*}\le(a+r_*/a)/2$ for $a>0$. Minimize the resulting affine function at the two radius endpoints, then interpolate in $c$. Any positive tangent point is valid. For the Chebyshev tests with signed linear terms, each multiplier is rounded down with error below $10^{-21}$. We subtract $10^{-15}$ per unit weight from the lower bound. Indeed the absolute coefficient sum is at most 4 in each of these tests, the two norms are below 1 in the boxes using them, and $\sum_{j=2,4,\dots,160}(2j+1)=13040$.

\subsection{The tail and completion of squares}
For $j\le160$ check $M_j\succ0$. Set $a_*=|r_{160}|$, $\Lambda=160\cdot161$. Above degree 160 the Schur complement in the first variable, divided by $\lambda_j$, is bounded below by
\begin{align*}
 \sigma_*={}&B-|T_s-\tau|a_*-(D_s)_+a_*^2/\Lambda-(E_s)_+a_*^2\\
 &+\min(0,A_s-\theta-|R|a_*-\omega\xi)/\Lambda\\
 &-\bigl(|g_c|+a_*|g_t|+(|g_x|+a_*|g_d|)/\Lambda\bigr)^2/g_b .
\end{align*}
For scalar records omit the last term. This follows from \eqref{Mj}, $|r_j|\le a_*$ and $m_j=0$ in the tail. With axial terms require $\sigma_*>0$. With no axial terms a nonnegative coefficient of $\lambda_j$ and a strictly positive affine lower bound at $\Lambda$ suffice. Since $\sum_{j>160,\ j\ {\rm even}}\lambda_j^{-1}\le1/320$, the total cost of the linear tests is bounded by
\begin{equation*}
 C_*=\sum_{2\le j\le160}(2j+1)\mathbf v_j^\top M_j^{-1}\mathbf v_j
             +\frac{(w_0+w_1a_*)^2}{250\sigma_*}.
\end{equation*}
Indeed the nonpolynomial part above degree 160 has only its first component, with square after normalization at most $32(w_0+w_1a_*)^2/25$. Put $G_*=2l-C_*$, or zero if no axial test is made. The sum of forms in \eqref{spec3} is at least $G_*(c)-2u_0\av U$ by \eqref{ax3} and completion of squares on the zonal coefficient in each degree. The other harmonic coefficients make nonnegative contributions.

\section{From harmonic concentration to a curvature bound}\label{physical3}

\subsection{Area and length tests}
We describe precisely the modifications of \eqref{matrix}--\eqref{I} that are used with \eqref{spec3}. In this section write $p=\nabla x$, $q_z=\nabla z$, $\ell=c_-/H$, $u_z=c_+/L$, and $D(F)=1+\sqrt{1+|\nabla F|^2/F^2}$. In \eqref{matrix} and $\mathcal I$ denote the polygonal function $y$ by $j_0$, to distinguish it from the radial function of $K^\circ$. Consider the triples of coefficients of $1,|p|^2,|q_z|^2$ obtained by expanding the four expressions below.
\begin{align*}
 S_1&=z^2/c^2-x^2+|p|^2/2+|q_z|^2/(c^2D(z)),\\
 S_2&=\rho^2-c^2/z^2+x^{-4}|p|^2/D(x)+c^2|q_z|^2/(2z^4),\\
 V_*&=y^3-x^3+x|p|^2,\qquad
 W_*=x-y-|q_z|^2/(cz).
\end{align*}
By \eqref{area3} and \eqref{pressures} their averages are $0,0,-\PP/2,-P_2/2$. In particular the gradient term on the radial side of the first area identity is $|\nabla h|^2/[h^3(R_h+h)]$. This power of $h$ is fixed by differentiating $1/h$.

Use weights $a_+,b_+,a_-,b_-$ on $S_1,S_2,-S_1,-S_2$, weights $v_0,w_0$ on $V_*,W_*$, and a weight $b_0$ on $W_*-L^2V_*$. The paired weights $\gamma_\nu$ for $\nu=1,1.06$ multiply
\begin{equation*}
 S_2+2\nu^3(W_*-\chi L^2 V_*),\qquad
 \chi=\mathbf1_{\{\text{field \fn{off} present}\}}.
\end{equation*}
All weights are nonnegative, with missing ones zero. By \eqref{pressureineq} the average of the sum is at most $-(v_0\PP+w_0P_2)/2$. In the next lemma we sharpen one of these terms \emph{after integration}.

\begin{lemma}\label{areagain}
Put $m_1=L/H$, $\beta_*=.71(1-m_1)/(1+m_1)$ and let $b_*=.096$ for $m_1\le5/6$, $.09$ otherwise. Suppose $m_1/(1+m_1)^2>b_*$ and
\begin{equation}\label{beta3}
 \frac{1-t}{1+t}+b_*\left(4t(t-m_1)-\frac{(4m_1-3t)(1-t^2)}t\right)
 \le\beta_*\qquad(m_1\le t\le1).
\end{equation}
Then $\av{|q_z|^2/D(z)}\ge(1-\beta_*)\av{|q_z|^2}/2$.
\end{lemma}
\begin{proof}
For smooth $h$ let $s=|\nabla h|^2$,
$A=(\sqrt{h^2+s}-h)/(\sqrt{h^2+s}+h)$ and $B=b_*(h-L)/(H^2h^4)$. Integrating $\operatorname{div}(Bs\nabla h)$ and using $\nabla^2h\succeq-h\Id$ gives $\av{B's^2-4Bhs}\le0$. For $s\le H^2-h^2$,
\begin{equation*}
 H^2\partial_s A\ge m_1/(1+m_1)^2>b_*\ge H^2h^4 B'(h).
\end{equation*}
Thus $A-h^4 B's+4Bh^5$ is largest at $s=H^2-h^2$. There \eqref{beta3} with $t=h/H$ bounds it by $\beta_*$. Multiply by $s/h^4$, integrate and use $2/D(z)=1-A$. Approximation as in Section~\ref{smooth} applies with $z=c/h$.
\end{proof}

\subsection{Lower bounds used in the calculation}\label{poly3}
Let $(S_0,S_x,S_z)$ be the lower coefficients of the preceding weighted sum. We give the substitution rules to make the signs of the rational bounds unambiguous. Put $c_m=(c_-+c_+)/2$, let $T_a$ denote the tangent at $a$, and let $J_b=1-2d+(1+2b)d^2/b^2$ and $R_b=1+3d+(2+b)d^2$.
\begin{enumerate}
\item In $S_0$ use $J_{u_z}\le z^{-2}\le J_\ell$ and $R_\ell\le z^3\le R_{u_z}$. These follow by factoring out $(z-1)^2$. For a positive term with $c^{-2},c^2,c^{-3}$ use its tangent at $c_m$ in the coefficient. In particular $-b_+c^2/z^2$ is bounded below by $-b_+c^2J_\ell$. The tests using the cubic bound have $\ell>1/4$, so $R_\ell$ is positive even for unrestricted $d$. Where used, $u_z<2$ ensures positivity of both $J$'s. Replace $-z/c$ by $-z$ times the secant of $1/c$ in $c$.
\item In $S_x$ bound $x^{-4}/D(x)$ below by $T_{x_m}(Lx^{-3}/(1+Lx))$, with $x_m$ the midpoint of the grid interval, and above by $x^{-4}/2$. These follow from the gradient bound on $x$ and convexity of the lower function.
\item In $S_z$ use $1/D(z)\le1/2$ and $1/D(z)\ge L/(L+H)$, improving the latter to $(1-\beta_*)/2$ only on the term with constant weight $a_+$ in records with \fn{extra}. Check \eqref{beta3} after multiplication by $t(1+t)$. Use the endpoints of $1/c^2$ according to sign. With \fn{cross}, the other terms in $S_z$ are
\begin{equation*}
 -\frac{w_0+b_0}{c_-z}-\frac{b_-c_+^2}{2z^4}
 +\frac{b_+c_-^2}2(5-4z)-\frac3{2c_-^2}\sum_\nu\gamma_\nu\nu^4 .
\end{equation*}
Indeed $z^{-4}\ge5-4z$ and $h^4/2-2\nu^3h\ge-3\nu^4/2$. When \fn{cross} is absent, use
$-w_0H/c_-^2-b_-H^4/(2c_-^2)+b_+T_{x_m}(x^{-4})/(2c_+^2)$, using $1/x\le h\le H$.
\end{enumerate}

\subsection{The gradient matrix}
Start with the argument giving \eqref{I}. Use $bw+j_0+\xi_0(z-\ell)$ in the trace test, with $\xi_0$ the eighth polygonal array when \fn{off} is present and zero otherwise. Thus $\mathcal I$ gains $-2x\xi_0(z-\ell)$, the first diagonal gains $\xi_0'(z-\ell)$ and twice the off-diagonal gains $-\xi_0$. The function $N$ is now allowed either sign. Add $S_0$ to $\mathcal I$ and $S_x,S_z$ to the two diagonal entries of \eqref{matrix}. For the new energy $\mathcal E$, replace $-BA_x^2$ in the first diagonal, $A_x=2x^{-3}$, by
\begin{equation*}
 -(B+g_b/4+g_c)A_x^2+(g_b+2g_c)T_{x_m}(A_x)-g_b .
\end{equation*}
Both parenthesized coefficients are nonnegative. This is a lower bound because $\nabla U=(1-A_x/2)p$. Add also $a_0'\mu_0/2$ to that diagonal, where $a_0'$ is the scalar \fn{pa} and $\mu_0=v_0+L^2w_0$.

For records with the field \fn{joint} let $Z=c_+x$, $P_*=L^{-2}-x^2$,
$W=H^2 Z^2(Z+\ell)/c_-^2$. Then
\begin{equation*}
 |p|^2\le P_*,\quad |q_z|^2\le z^2(H^2z^2/c^2-1)\le W(z-\ell),
 \quad cp\cdot q_z\ge\ell w .
\end{equation*}
Interpolate triples of nonnegative polygonal functions $(h_i,k_i,e_i)$, $i=0,1$, using the parameter $(z-\ell)/(Z-\ell)$, and write $(H_p,H_q,J)$ for the result. In place of $-H_xP_*$ take
\begin{equation*}
        -H_pP_*-H_q W(z-\ell)+\ell J w .
\end{equation*}
Correspondingly replace $H_x$ by $H_p$ in the first diagonal and add $H_q$ to the second and $cJ/2$ to the off-diagonal. The term $H_x=h_0$ occurs only once. The data append the arrays $h_1,k_0,k_1,e_1,e_0$ in this order.

Verify positive semidefiniteness at both ends of every grid interval, for $c=c_\pm$ and $z=\ell,cx$ (use $\ell,Z$ for the joint test). For fixed $x,c$, the new terms are affine or concave in $z$ on the diagonal and affine off it. At either boundary use concavity first in $c$ and then along each $x$ interval. The negative reciprocal powers on the diagonal are concave. For the joint test, $Z-\ell$ is checked positive. This proves the inequality everywhere. Denoting the modified scalar expression by $\mathcal I'$, the proof of \eqref{I} now gives
\begin{equation}\label{upper3}
 \av{\mathcal I'}+\mathcal E
       \le (a_0'\mu_0G-v_0\PP-w_0 P_2)/2 .
\end{equation}

\subsection{Elimination of the weak Laplacian}
Take the first 28 coefficients and the arrays in the convention of Section~\ref{records}, with $n=3$. The additional field \fn{g} gives $(g_0,g_x,g_d,g_y,g_t,g_b,g_c)$. The fields \fn{force}, \fn{frac} give $\omega,\xi$. Replace the multiplier $\beta$ of Test~\ref{pd} by
\begin{equation*}
 \beta=\psi+h_t+T_s X+(E_s-N)d+2g_tU .
\end{equation*}
Its sign is checked at $z=\ell,cx$ and $c=c_\pm$. Interpolation is valid in this order since $\beta$ is affine along the two boundary graphs in $c$ and affine in $z$ for fixed $c$. Form
\begin{align*}
 \mathcal D={}&\mathcal I'-\mathcal Q'+\varepsilon\theta+G_*(c)-2u_0 U\\
 &-[a_0+\gamma_0(z-\ell)]w-\mu_1(z-\ell)-\nu_1(u_z-z)-\beta(2H^2x^2z-t).
\end{align*}
Here $a_0,\gamma_0,\mu_1,\nu_1$ are the nonnegative arrays in the same roles as in Test~\ref{pd}, distinct from the scalar weights. The entire coefficient of $t$ vanishes. All tests with the measure $t$ are legitimate Lipschitz pairings. The resulting expression is quadratic in $(d,Y)$ and concave in $c$ at fixed $(x,d,Y)$. In particular the secant substitution for $-z/c$ is made on the true range $z>0$ before extending $d$ to all of $\R$.

\begin{test}\label{radtest}
Require the matrix conditions above, and $\mathcal D>0$ on every interval, for both endpoints of $c$ and all real $d,Y$. Clear denominators by $x^{10}$, with an additional factor $Z-\ell$ for the joint terms. Eliminate the strictly positive $Y^2$ pivot. Recover the quadratic in $d$ from its values at $-1,0,1$ and check a positive leading coefficient and a negative discriminant. All resulting univariate signs, including that of $\beta$, are checked on rescaled closed intervals. For a polynomial $P$ of degree $D$, positivity of the coefficients of $(1+u)^D P(u/(1+u))$ suffices, with both endpoints checked. One may bisect an interval before applying this rule.
\end{test}
Combining \eqref{spec3}, \eqref{ax3} and \eqref{upper3} proves that every passing record implies
\begin{equation}\label{output3}
\begin{aligned}
 0<{}&\theta(\varepsilon-V)+\omega(V_6-\xi V)
 +\gamma\left(\mathfrak D(x)/1.01-\av x^2\right)\\
 &+(a_0'\mu_0G-v_0\PP-w_0P_2)/2 .
\end{aligned}
\end{equation}
This is the sole implication needed from the first stage.

\subsection{The finite reduction}\label{firststage}
The table groups the radial inequalities by their role in Test~\ref{radtest} and the two preceding sign checks. The proof below specifies the threshold for the two upper bounds on $V_6/V$. The last row combines 65 tests with $a_0'\le.1$ from the pressure family and 81 additional curvature tests. The file index in the companion identifies the records in each group.
\begin{center}
\begin{tabular}{@{}lrrl@{}}
\toprule
Family&Records&Intervals&Use\\\midrule
Radius&78&1,590&Initial bounds\\
Radial I&257&10,462&Direct exclusion\\
Radial II&87&3,632&Direct exclusion\\
Radial III&29&950&Direct exclusion\\
Restricted intervals&38&1,334&Direct exclusion\\
Orbit&54&1,836&Direct exclusion\\
Sixth degree I&106&3,558&Upper bound on $V_6/V$\\
Sixth degree II&34&1,152&Upper bound on $V_6/V$\\
Joint moments&212&7,576&Lower bound on $V_6/V$\\
Paired directions&446&17,578&Signed estimate\\
Restricted range&63&2,366&Small $s$\\
Curvature bounds&146&5,812&Upper bound on $\PP$\\\midrule
Total&1,550&57,846&\\\bottomrule
\end{tabular}
\end{center}

\begin{proposition}\label{bounds3}
A nonball solution in covariance position belongs to the union of the 40 closed boxes listed in the companion and satisfies
\begin{equation}\label{V6}
 .0058022<V<.021296,\qquad .68V<V_6<.99V,\qquad V_6>.0045,\qquad G>.059 .
\end{equation}
Every one of the 146 curvature records containing its parameters gives, for $\mu_0=v_0+L^2w_0$,
\begin{equation}\label{tauexact}
 0\le\PP<a_0'G-\tau_*V,\qquad
 \tau_*=\frac{.99999\,(2\theta)}{\mu_0}>0 .
\end{equation}
These records cover the 40 boxes.
\end{proposition}
\begin{proof}
We detail the logical order of the finite checks. Section~\ref{verification} gives the interval and covering procedures. In the first list $\varepsilon=0$ and $\omega=\gamma=a_0'=0$. Thus \eqref{output3} excludes the corresponding parameters, leaving at most
\begin{equation*}
 [.38196,.445]\times[1,1.02]\times[0,1]
 \quad\text{in }(k,s,r_*).
\end{equation*}
Here the radius bounds are $.88,1.19$. Proposition~\ref{small3} gives $V>5\cdot10^{-7}$. We may also remove $k\le.386$, $s\le1.005$, $r_*\ge.997$ since there $h\le c/r_*^2<1.02$. All subsequent tests use $\varepsilon=10^{-8}$. The next five lists now give direct contradictions, leaving the stated 40 boxes. On them, \eqref{Vbox} gives $.0053205<V<.021296$ and $.8934<L\le H<1.17$ with the bounds of Section~\ref{pre3}.

For rows with only the signed sixth degree term active, \eqref{output3} gives
\begin{equation*}
                   \omega(V_6/V-\xi)>.99999\,\theta .
\end{equation*}
Indeed $10^{-8}<10^{-5}V$. For the upper bound use the rows with $\omega<0$ and $\xi+.99999\theta/\omega\le.99$. For the lower bound use $\omega>0,\xi\ge.68$. Each family covers all 40 boxes.

The signed estimate for paired directions with $\omega=a_0'=0$ implies $\mathfrak D(x)>1.01\av x^2\ge1.01$ or a direct contradiction. Hence $G\ge42\nr{\Pi_6 x}^2>42\cdot14443/10240000>.059$. Also
\begin{equation*}
 \mathfrak D(x)\le\frac{102400}{143}\nr{x-1}^2
 \le\frac{102400\,V}{143[.8934(1+.8934)]^2}<260\cdot.99999V .
\end{equation*}
Consequently the 68 records with $\theta>260\gamma$ are impossible. On the 67 resulting rectangular pieces $s\ge1.004625$ and $V>.0058022$. After cutting at the two indicated interior values of $s$, the bounds from \eqref{Vbox}, the restricted range test and the general lower bound are
\begin{equation*}
\begin{array}{c|ccc}
 s &[1.004625,1.005]&[1.005,1.0059]&[1.0059,1.015]\\\hline
 V>&.0058022&.0061855&.0073051\\
 V_6/V>&.78&.73&.68
\end{array}
\end{equation*}
Each column gives $V_6>.0045$.

Finally in the last family $\gamma=\omega=0$. Use $P_2\ge L^2\PP$ in \eqref{output3} to obtain \eqref{tauexact}. Only the two weights of \fn{extra} enter $\mu_0$. The coefficient stored at index 22, counting from zero, is already $2\theta$.
\end{proof}

\begin{corollary}\label{ratio3}
In these 40 boxes a nonball solution has $\PP/G<.104211$. Twenty-four of the 146 curvature records already exclude their entire domains.
\end{corollary}
\begin{proof}
Put $\underline V=\max(.0058022,v_-)$ and
\begin{equation*}
 C(t)=\frac{3t^3+6t^2+4t+2}{2t^3(t+1)^2},\qquad
 Z_*=C(L)+\frac{1-c_+^{-3}}{\underline V}
 -\frac{(2+L^2)\cdot.68\cdot25}{256c_+^3}.
\end{equation*}
The function $C$ decreases, and $x^3-1+3X/2=C(\rho)X^2$. On the other side $\av{z^3}=1+\av{(z+2)(z-1)^2}$ and $z\ge L^2$. Keeping just degree six in $\nr{z-1}^2$ yields
\begin{equation*}
           \PP/2+G/H\le\av{x^3-y^3}\le Z_* V .
\end{equation*}
Each record has $Z_*>0$. Substitution into \eqref{tauexact} gives
\begin{equation*}
 \PP/G<\widehat a=\frac{a_0'-\tau_* /(HZ_*)}{1+\tau_* /(2Z_*)}.
\end{equation*}
The largest value is strictly below $.104210325$ and 24 values are nonpositive, by rational evaluation in \fn{cover.py}. Since $\PP\ge0$ and $G>0$ these last records are impossible.
\end{proof}

\section{The two reciprocal remainders}\label{end3}

\subsection{A common space for three functions}
Fix a surviving box. Put
\begin{equation*}
 m_0=(c_-+c_+)/2,\quad d_0=(1/c_-+1/c_+)/2,\quad e=(1/c_--1/c_+)/2,
\end{equation*}
\begin{equation*}
 Z=y-d_0,\qquad T=h-2m_0+m_0^2y,\qquad U=x-1+X/2 .
\end{equation*}
In particular $T=m_0^2h(y-1/m_0)^2\ge0$ and $U=B(\rho)X^2$ with $B(t)=(t+2)/(2t(1+t)^2)$. For each positive even degree,
\begin{equation}\label{xyT}
 Z_j=\xi_j X_j,\qquad x_j=U_j-X_j/2,\qquad h_j=T_j-m_0^2\xi_j X_j,\qquad
 \xi_j=r_j/c .
\end{equation}
We describe the rows in the last test. All moment coordinates are \emph{integrals}. Write
\begin{equation*}
 [F,G]_0=\av{FG}-\av F\av G,\qquad [F,G]_1=\av{\nabla F\cdot\nabla G}.
\end{equation*}
The spectral representation is obtained by summing $\av{F_jG_j}$ over positive degrees with weights $1,\lambda_j$, respectively. For reference the coordinate order, starting at zero, is
\begin{center}
\begin{tabular}{@{}cl@{}}
\toprule
Indices&Values\\\midrule
$0$--$5$&$[\,\cdot,\cdot\,]_0$ on $XX,XU,UU,XZ,UZ,ZZ$\\
$6$--$11$&$[\,\cdot,\cdot\,]_1$ on the same pairs\\
$12$--$14$&$\nr{X_2}^2,\av{X_2U_2},\nr{U_2}^2$\\
$15$--$17$&$V_6,0,\av U^2$\\
$18$--$21$&$[\,\cdot,\cdot\,]_0$ on $XT,UT,ZT,TT$\\
$22$--$25$&$[\,\cdot,\cdot\,]_1$ on the same pairs\\\bottomrule
\end{tabular}
\end{center}
In particular $\av{UT}-[U,T]_0=\av U\av T$. Replacing either side by a full second moment would change the test.

\subsection{Constraints on the means}
We have $\av X=0$, $|\av Z|\le e$ and $0\le\av U\le B(.8934)\cdot.021296<.01$. These give
\begin{equation*}
 \begin{aligned}
 0&\le\av{Z^2}-[Z,Z]_0\le e^2,& |\av{ZU}-[Z,U]_0|&\le e\av U,\\
 0&\le\av{UT}-[U,T]_0\le.01\av T,& |\av{ZT}-[Z,T]_0|&\le e\av T .
 \end{aligned}
\end{equation*}
Use the analogous identities for $X$ against $X,U,Z,T$, the exact square for $U$, and $\av{T^2}\ge[T,T]_0$. The gradients for these rows are
\begin{equation*}
       \nabla X=-2\rho^3 a,\quad \nabla U=(1-\rho^3)a,\quad
       \nabla Z=q,\quad \nabla T=(m_0^2-h^2)q .
\end{equation*}
For the refined bounds on the means put
\begin{equation*}
 V_-=\max\left(.0058022,\frac{u^2-1}{g_1(H)}\right),\quad
 V_+=\min\left(.021296,\frac{v(v^2-1)}{g_1(L)}\right).
\end{equation*}
Then $B(H)V_-\le\av U\le B(L)V_+$. Put $\eta=.68(5/16)^2+.32/4$ and $\epsilon=\max_\pm|1/c_\pm-1/m_0|$. By \eqref{xyT}, \eqref{V6}, and $|r_j|\le1/2$ on positive even degrees,
\begin{equation*}
 \frac{m_0^2 L\cdot.68(5/16)^2V_-}{c_+^2}
 \le\av T\le m_0^2 H\left(\eta V_+/c_-^2+\epsilon^2\right).
\end{equation*}
Indeed $\av{(y-1/m_0)^2}=\Var(y)+(1/c-1/m_0)^2$.

For each of $(Z,U),(Z,T),(U,T)$ multiply the two possible nonnegative distances from one mean to its endpoints by the two distances for the other. Use $[F,G]_0$ to express the mean product. For a mean $u_*\in[l,r]$ use $u_*^2\le(l+r)u_*-lr$ and $u_*^2\ge2tu_*-t^2$ at either endpoint and the midpoint. The basic test instead uses $.01\av U\ge\av U^2$ and the three lower tangents at $.003,.005,.007$. All of these bounds apply to means.

\subsection{The ordinary integral rows}
Use \eqref{cov}, \eqref{V6}, \eqref{pressureineq}, \eqref{gram3}, $\PP\ge0$, $D_1\ge0$ and the two bounds on $\PP$ in \eqref{tauexact} with and without its $\tau_* V$ term. A subbox inherits $(a_0',\tau_*)$ from its parent. When a whole original box is tested use $(.104211,0)$ by Corollary~\ref{ratio3}. The two forms of \eqref{area3} use lower and upper bounds $L/(L+H),1/2$ on the reciprocal denominator. In addition use
\begin{equation*}
 V_2\le(4/5)(v^3-1)\av{a_g},\qquad
 \nr{U-a_g/5}^2\ge\nr{U_2+X_2/2}^2 .
\end{equation*}
The latter follows by projecting onto degree two. The scalar bounds on $\av{\rho^3}$ use $\CC\in[C_-,C_+]$ and
\begin{equation*}
 2t-t^2\av y\le c\le c_-+c_+-c_-c_+\av y.
\end{equation*}
Use $t=1,1/c_-,1/c_+$, and also $c_-,m_0,c_+$ for the stronger test.

On $1/H\le y\le x\le1/L$ let $P$ run over monomials of prescribed total degree in the three nonnegative functions
\begin{equation*}
          (1/L-x,\ x-y,\ y-1/H)/(1/L-1/H).
\end{equation*}
Test the two trace inequalities by $P,y^2P$, respectively. This gives
\begin{equation*}
 \av{2xP-\nabla P\cdot a}\ge0,\qquad
 \av{2yP+\nabla P\cdot q+2hP|q|^2}\ge0 .
\end{equation*}
Use also $P$ times $1/L^2-x^2-|a|^2$ and $H^2y^4-y^2-|q|^2$. Finally include the 17 kernels from Lemma~\ref{circlepos}. Their rows consist of $1+2\av U+\av U^2$ and the weighted sum of $\nr{U_j-X_j/2}^2$ for $j>0$.

\subsection{Transferring the two polar measures}\label{charts}
We describe how to retain information in \eqref{div1} and \eqref{div2} beyond their constant and linear tests. Use
\begin{equation*}
       \phi=[6(F-1)]^i(R^2-F^2)^j,\qquad
       i+j\le d,\quad j\le2,
\end{equation*}
for $F=x,h$, and subtract each right side from its left side. The coefficient of $dS_F$ is converted to an ordinary integral by \eqref{Schange}. Put $R=R_x$, $S=1/R_h$. Then
\begin{equation*}
 1/H\le S\le y\le x\le R\le1/L,\qquad
 |a|^2=R^2-x^2,\quad |q|^2=y^4/S^2-y^2 .
\end{equation*}
The terms are functions on three copies of the same triangle. The main integral uses $(x,y)$, the others use $(R,x)$ or $(y,S)$. For example $\int\phi(x,R)\dd S_x$ becomes $\av{y^3\phi(S,y)/S}$, while $\int\phi(h,R_h)\dd S_h$ becomes $\av{R\phi(1/R,1/x)/x^3}$. Both $dP_h,dD_h$ are transferred to the $(R,x)$ triangle by \eqref{swap}. For an ordinary integrand $J(R,x)$, move $J(x,x)$ to the main term and retain $J(R,x)-J(x,x)$ in its original coordinates. Likewise move $J(y,y)$ out of $J(y,S)$. One may transfer a polynomial in $x$ or $y$, alone or multiplied by the corresponding squared gradient, between the main and the appropriate other integral. We use powers of $6(x-1)$ and $6(y-1)$ up to the recorded degree.

In the last family use also \eqref{div2} with $t=(R_F-F)/(R_F+F)$ and $\phi=(10t)^j/(R_F+F)^3$, $0\le j\le3$. The ordinary term is $10^j[(j+2)t^{j+1}+(j+1)t^{j+2}]$ and $3\phi+w_F\phi_2/R_F=(2j+3)F\phi/R_F$. Thus in side coordinates $(u,v)$ write $p=u+v$, $d'=u-v$ and
\begin{equation*}
 A=\frac{10^j}{64}(d')^j p^{3-j},\quad C=A v/u,\quad
 B=A d'p((j+2)p+(j+1)d').
\end{equation*}
After multiplying the side coefficients by the common positive factor $p^6/64$ in their own coordinates, the two additional rows read
\begin{equation*}
 (B,0,-A,-(2j+3)C),\qquad (0,B,-(2j+3)A,-C)
\end{equation*}
in the order of the two ordinary and two curvature terms. This scaling is only for checking signs after combination.

\subsection{The final test}
Combine the inequalities with nonnegative coefficients and the identities with arbitrary coefficients. The four matrix weights must satisfy the positive semidefiniteness condition preceding \eqref{gram3}. Let $a_i$ denote the resulting moment coefficients. The scalar coefficient $a_{17}$ is required to be nonpositive. At degree $j>0$, use $t=1/\lambda_j$ and abbreviate the three coefficients in a common real orthonormal basis by $X,U,T$. Set $Y=\xi_j X$ and
\begin{equation*}
 \mathbf S=(X^2,XU,U^2,XY,UY,Y^2),\qquad
 \mathbf D=(XT,UT,YT,T^2).
\end{equation*}
The form divided by $\lambda_j$ is
\begin{align}
 &\sum_{i=0}^5(ta_i+a_{i+6})\mathbf S_i
 +\sum_{i=0}^3(ta_{18+i}+a_{22+i})\mathbf D_i \nonumber\\
 &\quad+t\mathbf1_{j=2}(a_{12}X^2+a_{13}XU+a_{14}U^2)
 +t\mathbf1_{j=6}a_{15}X^2+t b_j(U-X/2)^2,\label{finalform}
\end{align}
where $b_j$ is the sum of the weighted circle multipliers. In the two-variable test omit $T$ and all terms containing it.

\begin{test}\label{lasttest}
Require \eqref{finalform} to be negative definite. Negate the combined spatial terms. Require each of the two ordinary side coefficients and the coefficients against $dP_x,dD_x$ to be nonnegative. Write the main term as
$w+A|a|^2+B\,a\cdot q+D|q|^2$ and put $\delta=y(x-y)$. Multiply
\begin{equation*}
            (w+B\delta,A,B,D,A\delta,D\delta)
\end{equation*}
by a common positive monomial clearing denominators. For every vector $(v,p,k,d,f,g)$ of corresponding Bernstein coefficients require
\begin{equation}\label{bern}
     p,d,f,g\ge0,\qquad k+2\sqrt{pd}\ge0,\qquad v+2\sqrt{fg}>0 .
\end{equation}
\end{test}

\begin{lemma}\label{validtest}
A passing test excludes its entire box, including solutions without boundary regularity.
\end{lemma}
\begin{proof}
The Bernstein basis is nonnegative and sums to one. Concavity of the geometric mean extends \eqref{bern} from coefficients to values. Cancel the common positive factor. Since $a\cdot q\ge\delta\ge0$,
\begin{equation*}
 w+A|a|^2+B\,a\cdot q+D|q|^2
 \ge w+(2\sqrt{AD}+B)\delta>0 .
\end{equation*}
For the sign before negation, adding the transfer identities changes nothing on a smooth polar pair. The ordinary main integral then bounds the original integral from above, since each remaining side term is nonpositive. More precisely, if $L$ denotes the original integral expression and $C$ the main part of the added identities, then $\av L\le\av{L+C}$ since the side part is nonpositive. This inequality passes to the limit by Section~\ref{smooth}. It does not use \eqref{main} on the approximants. On the solution, the spectral and mean terms are nonpositive by \eqref{finalform} and the test on $a_{17}$. Hence the entire combination is strictly negative, contrary to its construction.
\end{proof}

\begin{proof}[Proof of Theorem~\ref{mainthm} in dimension three]
By Proposition~\ref{bounds3} and Corollary~\ref{ratio3} the 40 initial boxes suffice and 24 curvature records are excluded. Test~\ref{lasttest} with two variables passes for 81 further domains, consisting of 7 initial boxes, 60 full curvature records and 14 subboxes. Their complement is covered by 42 rectangles meeting 51 remaining records in their interiors. Each of those 51 passes the three-variable test on its full domain. These finite assertions are checked as described next. Direct closed-box coverage leaves no point. The normalized body is therefore the ball. Applying the inverse linear map proves the assertion.
\end{proof}

\section{Verification in dimensions three through five}\label{verification}
\subsection{Arithmetic and coverage}
The calculations in dimensions three through five use decimal strings as rational numbers. Outward square roots are obtained by integer square root after rescaling. For example, for rational $q\ge0$ the value
$10^{-10}\lfloor\sqrt{\lfloor 10^{20}q\rfloor}\rfloor$ is a lower bound and adding $10^{-10}$ gives an upper bound. All coefficients of the Legendre and Chebyshev polynomials can be computed by recurrence. Polynomial integration with the measure $dt/2$ on $[-1,1]$ uses the moments $1/(2j+1)$ in degree $2j$ and zero in odd degrees.

A family of closed boxes covers a target box if the following recursion succeeds. Split its first interval at all endpoints of the corresponding intervals in the family. On every resulting closed interval retain the family members containing the whole interval, delete that coordinate and repeat. The zero-dimensional test asks for a nonempty list. The product of the subdivisions covers the original box including its boundary. A second operation cuts out an intersection one coordinate at a time, keeping both faces in the residual rectangular cover. It can only enlarge the set still to be tested. In particular discarding an empty interior intersection in this operation loses no candidate. For the curved initial domain in dimension three, use on each strip $k'\le k\le k''$ the outer range $\max(1,1/C_+)\le s\le 1/l(k')$. Equality at the upper endpoint is impossible for a nonball. The corresponding sweeps in dimensions four and five were specified in Section~\ref{records}.

\subsection{Reconstruction of the direct tests}
In \fn{proofs/three}, the programs \fn{common.py}, \fn{radial.py} and \fn{cover.py} implement Sections~\ref{pre3} and~\ref{physical3} and the closed covers. The program \fn{direct.py} checks Test~\ref{lasttest} for the two lists of integer vectors in the raw data directory. Every vector is an integer multiple of a rational functional, with its positive denominator stored separately. The first ten entries multiply identities, beginning with $\av X=0$, the three pairings of $X$ and the six gradient pairings in the first group of coordinates. All weights up to the end of the circle tests after these ten are nonnegative. The final transfer coefficients are unrestricted. The code forms the integrands in a polynomial ring with $\rho,h$ as separate generators, eliminates them by substitution and checks that each gradient product and each spectral moment appears linearly.

The first degree field is the degree of the trace tests, with 10 added when the stronger mean bounds are used. In the second field $k\le3$ indicates $d=k$ in Section~\ref{charts}, while $k=4,5$ gives $d=k-2$ with the additional half-angle terms. The next field is the largest degree of a polynomial moved between ordinary integrals. The fourth gives the final Bernstein degree $N$.

For $j=2,4,\ldots,160$ put $p=r_j/c_-$ and $q=r_j/c_+$. The three Bernstein matrices for the dependence on $\xi_j$ are obtained by substituting
\begin{equation*}
    (\xi_j,\xi_j^2)=(p,p^2),\quad ((p+q)/2,pq),\quad (q,q^2).
\end{equation*}
The cone of negative definite matrices is convex. For all $j\ge162$ there is no circle term. Use the two segments from zero to $\pm|r_{160}|/c_-$ and the two endpoints $0,1/(162\cdot163)$ for $t$ in \eqref{finalform}, which is affine in $t$. This gives $80\cdot3+2\cdot2\cdot3=252$ matrices per record. For a form $AX^2+BXU+CU^2+DXT+EUT+FT^2$ the tests are
\begin{equation*}
 A<0,\quad 4AC>B^2,\quad 4ACF+BDE-AE^2-CD^2-FB^2<0 .
\end{equation*}
Use the first two for the two-variable form. The sums converge by $H^1$ regularity.

For the ordinary terms put $a=1/H$ and $b=1/L-a$. In every triangle substitute $(a+bt,a+bts)$ for its coordinates. The unit square maps onto the closed triangle. Following multiplication by a common positive monomial, the Bernstein coefficient at $(i,j)$ of $\sum p_{uv}t^us^v$ is
\begin{equation*}
   \sum_{u\le i,\ v\le j}p_{uv}
       \frac{\binom{i}{u}\binom{j}{v}}{\binom{N}{u}\binom{N}{v}} .
\end{equation*}
The same positive denominator is used for all six entries in \eqref{bern}. For instance the last strict test is $v>0$ or $v^2<4fg$. In particular equality in the latter comparison alone does not pass.
\begin{center}
\begin{tabular}{@{}lrrrr@{}}
\toprule
Variables&Records&Spectral matrices&Main vectors&Side coefficients\\\midrule
$X,U$&81&20,412&206,993&827,972\\
$X,U,T$&51&12,852&526,100&2,104,400\\\bottomrule
\end{tabular}
\end{center}
The two tests of trace degree five cover the last two rectangles, both with $1.005\le s\le1.0075$. Their radius intervals can start at zero since $r_*\ge L$. The closed-box recursion also verifies coverage directly, independently of the order of subtraction.

The checks in part A of the supplement cover $57{,}846+4{,}100+944=62{,}890$ radial intervals, in addition to the direct polynomial tests. The two calculations in dimensions four and five are followed by a separate sweep of the endpoints.

\clearpage
\part{Transport, moments and the polar volume}
In this part $n\ge4$ and the scale $I$ is arbitrary. We first compare the two deficits in \eqref{deficits}, then estimate the support deficit of the polar of the normalized intersection body.
\section{Entropy and mean-square support}\label{transport}
We use differential entropy $h_{\rm ent}$ with natural logarithms. The slicing theorem of Klartag and Lehec \cite{KL}, using Guan's estimate \cite{Guan}, gives a dimension-independent bound on the isotropic constant. Here we need an explicit entropy bound and an estimate of the simultaneous loss in mean-square support. We adapt the Gaussian transport argument of Kipp and Milman \cite[Lemmas 2.1 and 2.2, Appendix A]{KM}. The weight in Lemma~\ref{weight} allows us to determine constants for both estimates by scalar inequalities.

Write $Z$ for a standard Gaussian, $T$ for the Brenier map \cite{Br} from its law to the target, and $\tau=DT$.

\subsection{A weighted matrix estimate}
First take a smooth even target with potential $U$ satisfying $\alpha\Id\preceq D^2U\preceq\beta\Id$, $0<\alpha\le\beta$. The regularity results of Caffarelli \cite{CaR} and Cordero-Erausquin and Figalli \cite{CF} justify the local differentiations. We use the truncation in \cite[Appendix A.1]{KM} for integration on $\R^n$. For continuous nonnegative nondecreasing $w$ put
\begin{equation*}
 H(x)=\int_1^x w(u)\frac{\dd u}u,\quad F(x)=\int_0^xw(u)^2\dd u,\quad G(x)=F(x)/x .
\end{equation*}
In a diagonal frame the derivative of a matrix function acts entrywise by its first divided differences \cite[Theorem V.3.3]{Bhatia}. Brackets denote these differences, with the derivative on the diagonal.
\begin{lemma}\label{weight}
In any linear position,
\begin{equation*}
 2\E\|H(\tau)-\E H(\tau)\|_{\HS}^2\le\E\tr G(\tau).
\end{equation*}
\end{lemma}
\begin{proof}
In a diagonal frame write $C_{ijk}=\partial_i\tau_{jk}$, a fully symmetric tensor. Use the nonpositive operator
\begin{equation*}
 \mathcal L v=\tr(\tau^{-1}D^2v)-\nabla U(T)\cdot\nabla v
 =\exp(|x|^2/2)\operatorname{div}\big(\exp(-|x|^2/2)\tau^{-1}\nabla v\big).
\end{equation*}
This is the weighted Laplacian of the transport Hessian metric \cite{Kolesnikov}. Its divergence form follows from the divergence-free cofactor of the Hessian and the Jacobian identity. Differentiating $\log\det\tau=U(T)-|x|^2/2+\mathrm{const}$ twice gives
\begin{equation*}
 \tr(\tau^{-1}D^2 \tau_{ij})-\tr(\tau^{-1}\partial_i\tau\,\tau^{-1}\partial_j\tau)
 =P_{ij}+\nabla U(T)\cdot\nabla\tau_{ij}-\delta_{ij}.
\end{equation*}
Hence $\Id+\mathcal L\tau=P+Q$, where $P=\tau D^2U(T)\tau\succeq0$ and $Q_{ii}=\sum_{jk}C_{ijk}^2/(\tau_{jj}\tau_{kk})$ in this frame. The Dirichlet form of $-\mathcal L$ uses $\tau^{-1}$. Test by $G(\tau)$, discard the $P$ term and integrate by parts. With $x,y,z$ the eigenvalues at $i,j,k$, respectively,
\begin{equation*}
 \E\tr G(\tau)\ge\E\sum_{ijk} C_{ijk}^2
 \left(\frac{G(x)}{yz}+\frac{G[x,y]}z\right).
\end{equation*}
The two-sided contraction bounds give a compact positive spectral interval. The trace test gives square-integrability of $D\tau$, so cutoff and approximation apply also to these $C^1$ functions. Multiply the cyclic sum of coefficients by $xyz$. Then
\begin{equation*}
 \sum_{\rm cyc}\big(F(x)+xyG[x,y]\big)
 =\sum_{\rm cyc}\frac{x+y}2F[x,y]\ge\sum_{\rm cyc}zF[x,y].
\end{equation*}
Indeed $F$ is convex, so for ordered arguments the opposite secant slopes are in reverse order. Pairing them with the opposite arguments minimizes the sum. Cauchy--Schwarz gives $H[x,y]^2\le F[x,y]/(xy)$. Divide by $xyz$ and use tensor symmetry to bound $\E\|D H(\tau)\|^2$ by $\E\tr G(\tau)$. The map $T$ is odd by uniqueness, hence $H(\tau)$ is even. Each centered entry of $H(\tau)$ therefore has Hermite degrees at least two, so its variance is at most half its Dirichlet integral \cite{Janson}. Summing gives the claim.
\end{proof}

\subsection{Choosing a position for a concave test}
Suppose further that $w(0)>0$, $w(x)/x$ is nonincreasing and $w$ has an affine tail with positive slope. There is a positive definite $D$ such that $\E H(\tau_D)=0$, where $\tau_D$ is the derivative of the map to $D_\#\nu$ for the original target $\nu$. To see this, restrict $\delta\Id\preceq D\preceq R\Id$. The eigenvalues of $\tau_D$ lie in $[\delta/\sqrt\beta,R/\sqrt\alpha]$ by the two contraction bounds of Caffarelli \cite{Ca}. For convergent $D$ the odd maps converge locally uniformly by compactness and uniqueness, and derivatives converge weakly in Gaussian $L^2$. The entropy change of variables gives continuity of $\E\log\det\tau_D$. Uniform convexity of $-\log\det$ on this matrix interval upgrades the convergence to strong $L^2$. Thus $J(D)=\E H(\tau_D)$ is continuous.

If $De=\delta e$ for a unit vector $e$, Gaussian integration by parts gives $e^\top\E\tau_D e\le\delta\sqrt{e^\top\Cov(\nu)e}$. For small $\delta$, scalar Jensen applied to the spectral measure gives $e^\top J(D)e<0$. If $De=Re$, Gaussian Poincar\'e gives
\begin{equation*}
 R^2e^\top\Cov(\nu)e\le\E|\tau_De|^2\le(R/\sqrt\alpha)e^\top\E\tau_De .
\end{equation*}
Fixing $\delta$, the positive-slope affine lower bound for $H$ on $[\delta/\sqrt\beta,\infty)$ yields $e^\top J(D)e>0$ for large $R$. Project $D-J(D)$ orthogonally onto the compact matrix interval and take a Brouwer fixed point. Testing projection optimality in the inward directions $\pm ee^\top$ excludes both boundaries. The interior fixed point has $J(D)=0$.

\begin{proposition}\label{ent}
For every full-dimensional even log-concave probability measure $\nu$ on $\R^n$,
\begin{equation*}
 h_{\rm ent}(\nu)-\tfrac12\log\det\Cov(\nu)\ge1.2296n .
\end{equation*}
In particular $a(K)/n<.18934$ for $n\ge4$.
\end{proposition}
\begin{proof}
Use piecewise linear interpolation of the following values and extend the last segment to infinity.
\begin{equation*}
\begin{array}{c|rrrrr}
 x&0&.08&.25&.5&.8\\\hline
 w&.254248&.365123&.476913&.600668&.729678\\[3pt]
 x&1&1.5&2&3&4\\\hline
 w&.811045&1.009007&1.199330&1.745&2.205
\end{array}
\end{equation*}
All intercepts and slopes are positive. Use the position just proved. In an eigenbasis of $M=\E\tau$ write $a_i=M_{ii}$ and $v_i=\E|(\tau-M)e_i|^2$. Jensen gives $H(a_i)\ge0$ and $a_i\ge1$. By Gaussian integration by parts $T(Z)-MZ$ is orthogonal to linear functions. Its odd Hermite expansion starts at degree three. Therefore the $i$th coordinate has variance at most $v_i/3$. Hadamard's inequality gives
$\log\det\Cov(T)\le\sum_i\log(a_i^2+v_i/3)$.

Put $C=.1389$, $d=.5848$, $D_0=.00783$, $B=.18147$, $\eta=.012247$. The scalar comparisons needed are
\begin{align}
 \tfrac12\log(a^2+v/3)&\le C(v+a^2-1)+d(a-1)+D_0
 &&(a\ge1,\ v\ge0),\label{T3}\\
 C(x^2-1)+d(x-1)-\log x&\le B+H(x)^2-G(x)/2+\eta H(x)
 &&(x>0).\label{T4}
\end{align}
For \eqref{T3} maximize the difference at $v=3((6C)^{-1}-a^2)_+$. The branch with $v>0$ is convex in $a$. The other has its maximum at $(\sqrt{d^2+8C}-d)/(4C)>(6C)^{-1/2}$. This leaves that point and $a=1$.

For \eqref{T4} write $w=a+bx$ locally, so that $H=g+a\log x+bx$ and $G=a^2+abx+b^2x^2/3+k/x$. The constants follow from continuity, $F(0)=0$ and $H(1)=0$. Let $J$ be the left side minus the right side plus $B$. Then
\begin{equation*}
 xJ'=2Cx^2+dx-1-(2H+\eta)w+(w^2-G)/2 .
\end{equation*}
Up to $L=10^{-6}$ this is at least $-1-(2H(L)+\eta)a>0$. Above $U=100$ we have $2g+\eta+2a\log U>0$ and
$xJ'\le(2C-5b^2/3)x^2+(d+ab/2)x+|k|/(2x)<0$.
On the other nine pieces direct interval evaluation of $J<B$ with bisection takes 149,033 subintervals at either 200 or 320 bits, as specified in \fn{audit/entropy.py} in the supplement.

Sum \eqref{T3}, use $\sum_i(v_i+a_i^2)=\E\tr\tau^2$ and apply \eqref{T4} to the eigenvalues. Lemma~\ref{weight} cancels the $H^2-G/2$ contribution in the upper bound. Thus
\begin{equation*}
 \tfrac12\log\det\Cov(T)-\E\log\det\tau\le n(B+D_0).
\end{equation*}
Since $B+D_0=.18930$, the entropy formula gives the slightly stronger lower bound $(\tfrac12\log(2\pi e)-.18930)n>1.22963n$. The difference between the entropy and half the log determinant of covariance is invariant under linear changes of variables. The smooth approximation in \cite[Appendix A]{KM} preserves entropy and covariance in the limit in the original position. Apply the result to the uniform law and use the lower Stirling bound for $\Gamma(1+n/2)$ \cite[Section 5.11]{NIST} to get
\begin{equation*}
 a(K)/n\le\tfrac12\log(2\pi e)-1.2296+
 \tfrac12\log(1+2/n)-\log(\pi n)/(2n)<.18934 .
\end{equation*}
Here $n\log(1+2/n)<2<\log(\pi n)$.
\end{proof}

Retaining the gamma factor, the preceding proof gives
\begin{equation}\label{finiteentropy}
 e^{-a(K)/n}\ge e^{1.2296}\Gamma(1+n/2)^{1/n}/\sqrt{\pi(n+2)}.
\end{equation}
The following weaker strict lower bounds follow by evaluation at each integer, with 200-bit enclosures in \fn{checks/bridges.py}.
\begin{equation*}
\begin{array}{c|ccccccc}
 n&90\!:\!99&100\!:\!109&110\!:\!111&112\!:\!115&116\!:\!118&119\!:\!128&129\!:\!138\\\hline
 e^{-a/n}>&.8433&.8422&.842&.84165&.841&.8405&.8398
\end{array}
\end{equation*}
In a position with $\tr C_K=n$ the actual volume radius $A^{1/n}$ has the additional factor $e^{-\delta/n}$.

\subsection{The mean-square support function}
\begin{proposition}\label{support}
In every position of an origin-symmetric convex body,
\begin{equation*}
 a(K)\le p(K)+\frac n2\log\!\left(1+\frac{2.92p(K)}{3n}\right)
 \le\frac{223}{150}p(K).
\end{equation*}
\end{proposition}
\begin{proof}
Choose the mean position $\E\tau=\Id$ of \cite[Lemma 2.1]{KM}, corresponding to $w(x)=x$ and $H(x)=x-1$. Set $t=x-1$, $l(x)=t-\log x$. For $0\le c<1$ and any real $k$ define
\begin{equation*}
 Q_{w,k,c}(x)=2\left(H(x)^2-\frac{(H(x)-kt)^2}{1+ct}\right)-G(x).
\end{equation*}
Matrix Cauchy--Schwarz gives $\|\E H(\tau)\|_{\HS}^2\le\E\tr[(H(\tau)-k(\tau-\Id))^2(\Id+c(\tau-\Id))^{-1}]$, since the mean of the weight matrix is the identity. Lemma~\ref{weight} implies $\E\tr Q_{w,k,c}(\tau)\le0$.

Use $w=t_+^q$, $c=.975$ and the following triples $(q,k,b)$,
\begin{equation*}
 (.5,.36,.2861),\qquad(.75,.28,1.4767),\qquad(2,.12,.0057).
\end{equation*}
They satisfy
\begin{equation}\label{scalar}
 2.92 l(x)+\sum bQ_{w,k,c}(x)\ge t^2,\qquad x>0 .
\end{equation}
To check the scalar inequality, divide by $t^2$ away from zero, using
$l(x)/t^2=\int_0^1 u/(1+ut)\dd u\ge1/[2(1+2t/3)]$ near zero. For $t<0$ the extra terms divided by $t^2$ are $-2bk^2/(1+ct)$. For $t>0$ write $h=H/t$. Then
\begin{equation*}
 Q/t^2=\frac{2(cth^2+2kh-k^2)}{1+ct}-\frac{t^{2q-1}}{(2q+1)(1+t)} .
\end{equation*}
The first fraction increases in $h\ge0$. Expanding the denominator of $\int_0^1 t^qu^q/(1+tu)\dd u$ around $u=1$ gives the lower bound
\begin{equation*}
 h\ge\frac{t^q}{1+t}\sum_{j=0}^{63} b_j\big(t/(1+t)\big)^j,\quad
 b_0=(1+q)^{-1},\quad b_j=jb_{j-1}/(1+q+j).
\end{equation*}
For $q=2$ one can instead use $h=t/2-1+\log(1+t)/t$. The interval check in part A of the supplement uses $10^{-4}\le x\le .99$ on the left and $10^{-5}\le t\le64$ on the right. For $x<10^{-4}$ use $l(x)/t^2\ge-1-\log(10^{-4})$ and $1+ct\ge1-c$. For $.99\le x<1$ use $l/t^2\ge1/2$. For $0<t<10^{-5}$ discard the nonnegative terms of the first numerator and take the maximum of $t^{2q-1}$ at the right endpoint. Finally for $t\ge64$, $h_2\ge.48t$, so the quadratic contribution after subtracting $G/t^2$ is at least $.24t^2$ before the $k$ terms. This dominates $1+\sum 2bk^2+\sum_{q<2} b$ after multiplication by $.0057$. The equality at $t=0$ follows directly.

Writing $\Delta=\E\tr l(\tau)=h_{\rm ent}(Z)-h_{\rm ent}(T)$, \eqref{scalar} gives $\E\|\tau-\Id\|_{\HS}^2\le2.92\Delta$. The degree-three Hermite bound for $T-Z$ shows
\begin{equation*}
 h_{\rm ent}(Z)-h_{\rm ent}(T)+\tfrac12\log\det\Cov(T)
 \le \Delta+\tfrac n2\log(1+2.92\Delta/(3n)).
\end{equation*}
For the density proportional to $\exp(-\|y\|_K^2/2)$ the partition function is $(2\pi)^{n/2}A$, entropy is $h_{\rm ent}(Z)+\log A$ and covariance equals $C_K$, by radial integration. Let $P$ send this law to the mean position. By rotation covariance take $P$ positive definite. Since $\E T Z^\top=\Id$,
\begin{equation*}
 \tr P^{-1}=\E Z\cdot P^{-1}T\le
 \sqrt{\E h_K(Z)^2\,\E\|P^{-1}T\|_K^2}=n\sqrt{\av{h_K^2}} .
\end{equation*}
Thus $-\log\det P\le(n/2)\log\av{h_K^2}$, giving $\Delta\le p(K)$.

For nonsmooth gauges first take Moreau envelopes of the potential, convolve with even smooth mollifiers and add positive quadratic terms tending to zero. The approximants have two-sided quadratic bounds uniform up to additive constants. Dominated convergence gives convergence of entropy, covariance and the expected squared original gauge in the original position. The same trace comparison gives $\Delta_i\le p(K)+o(1)$, without requiring convergence of the mean positions. Finally use $\log(1+x)\le x$.
\end{proof}

\section{A fourth cumulant estimate}\label{stein}
We use the quadratic variance theorem of Letwin \cite[Theorem 1.2]{Letwin} in the form
\begin{equation}\label{letwin}
 \Var(Y^\top QY)\le8\|Q\|_{\HS}^2
\end{equation}
for isotropic log-concave $Y$ and symmetric $Q$. Indeed $\E|\nabla(Y^\top QY)|^2=4\|Q\|_{\HS}^2$ by isotropy, and the cited theorem bounds variance by twice this energy. Denote the fourth cumulant of an isotropic law by $\kappa_4$, subtracting the three products of Kronecker deltas from the fourth moment.
\begin{proposition}\label{fourth}
Every isotropic even log-concave law satisfies
$\|\kappa_4\|_{\HS}^2<28.223n$.
\end{proposition}
\begin{proof}
Start with a smooth target in mean position as above. In this section write $A=\tau-\Id$, $B=\int_0^1 P_r A\dd r$, with $P_r$ Gaussian averaging at correlation $r$, and $M=\E AB$. On each even Hermite degree $d\ge2$, $B_d=A_d/(d+1)$. Orthogonality therefore gives
\begin{equation*}
 M=\E BA\succeq0,\qquad \E A^2\succeq3M,\qquad M\succeq3\E B^2 .
\end{equation*}
The Gaussian covariance identity \cite{Janson,NP}, applied to $T_i$ and $\varphi(T)$, gives
\begin{equation*}
 \E T_i\varphi(T)=\E\sum_j\mathcal T_{ij}\partial_j\varphi(T),\qquad
 \mathcal T=(\Id+B)\tau,\qquad S=\E\mathcal T=\Cov(T)=\Id+M.
\end{equation*}
Indeed on degree $d\ge1$ differentiation contributes $d$ in the integrated gradient product, cancelled by $\int_0^1 r^{d-1}\dd r$. Thus the conditional expectation of $\mathcal T$ given $T$ is a Stein kernel in the sense of \cite{LNP}. No symmetry of this matrix is needed.

\term{A moment problem}
Write $m_{ij}=n^{-1}\E\tr(A^iB^j)$, $z_2=n^{-1}\tr M^2$. Use the abbreviations
\begin{equation*}
 \begin{aligned}
 (V,m,W)&=(m_{20},m_{11},m_{02}),\\
 (S_3,T_3,U,Z_3)&=(m_{30},m_{21},m_{12},m_{03}),\\
 (D,J,F,B_4)&=(m_{40},m_{22},m_{13},m_{04}).
 \end{aligned}
\end{equation*}
For eigenbases $u_i,v_j$ of $A,B$ give the eigenvalue pair $(a_i,b_j)$ weight $|u_i^\top v_j|^2/n$ and average over the Gaussian. This probability measure on $[-1,\infty)^2$ has moments $m_{ij}$. Its moment matrix $\mathcal H$ for $(1,a,b,a^2,ab,b^2)$ is positive semidefinite. Three further positive semidefinite matrices are
\begin{equation*}
 \mathcal A=\begin{pmatrix}(1+V)/3-2V&V-3m\\V-3m&m-3W\end{pmatrix},\enspace
 \mathcal B=\begin{pmatrix}z_2&m\\m&1\end{pmatrix},\enspace
 \mathcal C=\begin{pmatrix}m-3W&U-3Z_3\\U-3Z_3&\frac43(F-\frac52B_4+z_2/6)\end{pmatrix}.
\end{equation*}
For $\mathcal A$ apply the even spectral gap to linear combinations of $A,B$. The derivative bound in Lemma~\ref{weight} with $w=x$ gives the upper bound $(1+V)/3$ for the first derivative energy. The other two entries before subtracting twice the covariance are $V-m,m-W$, since $-\mathcal L_0B=A-B$ for the Gaussian generator $\mathcal L_0$. The second matrix follows from Cauchy--Schwarz.

For the third put $C=B-q\Id$. Test $-\mathcal L_0 B$ by $C^3$. The divided difference inequality $x^2+xy+y^2\ge3(x+y)^2/4$ bounds the pairing below by $3/4$ of the derivative energy of $C^2$. Apply the even spectral gap and use $\tr((\E B^2)^2)/n\le z_2/9$. This yields
\begin{equation*}
 F-B_4-3q(U-Z_3)+3q^2(m-W)
 \ge\tfrac32(B_4-z_2/9-4qZ_3+4q^2W).
\end{equation*}
The inequality for all real $q$ gives $\mathcal C\succeq0$ by rescaling. All integrations hold first on the bounded spectral interval of the smooth problem. Finally $w=x^2+l x$ in Lemma~\ref{weight} gives, after dropping the variance of $A^2/2$,
\begin{equation*}
 R_l:=\frac{1+6V+4S_3+D}5+\frac{l(1+3V+S_3)}2+
 \frac{l^2(1+V)}3-2((1+l)^2V+(1+l)S_3)\ge0
 \quad(l=1,2).
\end{equation*}

\term{The scalar fourth moment}
For $w=x[(x-b)_++a]$ use $Q_{w,k+a,c}$ from Proposition~\ref{support}. Choose $(10^4\lambda,100b,100a,100c,100k)$ as the rows of
\begin{equation*}
 \begin{pmatrix}3020&60&50&70&35\\22924&80&50&70&20\\11917&80&50&85&20\\5800&100&50&85&10\end{pmatrix}.
\end{equation*}
Then $.48+1.60967t-x^2t^2+\sum \lambda Q_{w,k+a,c}(x)\ge0$ for $t=x-1$, $x>0$. This can be checked by clearing $x\prod(1+ct)$ and bounding the degree-nine polynomials by Bernstein coefficients. Independently, \fn{checks/bridges.py} integrates each branch symbolically and counts roots of the reduced numerator and denominator on the four intervals separated by $.6,.8,1$. Neither has a root and both are positive at each left endpoint. Thus $D+2S_3+V\le.48$. Since $V\le.2$ and $a^4\le a^2(1+a)^2+a^2$ on $a\ge-1$, $D\le.68$. Averaging contracts the fourth Schatten norm, hence $B_4\le D$. H\"older and $z_2\le D/9$ bound all moments through degree four and $z_2$ in absolute value by one.

\term{Whitening}
Put $X_0=A+B$, $R_0=BA-M$. Then $\mathcal T-S=X_0+R_0$ and $\E X_0^2\succeq16M/3$ by $(1+r)^2\ge16r/3$ on $0\le r\le1/3$. In an eigenbasis of $M$ put $L=(1+m_i)(1+m_j)$ for its eigenvalues $m_i,m_j$. For $k=.23$, completing squares gives
\begin{equation*}
 (x+y)^2/L\le x^2+2xy+(1+k)y^2-
 \frac{k(L-1)}{k+(1+k)(L-1)}x^2 .
\end{equation*}
Apply this to the entries of $X_0,R_0$. Concavity bounds the last coefficient below by $(g(m_i)+g(m_j))/2$ for $g(t)=2kt/[k+2(1+k)t]$. Symmetry of $X_0$ and the tangent at $c=.06$ to the convex function $tg(t)$ give
\begin{align*}
 n^{-1}\E\|S^{-1/2}(\mathcal T-S)S^{-1/2}\|_{\HS}^2
 &\le V+2m+W+2(T_3+U)+(1+k)(J-z_2)\\
 &\quad-\tfrac{16}3[g(c)m+cg'(c)(m-c)]=:\mathcal J.
\end{align*}
Add the six nonnegative quadratic forms specified in \fn{BP5_Stein_85_Exact.py}, three for $\mathcal H$ and one for each of $\mathcal A,\mathcal B,\mathcal C$. Add also $.223690795(.48-D-2S_3-V)+.032160621R_1+.080194043R_2$. The result is affine in the twelve moments of degrees two through four and $z_2$. Its constant term plus the sum of absolute coefficients gives the exact bound
\begin{equation*}
 \mathcal J\le\frac{12280503740131517070967}{31329000000000000000000},
 \qquad 72\mathcal J<28.223 .
\end{equation*}
All entries and arithmetic here are rational.

Set $Y=S^{-1/2}T$, $\widehat T=S^{-1/2}\mathcal TS^{-1/2}$ and
$L_{ijkl}=\E[(\widehat T_{ij}-\delta_{ij})(Y_kY_l-\delta_{kl})]$.
By \eqref{letwin} and duality in the last two indices,
$\|L\|^2\le8\E\|\widehat T-\Id\|^2$. Test the Stein identity by the cubic monomials of $Y$ to express $\kappa_4$ as the sum of three permutations of $L$. This gives $9\cdot8n\mathcal J$ as an upper bound. Whitening a different linear position only rotates the result. For general even log-concave targets approximate as before, with a common linear lower growth bound on the potentials up to an additive constant. Fourth moments and covariance converge. The same rational bound retains a strict margin in the limit.
\end{proof}

\begin{corollary}\label{angular}
For the whitened uniform law $Y$ of $K$, let $\operatorname{STF}$ denote orthogonal projection onto symmetric trace-free tensors. Then
\begin{equation*}
 \|\operatorname{STF}\E Y^{\otimes4}\|^2
 \le28.223n\left(\frac{(n+1)(n+2)}{(n+3)(n+4)}\right)^2 .
\end{equation*}
\end{corollary}
\begin{proof}
Compare with the density proportional to $\exp(-\|x\|_K)$. Both laws have the same cone direction and independent gauge radius. The unwhitened moments of that radius of order $j$ are $n/(n+j)$ and $\Gamma(n+j)/\Gamma(n)$ respectively. The ratio of the fourth moments after dividing by squared second moments is $(n+3)(n+4)/[(n+1)(n+2)]$ for the exponential law relative to the uniform law. The trace-free projection kills all Gaussian pairings. Apply Proposition~\ref{fourth} to the whitened exponential law.
\end{proof}
This implies the bound with $288/7$ in place of $28.223$ used for the fourth-order input in dimensions 86--89. Mixed constraints will follow from the separate comparisons in Section~\ref{angularcost}.

\section{The geometric output of the section transform}\label{output}
Let $J$ have radial function $z=\F f$ and put $L=J^\circ$. For a solution of \eqref{main} the identity $h_K=(c/I)/z$ gives $K=(c/I)L$ directly from the polar formula. Consequently $p(K)=p(L)$. For estimates using convexity of $J$ one can use $J=(c/I)K^\circ$ on solutions. Throughout this section $L$ denotes a body.

\subsection{The balanced position and tensor coefficients}
When the maximization in Lemma~\ref{scales} is restricted by $\ell\Id\preceq C_K\preceq u\Id$, $\tr C_K=n$, with $\ell<1<u$, the feasible linear images form a compact family. With $X=\sqrt n\,\theta$, $\mu=f\,d\sigma$, write $F=\E_\mu XX^\top$. The first variation of $\log(I/A^{m/n})$ along $\exp(tB)$ for symmetric $B$ is $\tr[(\Id-F)B]/n$. Subsequent rescaling to restore the trace has no effect. Here is a sufficient condition for an interior maximizer. If $F_{ee}>1$ on all upper active unit eigenvectors and $F_{ee}<1$ on all lower active ones, an active eigenvalue can be moved inward. Indeed take $B$ equal to minus the upper projector or plus the lower projector. The first variation is positive. Trace adjustment makes all active eigenvalues move strictly inward when the opposite endpoint is active as well. The other eigenvalues remain feasible for small changes. Hence there is no active eigenvalue, so $F=\Id$ by stationarity. The two strict signs will be verified in Section~\ref{interior}.

In either unrestricted or interior balanced position choose $\tr C_K=n$ and write $t=\rho$, $b=I/A$. Then
\begin{equation*}
 \E_\mu XX^\top=\Id,\quad \E_\mu t=\E_\mu t^3=1/b,\quad
 C_K=b\E_\mu t^3XX^\top,\quad \Pi_2 z=0 .
\end{equation*}
For even $j\ge4$ set $T_j=\operatorname{STF}\E_\mu X^{\otimes j}$ and $d_j=\prod_{i=0}^{j-1}(n+2i)$. Spherical integration gives
\begin{equation*}
 \Pi_j z(\theta)=r_j\frac{d_j}{n^{j/2}j!}T_j[\theta^{\otimes j}],
 \qquad W_j:=\|\Delta\Pi_j z\|_2^2=
 \frac{\lambda_j^2r_j^2d_j}{n^j j!}\|T_j\|^2 .
\end{equation*}
Separate a standard Gaussian into radius and direction and apply Isserlis' formula \cite{Isserlis}. This gives the order-$2j$ spherical moment as the sum of pairings divided by $d_j$. Only the $j!$ cross pairings survive the trace-free projection. Thus
\begin{equation*}
 \|\Delta z\|_2^2=\sum W_j,\qquad
 \|\nabla z\|_2^2=\sum W_j/\lambda_j,\qquad
 \|z-1\|_2^2=\sum W_j/\lambda_j^2 .
\end{equation*}
These identities explain the distinct weights assigned to a common spectral tail.

\subsection{A parallel-body comparison}
Here is one geometric step used to turn moment bounds into an estimate on $p(L)$.
\begin{lemma}\label{parallel}
Suppose $J$ is smooth, strictly convex with positive curvature, $z=\rho_J\ge1/2$ and $\av z=1$. Write $H=h_J$, $d=H-z$, $D=\nabla^2_S z$. Let $\epsilon>0$, $\eta=1/(1+\epsilon)$, $\Gamma=-\log(1-\eta)-\eta$. Take $q\ge3$ with $(q-2)\Gamma\ge\eta^2$, $w=\min(1,z^q)$ and $B=\av w$. Then
\begin{align}
 p(L)\le{}&4n\av{(z-1)^2}+\frac{q^2\av{(z-1)^2}}{B^2}\nonumber\\
 &+\frac{nq\av{(z-1)^2}+\av{|\nabla z|^2}+
 \Gamma\av{\|D\|_{\HS}^2}+n(1-\eta)\av{wd}}{B}.\label{parallelout}
\end{align}
\end{lemma}
\begin{proof}
The support of $L+\epsilon B_2^n$ is $Q=z^{-1}+\epsilon$. Its boundary point $y=Q\theta+\nabla Q$ has gauge in $L$ at most $1+\epsilon H$. The radial projection has Jacobian $Q\det(\nabla^2 Q+Q\Id)/|y|^n$, obtained by multiplying the area element by $Q/|y|^n$ \cite{HLYZ,Schneider}. Thus radial integration bounds $A(L)$ below by the average of $(Q/(1+\epsilon H))^n$ times the determinant of $\Id+\nabla^2 Q/Q$. This matrix dominates both $\epsilon\Id/Q$ and $\Id-D/[z(1+\epsilon z)]$. Order the eigenvalues and apply the min--max principle. With $d_i$ the eigenvalues of $D$ we obtain
\begin{equation*}
 A(L)\ge\left\langle
 \left(\frac{1+\epsilon z}{z(1+\epsilon H)}\right)^n
 \prod_{i=1}^{n-1}\left(1-\frac{\min(d_i/z,1)}{1+\epsilon z}\right)
 \right\rangle .
\end{equation*}
The negative log of the power factor is at most $n(z-1+(1-\eta)d)$. For $z\le1$ apply $\log x\le x-1$ to $z+\epsilon zd/(1+\epsilon z)$. For $z\ge1$ split off $\log z$ first.

Set $U(t)=-\log(1-t)-t$. Since $U(t)/t^2=\int_0^1 u/(1-ut)\dd u$ increases for $t<1$, each remainder multiplied by $w$ is at most $\Gamma d_i^2$. For $z<1$ this uses $z^{q-2}U(t_z)\le\Gamma$ for $t_z=1/(1+\epsilon z)$. Its derivative with respect to $\log z$ is $z^{q-2}[(q-2)U(t_z)-t_z^2]\ge0$ by the hypothesis on $q$. For the linear term remove the upper truncation. The resulting average is bounded by $\av{|\nabla z|^2}$ using integration by parts and $(w/[z(1+\epsilon z)])'\ge-1$.

Apply logarithmic Jensen with probability density $w/B$. Its relative entropy is at most $\Var(w)/B^2\le q^2\av{(z-1)^2}/B^2$. Also $\av{w(z-1)}\le q\av{(z-1)^2}$. Finally $z^{-2}-1+2(z-1)=(z-1)^2(2z+1)/z^2\le8(z-1)^2$ gives the first term of \eqref{parallelout}.
\end{proof}
\term{Passage to nonsmooth solutions in this comparison}
For $n\ge4$ the function $z$ is positive and Lipschitz, and $z\in H^2$ by the Funk multipliers and $f\in H^1$. Thus $1/z\in H^2$ by the chain rule with bounded first derivatives. Approximate the support function $1/z$ of $L$ by convolution with a smooth positive approximate identity on the rotation group and add a constant tending to zero from above. These support functions have positive radii of curvature, converge uniformly and in $H^2$, and have uniformly bounded Lipschitz constants. Their gradients converge strongly in $L^4$ by interpolation. Reciprocals therefore converge in $H^2$ by the chain rule. Rescale them to have mean one. The corresponding polar bodies converge in Hausdorff distance, so their support functions converge uniformly as well. If the radial lower bounds are $1/2-o(1)$, use $\sup (2z+1)/z^2\le8+o(1)$ in the last estimate. This proves the integrated comparison in the limit.

\section{An interior maximizing position}\label{interior}
We verify the interior property used in the high-dimensional comparison, using \eqref{letwin} and the entropy estimate. Write $N$ for the actual dimension. Use either $(n,h)=(90,1.81)$ or $(130,1.74)$ and take any $N\ge n$. Maximize as in Section~\ref{output} with
\begin{equation*}
 S=C_K,\qquad \tr S=N,\qquad l\Id\preceq S\preceq h\Id,\qquad l=.45 .
\end{equation*}
Set $Y\sim\mathrm{Unif}(\sqrt{N+2}K)$, $Q=|Y|^2/N=R^2$, $b_*=\E R^{-1}$, $\delta=-\tfrac12\log\det S$. By radial integration $b_*=\frac{N}{N-1}\sqrt{N/(N+2)}\,I/A\ge I/A$. Comparison with a whitened image gives $\delta\le N\log(I/A)\le N(b_*-1)$.

Use $D,d$ as upper bounds for $\delta/N,\|S-\Id\|_{\HS}^2/N$, initialized by the chord bounds
\begin{equation*}
 D=-\frac{(1-l)\log h+(h-1)\log l}{2(h-l)},\qquad d=(h-1)(1-l).
\end{equation*}
By \eqref{letwin} applied to the covariance-matched exponential gauge law, the covariance operator of the quadratic forms of $S^{-1/2}Y$ lies between zero and
\begin{equation*}
 U=\frac{8\,\mathrm{Id}-\xi\,|\Id\rangle\langle\Id|}{1+\xi},
 \qquad 1+\xi=\frac{(N+3)(N+4)}{(N+1)(N+2)} .
\end{equation*}
Here the rank-one map sends $B$ to $(\tr B)\Id$. Indeed, the fourth moments of that law gain precisely the factor $1+\xi$ by the radial calculation in Corollary~\ref{angular}. At the vector $S/N$ the quadratic form of $U$ is at most $(4+8d)/N$, since $(N+4)\xi\ge4$. In particular this bounds $\Var Q$.

Put $L=\exp(-.19-D)\le A^{1/N}$, $u=L\exp(-4/n)$ and $v=(4+8d)/n$. The ball volume bound gives $\Pr(R<t)\le .38(t/L)^N$ since $(1+2/N)^{-N/2}<.38$. For $u_N=L\exp(-4/N)$ and $c(x)=(2+x)/(2x(1+x)^2)$,
\begin{equation*}
 R^{-1}-1-(1-R^2)/2
 \le c(u_N)(Q-1)^2+(R^{-1}-u_N^{-1})_+ .
\end{equation*}
For $R\ge u_N$ this uses the exact coefficient $c(R)$. Below the cut subtract the last term and use that $(3-R^2)/2+c(u_N)(1-R^2)^2$ decreases up to $u_N$. Integrating the small-ball bound and using $\E Q=1$ yields
\begin{equation*}
 b_*-1\le \frac nN(b-1),\qquad
 b=1+c(u)v+\frac{.38e^{-4}}{(n-1)u}.
\end{equation*}
Replace $D$ by $\min(D,b-1)$ and then $d$ by $\min(d,6.25D)$, since $x-1-\log x\ge .32(x-1)^2$ up to $h$. Use seven rounds, including the first.

For an eigenvector $e$ let $s_e=e^\top S e$. Test the covariance operator on $ee^\top,S/N$. Its difference from $U/2$ lies between $-U/2$ and $U/2$. The resulting cross estimate, using $N\xi\ge3.8$, is
\begin{equation*}
 \Cov(Y_e^2/s_e,Q)
 \le\frac{8s_e-N\xi}{2N(1+\xi)}+\tfrac12\sqrt{8v}
 \le(4h-1.9)/n+\sqrt{2v}.
\end{equation*}
Since $F_{ee}=\E(Y_e^2R^{-3})/b_*$, Jensen with weight $Y_e^2/s_e$ gives $F_{ee}\ge s_e/\alpha$ for $\alpha=b(1+\sqrt{2v}+(4h-1.9)/n)^{3/2}$. In the other direction apply the power mean to $\rho$ with probability density $N\theta_e^2$ relative to $\sigma$. Since $I\ge A$,
\begin{equation*}
 s_e\ge F_{ee}^{(N+2)/(N-1)} A^{3/(N-1)}
 \ge F_{ee}^{(N+2)/(N-1)} L^{3n/(n-1)} .
\end{equation*}
The final round gives the following strict bounds, checked with 224-bit intervals in \fn{Entry90.py} and \fn{Entry130.py}.
\begin{center}
\begin{tabular}{rrrrr}
\toprule
$n$ & $h$ & $\alpha <$ & $L^{3n/(n-1)} >$ & $\delta <$\\\midrule
90&1.81&1.763&.499&3.486\\
130&1.74&1.548&.526&2.850\\\bottomrule
\end{tabular}
\end{center}
The two active signs follow, so the maximizer is interior and $F=\Id$. This proves the entry condition for these intervals of eigenvalues. Section~\ref{positionbounds} sharpens these estimates for the finite comparisons.

\section{The scalar obstruction and the verification principle}\label{assembly}
Fix a balanced maximizer with $\tr C_K=n$ and let $L=J^\circ$ as in Section~\ref{output}.

\begin{proposition}\label{psicriterion}
Let $n\ge4$. Choose a maximizer of $I/A^{m/n}$ as in Lemma~\ref{scales}. If a nonellipsoidal body satisfies \eqref{main}, then in this position
\begin{equation*}
 0<r=\frac{a(K)}n<.19,\qquad 0\le h_*=\frac{H_f}{a(K)}\le1,
 \qquad 1\le\Psi_r\bigl(p(L)/a(K)\bigr),
\end{equation*}
where
\begin{equation*}
 \Psi_r(y)=y+\frac{\log(1+2.92ry/3)}{2r},\qquad
 \Psi_0(y)=223y/150.
\end{equation*}
In particular $p(L)\ge(150/223)a(K)$.
\end{proposition}
\begin{proof}
Use Lemma~\ref{scales} and Proposition~\ref{ent} at the given maximizer. Since $K$ is a dilate of $L$, Proposition~\ref{support} gives the third inequality. The function $\log(1+ru)/r=\int_0^u(1+rt)^{-1}\dd t$ decreases in $r$ for $u\ge0$. Thus $\Psi_r\le\Psi_0$.
\end{proof}

One possible sufficient condition can be written entirely in terms of the spherical spectrum and the gap between support and radius. In the notation of Lemma~\ref{parallel} set
\begin{equation*}
 D_i=\sum_{j\ge4} W_j/\lambda_j^i\quad (0\le i\le2),\qquad
 E=\av{w(h_J-z)} .
\end{equation*}
The integrated Bochner identity on $S^{n-1}$ \cite{BGL} gives $\av{\|\nabla^2 z\|_{\HS}^2}=D_0-(n-2)D_1$. Hence, for an admissible $\epsilon,q$ and $z\ge1/2$, the following bound suffices to rule out a nonellipsoid.
\begin{equation}\label{geometriccriterion}
 \frac{(4n+q^2/B^2)D_2}{a}
 +\frac{nqD_2+D_1+\Gamma[D_0-(n-2)D_1]+n(1-\eta)E}{aB}
 <\frac{150}{223}.
\end{equation}
Indeed this is exactly the right side of \eqref{parallelout} divided by $a$. This criterion allows the terms in the same degree to be estimated together. It also explains why an estimate of the unweighted variance alone can lose substantial information.

\term{An upper bound from affine matrix inequalities}
For background on semidefinite duality and rigorous bounds from approximate solutions see \cite{JCK,VB}. We need only the following direct estimate. Write the constraints in real coordinates $|u_i|\le b_i$ as $M_j(u)\succeq0$ and $e_k(u)=0$, with all entries affine. A scalar inequality is a matrix of size one. For an affine objective $l$ and arbitrary matrices $Y_j$ and scalars $a_k$, expand
\begin{equation}\label{residual}
 l+\sum_j\tr(Y_jY_j^\top M_j)+\sum_k a_ke_k=\beta+\sum_i v_i u_i.
\end{equation}
Positivity gives $l\le\beta+\sum_i b_i|v_i|$ even for inexact cancellation. This requires bounds on every coordinate, including auxiliary ones. Terminating decimals denote rational numbers. Computed bounds are rounded outwards.

\part{Coupled spherical harmonics in dimensions six through eighty-nine}
\section{Differential tests in two positions}\label{box}
We return to $I=1$ and the notation of Lemma~\ref{weak}. Write $C=\CC=c/A$, $r=\min\rho$, $R=\max\rho$ and $g=\rho^{n+2}$. The symbols $c,A$ always refer to the current position. By Lemma~\ref{positions},
\begin{equation}\label{handoff}
 1\le c_{\mathrm{bal}}\le c_{\mathrm{cov}},\qquad
 \bar g:=\av g=As^2\ \text{in covariance position}.
\end{equation}
We will exclude the lower end of the interval for $c$ in balanced position and the upper end in covariance position. Equation \eqref{handoff} explains the direction of this comparison even when the volume changes.

\subsection{Bounds on the parameter region}
Denote the two radius factors from Section~\ref{tests} by $L_0(C),H_0(C)$, using the first and second comparison profiles, respectively. For general $s_e^2=e^\top C_K e$ the same proof gives $s_eL_0\le h(e)\le s_e H_0$. In balanced position the measure $n(e\cdot u)^2d\sigma$ has $f$-mean one, so Jensen gives $s_e^2\ge1/A$. If $A/c\le b$ this yields $r\ge L_0(1/b)/\sqrt{bc}$. In particular, $A\le R$ allows $b=R/c$.

In covariance position, on $C\in[L,H]$, $s\in[u,v]$, $c\in[c_0,c_1]$, take
\begin{equation*}
c_-=\max(c_0,L),\quad c_+=\min(c_1,Hv),\quad
 r_*\le uL_0(L),\quad R_*\ge vH_0(H).
\end{equation*}
The last two values are positive lower and upper bounds for $r$ and $R$, respectively. Discard empty intersections and boxes with $r_*\ge1$ or $H_0(H)\le1$ for nonballs. The chord of $f^{1+3/m}$ on $[r_*^m,R_*^m]$ evaluated at 1 bounds $\bar g$ from above. Also
\begin{equation*}
1-\frac1c\le \langle w\rangle/c
 \le (R_*/c)\langle (1/r_*-x)t\rangle
 \le R_*(n-3+2R_*^2/r_*^2)r_*^{-1}(1/r_*-1)
\end{equation*}
by \eqref{weakpair}, integration by parts, $z\le c/r_*$, $z\ge c/R_*$ and $\av x\ge1$.

\subsection{A scalar test with unrestricted slopes}
On an interval $p_0\le x\le q$ put $S=n-3+2(R_*q)^2$. Let $\psi$ be continuous and piecewise affine with slope $\eta-\delta$ there. Suppose $\eta,H_x\ge0$, $\delta^2\le4MH_x$, where $M\ge0$ is fixed over the whole radial grid. Then
\begin{equation}\label{basicupper}
B=\eta zw+c\psi t+cMdt-cH_x(r_*^{-2}-x^2),\qquad \langle B\rangle\le0.
\end{equation}
Indeed, the integral of the first two terms is at most $c\av{\delta\nabla x\cdot\nabla z}$. Complete the square against the other terms. At a level set of a knot $\nabla x=0$ almost everywhere and \eqref{weakpair} implies $w=0$ there. This allows both choices at the knot.

The basic polynomial whose integral we bound from below is
\begin{equation}\label{basiclower}
\begin{aligned}
Q={}&a+h_1X+kd+\ell t+a_1X^2+a_2Xd+a_3Xt-a_4d^2+a_5dt-a_6t^2+W\\
 &-(G+\omega g)Y^2+2Y(PX+Q_dd+Q_tt+P_0+Jg)\\
 &+(\Lambda-B_g)L_g(g)+B_g g^2+2g(U_0X+U_dd+U_tt).
\end{aligned}
\end{equation}
Letters in this display denote coefficients of the test, in particular $a$ is its constant term. Here $W$ is a nonnegative combination of quantities with nonnegative means, including
\begin{equation*}
\rho^n-c/H,\quad c/L-\rho^n,\quad
 g-u^2\rho^n,\quad v^2\rho^n-g .
\end{equation*}
Balanced tests use only available bounds on $A$ and the mean of $f$. In covariance position write $Y(e)=e^\top B_0 e$ with $\tr B_0=0$. With $\ell_g\le\bar g\le h_g$, spherical integration and $\Pi_2g=0$ give
\begin{equation*}
\langle gY\rangle=0,\quad
 \langle gY^2\rangle\le\langle g\,e^\top B_0^2 e\rangle
 =\bar g\,\operatorname{tr}(B_0^2)/n\le h_g(n+2)V_2/2.
\end{equation*}
We may take $\ell_g=u^2\max(1,c_-/H)$ and $h_g=v^2\min(v,c_+/L)$. Put $L_g(t)=(\ell_g+h_g)t-\ell_gh_g$. We only need $L_g(\bar g)\ge\bar g^2$.

Let $\mathcal M_\xi$ average over directions with inner product $\xi$ with the given direction. Denote its degree $j$ multiplier by $P_j(\xi)$, normalized at one. Choose $w_\xi\ge0$, $\Lambda=\sum w_\xi$, $0\le B_g\le\Lambda$, $\omega,\tau\ge0$. Subtract $\tau\av{Xt}+\sum w_\xi\av{g\mathcal M_\xi g}\ge0$ from $\av Q$. The constant component contributes at least $a$. Put
\begin{equation*}
 q_j=a_1+a_2r_j+(a_3-\tau)t_j-a_4r_j^2+a_5r_jt_j-a_6t_j^2.
\end{equation*}
Completing squares against $\Pi_jg$ gives $\av Q\ge a+\sum_{j>0}\widehat q_j V_j$ with
\begin{equation*}
\begin{aligned}
\widehat q_2&=q_2-G+2(P+Q_dr_2+Q_tt_2)-\omega(n+2)h_g/2,\\
\widehat q_j&=q_j-\frac{(U_0+U_dr_j+U_tt_j)^2}{B_g-\sum w_\xi P_j(\xi)},\quad j\ge4 .
\end{aligned}
\end{equation*}
Omit the first line in balanced position and the fraction when its block is absent. Every denominator used is checked positive. For $n=6$, $|t_j|=3j(j+4)/((j+1)(j+3))<3$. For $n\ge7$ the successive absolute values for even $j\ge2$ decrease by \eqref{funk}, since $(n-6)j(j+n)-2n>0$. For the remaining multipliers average $(x_1+\mathrm i x_2)^j$ on a latitude. With $U$ a coordinate of a uniform point on $S^{n-2}$ this gives
\begin{equation*}
|P_j(\xi)|\le\mathbb E(\xi^2+(1-\xi^2)U^2)^N\quad (j\ge 2N).
\end{equation*}
The right side is a finite sum of rational moments. Thus checking a finite list of degrees together with this bound treats the full tail.

At both endpoints of $c$ we check a quadratic polynomial for all real $d,t,Y$,
\begin{equation}\label{pointtest}
B-Q-\theta Q_+-(\lambda+\gamma(z-b_-))w
 -\mu(z-b_-)-\nu(b_+-z)-\beta(Sz-t)\ \ge0 .
\end{equation}
Here $b_-\le z\le b_+$ are common bounds, $\theta=(c-c_-)/(c_+-c_-)$, and the multipliers $\lambda,\gamma,\mu,\nu,\beta$ are nonnegative. For a single endpoint use just its test. The optional $Q_+$ consists of linear terms in $X,d,t,Y,gY$ of mean zero and a nonnegative multiple of $g-u^2\rho^n$. First remove the last three subtracted terms, which may have different multipliers at the two endpoints. They are nonnegative before subtraction on the common domain. The remaining expression is affine in $c$ at fixed $x,d,t,Y$. Only after interpolation to the actual $c$ do we discard the term containing $w$. This proves
\begin{equation}\label{sqconsequence}
 a+\sum_{j>0}\widehat q_j V_j\le0 .
\end{equation}
A uniform positive lower bound in \eqref{pointtest} decreases the right side by that amount.

The pointwise check takes a Schur complement, clears positive denominators and tests the resulting univariate polynomials by subdivision. For example, coefficient positivity after $x=(p+qu)/(1+u)$ and clearing $(1+u)^D$ implies positivity on $[p,q]$, with endpoints checked directly. This is the Bernstein test used below. In dimensions 13--15, at $c=x=1$ the choices $\lambda(1)=\eta-1$, $\psi(1)=0$, $h_1=-1/m$, $k=-1$, $\ell=0$ cancel the constant and linear terms. The derivative of the constant term also vanishes since $1+mh_1=0$. Divide by the exact double factor before testing signs. Strict positivity of $\widehat q_j$ suffices for nonballs.

\subsection{Axial information and the local conclusion}\label{longaxis}
Choose $e$ with $\rho(e)=R$, and write $T=|u\cdot e|$, $b=c/R$, $a_j=\int_0^{\pi/2}\cos^j v\,dv$. Average $z(v)$ over $v\cdot e=\sqrt\xi$. By $R\sqrt\xi\le h(v)\le R$,
\begin{equation*}
b\le\langle f k_\xi(T^2)\rangle\le b/\sqrt\xi,\qquad
 k_\xi(y)=\frac{a_{n-2}}{a_{n-3}}
 \frac{(1-\xi-y)_+^{(n-4)/2}}{[(1-\xi)(1-y)]^{(n-3)/2}}.
\end{equation*}
Indeed the conditional axial coordinate is $\sqrt{1-\xi}$ times a coordinate on the sphere in one less dimension. Dividing its density by the original density gives the kernel. At $T=1$ assign value zero. Define
\begin{equation*}
M(T)=\mathbb E_v\left\|v+\frac{Te}{\sqrt{1-T^2}}\right\|_K^{-m}.
\end{equation*}
where $v$ is uniform on the equator. The density of $T$ under $f\,d\sigma$ is $M(T)/(a_{n-2}(1-T^2))$, and $M(0)=b$. The gauge has directional Lipschitz constant $1/R$ along $e$ and the gauge in the integral is at least $1/(R\sqrt{1-T^2})$. Differentiating gives $(1-T^2)|M'|\le mM$. If a continuous piecewise affine $p$ of compact support in $[0,1)$ satisfies
\begin{equation*}
\sum_i d_i k_{\xi_i}(T^2)-A_0+B_0 T^2
 \ge -(1-T^2)p'(T)+m|p(T)|,
\end{equation*}
integration by parts and $\av{fT^2}=1/n$ in balanced position imply
\begin{equation*}
b\left(\sum_{d_i>0}d_i/\sqrt{\xi_i}+\sum_{d_i<0}d_i-p(0)/a_{n-2}\right)\ge A_0-B_0/n .
\end{equation*}
The coefficient of $b$ is positive in the applications. In dimension 12 construct $p$ backwards on 60,000 intervals and test both endpoint values of $60000(1-T^2)$ against both endpoint values of $p$. The kernels are decreasing for $\xi\ge1/(n-3)$. For $n=11,13,14,15$, take $p=0$.
\begin{center}
\begin{tabular}{@{}rcccc@{}}\toprule
$n$ & lower $b$ & upper $c_{\rm bal}$ tested & lower $c_{\rm cov}$ tested & lower radii\\\midrule
11&.708&1.1401&1.1398&.62, .46\\
12&.73101224&1.12&1.10&by interval\\
13&.69690&1.10&1.10&.61597, .45317\\
14&.69310&1.08&1.08&.61377, .44744\\
15&.68980&1.06&1.06&.61235, .44267\\\bottomrule
\end{tabular}
\end{center}
Split $A/c$ at $1.055$ in dimension 11 and at $1.06$ in dimensions 13--15, keeping the lower bound on $A$ on the second branch. When the expression is concave in $(x,X)$ use the triangle above the two endpoint tangents and below the secant of $X=x^{-m}-1$. The intersection of the tangents has abscissa
\begin{equation*}
\frac n m\frac{p^{-m}-q^{-m}}{p^{-n}-q^{-n}}.
\end{equation*}
The six vertex and $c$-endpoint combinations suffice. In dimension 11 a negative power term $-x^{-n}$ can first be minorized by the negative of its secant. Equivalently minimize in $t$ with upper limit $Sz$, then minimize the two resulting pieces in $d$.

For dimensions 6--10, $a=-1/2500$ and $\widehat q_j>1$ imply $V<1/2500$. On the first balanced branch for $n=11$ the bounds $a\ge-.000011$, pointwise margin $>.0000079$ and $q_j>.01$ give $V<.00031$. In dimension 12, $a\ge-.000009$, $q_j>.009$ give $V<.001$. In both balanced cases $c\le1.005$. The other intervals give a direct contradiction.

For a unit axis and $\Phi=T^{2k}/\av{T^{2k}}$, self-adjointness gives
\begin{equation*}
M_i=\prod_{j=0}^{i-1}\frac{m+2j}{n+2j},\quad
 \mathcal R\Phi=(1-T^2)^k/M_k,\quad
 |\langle\Phi z\rangle-1|\le\epsilon=\sqrt{V(M_{2k}/M_k^2-1)} .
\end{equation*}
For the long axis $z\le b/T$, so $b\ge(1-\epsilon)\sqrt{(2k-1)/(n+2k-2)}$ by Cauchy. If $r/c\le L$ and $b>B$, then $K/c$ lies in the ball of radius $1/B$ cut by a slab of half-width $L$ normal to a short axis. Its support as a function $G$ of $T^2$ is $1/B$ up to $B^2L^2$ and $L\sqrt y+\sqrt{(B^{-2}-L^2)(1-y)}$ thereafter. It is concave. Consequently $\av{\Phi z}\ge1/G((2k+1)/(n+2k))$. With $(k,B,L)=(250,.944,.885)$ for dimensions 6--10 and $(250,.926,.83)$ for dimension 12, this exceeds $1+\epsilon$. For dimension 11 take $k=200$, deduce $b>.954$, and apply the same argument to $K/R$ with radius 1 and half-width $.84$. It gives $r/R>.84$.

For $6\le n\le10$ the degree-two estimate in Section~\ref{local} gives
\begin{equation*}
\delta_2=\frac{9m}{2(n+2)}\frac1{2500},\quad V_2\le\delta_2 V,\qquad
 \|t\|_2^2\le T_0^2 V,\quad
 T_0^2=\sup_{j\ge4}|t_j|^2+(2n/m)^2\delta_2 .
\end{equation*}
From $c-1\le\av w\le R D_m(L)T_0 V$ we get $1/R\ge b-D_m(L)T_0 V$. In dimensions 11 and 12 take $\delta_2=0$ and $R=c/b$. The upper bounds $H$ in Proposition~\ref{contract} are $1.06$ for $6\le n\le11$ and $1.086$ for $n=12$. In dimension 11 take $L=.84$. Substitution verifies strict contraction in all cases.

\begin{test}[Dimensions 6--15]\label{sixfifteen}
The preceding polynomial and spectral inequalities on the indicated regions hold with the data of supplement B.
\end{test}
\begin{proof}
Part B of the supplement counts spectral tests after the geometric exclusions. For $n=6,\ldots,10$ the numbers of spectral boxes are $23,23,27,28,33$, with $675,662,771,828,1002$ radial pieces. For $n=11$ the balanced side has 12 pieces and the covariance side 186 boxes, using 26,100 polynomials. For $n=12$ there are 8 balanced pieces and 1,102 covariance boxes with 67,386 segments. For $n=13,14,15$ the two positions together give $251,410,1522$ blocks with $18528,34904,142616$ polynomials. The local tests are in \fn{local.py}, \fn{BP5_11D_Margin.py} and the dimension-12 test in \fn{BP5_Multi_Replay}. The two ranges of $c$ overlap in each row. By \eqref{handoff} no nonellipsoidal solution survives.
\end{proof}
\section{Directional moments and simultaneous projections}\label{direction}
\subsection{A fourth moment bound with its sign}
We first bound $C$ from below. Let $a_0=\kappa_n/(2\kappa_{n-1})$ and $Z$ be uniform in $K$. In covariance position the density of $C|Z\cdot e|/(a_0 h(e))$ has height and mass one. Compare it with the density equal to one up to $1-d$, followed by a segment of length $nd$ on which the $m$th root falls linearly to zero. Its moments are
\begin{equation*}
J_j(d)=\frac{(1-d)^{j+1}}{j+1}
 +d\sum_{l=0}^j\binom jl(1-d)^{j-l}d^l l!\Big/\prod_{i=1}^l(1+i/n).
\end{equation*}
The second moment $v=J_2$ increases from the rectangle to the cone, by a single crossing. The height bound gives $v_{\rm actual}\ge1/3$. Root concavity forces the right endpoint to be at most $n$, since the chord to zero alone has integral equal to the width divided by $n$. Comparison with the cone of width $n$ gives the opposite bound. Thus we can match the second moment. The model minus the density is nonnegative on the plateau. On the common falling portion the difference of the roots is convex. Equal mass and second moment force the signs $+,-,+$ unless the two coincide. Subtract the secant of the square function through the two squared crossing points. Integration gives
\begin{equation*}
\Phi_4=\frac{(n+2)(n+4)}{3s^4}\mathbb E (Z\cdot e)^4
 \le\chi J_4/v^2,\qquad \chi=\frac{n+4}{3(n+2)}.
\end{equation*}
Put $P=\chi J_4-v^2$, take its root $t$ in $[.300,.315]$ and let $w=v(t)$, $\Lambda=P'(t)/(wv'(t))$, $Q=w/v(d)$. The following scalar estimates apply:
\begin{equation*}
\Phi_4-1\le\Lambda(1-Q)/Q^2,\quad 0<Q\le3w<4/3,\quad 0<\Lambda<3/2 .
\end{equation*}
To verify them clear positive denominators and test the endpoint and derivative signs on the root interval. Divide
\begin{equation*}
 P'(t)(v(d)-w)v(d)^3-w^3v'(t)(P(d)-P(t))
\end{equation*}
by $t(d-t)^2$ and check the Bernstein coefficients on the three-variable box with $0\le1/n\le1/3$ as in \fn{tangent.py}.

Write $d\nu=\rho^n d\sigma/A$, $q=\rho^2/s^2$, $p=\rho^2/h^2$, $C_*=a_0\sqrt{(n+2)w}$, $G=(C/C_*)^2$. Then $\E_\nu q=1$ and $q=pGQ$. The normalized fourth power kernel is positive semidefinite with constant eigenvalue one. Applying it to $q^2\nu-M\sigma$, where $M=\E_\nu q^2$, gives $\E_\nu q^2\Phi_4\ge M^2$. Multiply the signed bound by $q^2$ and use
\begin{equation*}
p^2(1-Q)=1-pQ-(1-p)(1+p-pQ)
\end{equation*}
with $1+p-pQ\ge0$. It follows that $0\le M(M-1)\le\Lambda G(G-1)$, hence $C\ge C_*$. Root isolation gives $C>.85$ for $16\le n\le20$ and $C>.848$ for $21\le n\le25$.

\subsection{Sharper tests on the radii}
In balanced position take $C_0$ to be the larger of the available lower bound and $c_+^{1-n}$, by $A\le c^n$. Thus $r\ge L_0(C_0)\sqrt{C_0/c_+}$. If $b=c/R\le b_0$, then for $w_1\ge0$ put
\begin{equation*}
 D=w_1(b_0/\sqrt\xi-k_\xi(T^2))+w_2(1-nT^2).
\end{equation*}
We have $\av{fD}\ge0$, so
\begin{equation*}
 1-\av{e^D}\le-\log\av{e^D}\le H_f\le n(n-1)(c-1).
\end{equation*}
The last step uses Jensen and $A\le c^n$. In the following cases the first quantity exceeds the last one. Integrate with monotone endpoint bounds for the density and kernel, using $e^x\le(1-x/N)^{-N}$ after verifying $x<N$.
\begin{center}\begin{tabular}{@{}cccccc@{}}\toprule
$n$&$c_+$&$b_0$&$\xi$&$(w_1,w_2)$&pieces, $N$\\\midrule
19--20&1.0002&.72&.68&$(2,1)$&3000, 256\\
21--25&1.00001&.82&.85&$(.25,.12)$&6000, 512\\
21--25&1.00004&.78&.80&$(.55,.24)$&6000, 512\\
21--25&1.00010&.73&.71&$(1.6,.68)$&6000, 512\\\bottomrule
\end{tabular}\end{center}
Some tests for $n=20,21$ use $v_i=\mathcal M_{\xi_i}z-1$. Since $h(u')\ge\xi_i\rho(u)$ on that latitude, $\xi_i(1+v_i)\le cx$. Add $-v^\top Gv+2\sum v_i(P_iX+Q_id+T_it+P_{0i})$ to \eqref{basiclower} and subtract nonnegative multiples of $cx-\xi_i(1+v_i)$ in \eqref{pointtest}, common to both endpoints. In positive degree $j$ substitute $P_j(\xi_i)r_j\Pi_j f$ for $v_i$, using $|P_j|\le1$ in the tail. For dimensions 16--20 the first interval gives $V<.001$ with $(k,B,L,H)=(250,.926,.83,1.086)$. For 21--25 it gives $V<1/3000$ with $(500,.94,.84,1.07)$. The ratios of the left to the right side in the local criterion are below $.868$. The remaining intervals are excluded directly.

In covariance position a supporting normal $\eta$ at $\rho(e)e$ satisfies $e\cdot\eta\ge r_*x$. Intersect the ball of radius $R_*$ with the corresponding half-space. Its support in direction $e$ is $\rho a^2+\sqrt{(R_*^2-\rho^2a^2)(1-a^2)}$, decreasing in $a=e\cdot\eta$. Thus
\begin{equation}\label{halfspace}
 h\le J(x):=r_*^2x+\sqrt{(R_*^2-r_*^2)(1-r_*^2x^2)},\qquad c\le J(1).
\end{equation}
The last inequality follows from concavity and monotonicity, $\av x\ge1$ and $\av h\ge c$.

For a second test put $y=\rho/s\in[l,h_0]$. The $\nu$-means of $y^2,y^{-1},y^{-n}$ are $1,s/A,s^n/A$. At $b=l$ or $h_0$ and a point $p$ of tangency set
\begin{equation*}
 D_j=b^{-j}-p^{-j}+j(b^2-p^2)p^{-j-2}/2,\quad k=D_1/D_n,\quad
 B=(nkp^{-n-2}-p^{-3})/2.
\end{equation*}
Take $A_0=p^{-1}-kp^{-n}+(1-p^2)B$. Verify $k,A_0>0$ and positivity of the polynomial quotient
\begin{equation*}
\frac{k-y^{n-1}+(A_0-B)y^n+By^{n+2}}{(y-p)^2(b-y)}>0
\end{equation*}
including the contacts by exact division. Integration gives $c\ge L\min_{[u,v]}(s-ks^n)/A_0$ at $b=h_0$ and $c\le H\max_{[u,v]}(s-ks^n)/A_0$ at $b=l$. Include the stationary point for the maximum. A one-sided bound uses the ratio of the remainders of $y^{-1},y^{-n}$ as functions of $y^2$ at 1. It is increasing, as follows by integrating the increasing ratio of second derivatives twice.

\subsection{A continuous family of marginal majorants}\label{plateau}
For $k\ge2$ write $W=h(e)/s$ and
$\Phi_{2k}=\E(Z\cdot e)^{2k}/[s^{2k}(1/2)_k/(n/2+1)_k]$, with rising factorials. Let $y_0$ be a lower bound on the normalized half mass $a_0/C$, strictly above $1/n$. On unit width take a plateau of length $a$ followed by an affine root from 1 to $e'$:
\begin{equation*}
I_j(e')=\int_0^1 t^j(1-(1-e')t)^m\,dt
 =\frac{\sum_{i=0}^{n-1}\binom{i+j}{j}(e')^i}{n\binom{n+j}{j}},
 \qquad a=\frac{y_0-I_0(e')}{1-I_0(e')}.
\end{equation*}
The parameter runs from zero to the solution of $I_0(e')=y_0$. Let $J_j$ now denote the moment of this profile. As the plateau shortens, two profiles cross once, so $J_j$ increases for $j>0$ and $W(e')=\sqrt{y_0/((n+2)J_2)}$ decreases.

Match the width of $|Z\cdot e|/s$ and its second moment. If the width falls below the minimum model width use the affine root of that minimum width, extended beyond the actual support. The maximal model width bounds the actual one by Section~\ref{tests}. At equal width the plateau has height $1/(Wy_0)$ at least the actual peak. In the extension case the difference of the roots is convex on the common support and the extended tail is positive. Equal mass and second moment again force $+,-,+$. The secant comparison with the $k$th power of the squared coordinate gives
\begin{equation*}
\Phi_{2k}\le W(e')^{2k}J_{2k}(e') (n/2+1)_k/(y_0(1/2)_k) .
\end{equation*}
Use the width at the left endpoint of each parameter interval and the moment at the right. Keep only cells whose upper width is at least $1/(vx)$. Verify the resulting majorant $F_k(x)$ on both sides of every jump and at the outer endpoints. For a separate evaluation of the declining segment integrate by parts to obtain $(n+j)dG_j=j(1+da)G_{j-1}+a^j-(e')^n$, where $d=(1-e')/(1-a)$.

Let $K_k$ be the integral operator with kernel proportional to $(e\cdot w)^{2k}$ and row integral one. Put $D_k=\rho^{n+2k}/v^{2k-2}$. Polar integration and spherical pairing give
\begin{equation*}
K_kD_k=\frac{As^{2k}}{v^{2k-2}}\Phi_{2k}\le h_g F_k(x)=U_k,\qquad
 \lambda_{k,2i}=\prod_{p=0}^{i-1}\frac{2k-2p}{n+2k+2p}.
\end{equation*}
The multiplier vanishes for $i>k$. For $B=\rho/s$, positivity gives $\E_\nu B^{2k}\Phi_{2k}\ge(\E_\nu B^{2k})^2$. Lower bound the square by its tangent at $a$, multiply the entire inequality by $(s/v)^{2k}$, then use $(s/v)^{2k}\le1$. This proves nonpositivity of the mean of
\begin{equation*}
\rho^n[(\rho/v)^{2k}(2a-F_k)-a^2].
\end{equation*}
The order of these steps preserves the sign of the mixed term.

\subsection{Coupling the different degrees}\label{catalog}
For fixed inner product, latitude averaging is diagonal in the spherical harmonics \cite{DX,Groemer}. Positive zonal kernels \cite{Schoenberg} underlie the linear and semidefinite bounds for spherical codes \cite{BV,DGS}. Here the coordinates are projections of several functions of a common radial variable. We use their pairings to bound a radial mean from below by a sum of quadratic forms over positive degrees. Add the radial expression to \eqref{basiclower} and the forms to its spectral lower bound. In a fixed degree let $F,G,Z$ denote the projections of $f,g,D_k$ respectively, with products denoting inner products.

\piece{Latitude products}
The functions $g$, $g-r_*^3f$, $f-g/R_*^3$ and $T_h=g-(n+2)h^3 f/m+3h^{n+2}/m$ are nonnegative, the last by tangency. Form nonnegative combinations of latitude products of pairs $af+bg+d$, $a'f+b'g+d'$ of these functions. If the constant components give $Z_0+Z_1\bar g+Z_2\bar g^2$, use
\begin{equation*}
Z_0+Z_1g+(Z_2-B_g)L_g(g)+B_g g^2,\qquad B_g\le Z_2.
\end{equation*}
The spectral contribution is $B_g G^2$ minus the weighted sum of $P_j(\xi)(aF+bG)(a'F+b'G)$. This permits negative $B_g$ when $B_g\le Z_2$. In degree two set $G=0$ and keep all other coordinates.

\piece{Mixed directional moments}
At $p>0$ set $a=(2k+1)p^{2k-2}/3$ and $b=(2k-2)p^{2k+1}/3$. Tangency in $\rho^3$ gives $\rho^{n+2k}\ge ag-bf$. Write $T_h=g+\gamma f+\zeta$ and let $Z_*$ be the tangent to $(y+\gamma+\zeta)(ay-b)$ at $y_0=(\ell_g+h_g)/2$. Positivity and Section~\ref{plateau} give
\begin{equation*}
\langle h_g v^{2k-2} T_h F_k-Z_*(g)\rangle
 \ \ge\sum_{j>0}\lambda_{k,j}(G+\gamma F)(aG-bF).
\end{equation*}
The omitted constant term is $a(\bar g-y_0)^2$. With $D=D_k$, $W=af+bg+d_0\ge0$, $b\ge0$, and $\tau$ real, one also has
\begin{equation*}
\begin{aligned}
 \langle W U_k-(a+b\ell_g+d_0)D\rangle
 &\ge\sum_{j>0}\lambda_{k,j}(aF+bG) Z,\\
 \langle D U_k-2\tau D+\tau^2\rangle&\ge\sum_{j>0}\lambda_{k,j} Z^2 .
\end{aligned}
\end{equation*}
The first inequality uses $\bar D\ge0$ and $\bar g\ge\ell_g$, the second uses $(\bar D-\tau)^2$. Products of $D-y_0$ with a centered linear combination of $X,d,t,Y$ have zero constant-component pairing. For $a_i,b_\pm\ge0$ the expression
\begin{equation*}
 a_0(D-y_0)^2+a_1(g-y_0)^2+2D[b_+(g-\ell_g)-b_-(g-h_g)]
\end{equation*}
has nonnegative constant-component contribution. Keep the signed term $2(b_+-b_-)ZG$ when eliminating variables. In degree two $Z$ need not vanish.

\piece{A support comparison at two directions}
For $\xi>0$ we have $c/R_*\le\mathcal M_\xi z\le cx/\xi$. For a signed $W=q^\top V+q_0$ take the larger of $(cx/\xi-1)W$ and $(c/R_*-1)W$. Its mean is at least
\begin{equation*}
\sum_{j>0}r_jP_j(\xi)\langle q^\top\Pi_j V,\Pi_j f\rangle.
\end{equation*}
The choice of branch depends on $W$ alone. This permits endpoint interpolation in $c$. For nonnegative $W$, in particular $D_k$ or $T_1$, only the first expression is needed.

\piece{A common radial vector}
Use $V=(f,g,D_a,D_2,D_3)^\top$ for $a=4,5,6$, or a subvector. Write $G_j$ for its degree-$j$ Gram matrix and $L_k$ for the kernel of $K_k$. For a scalar $W$, put $q=W/D_k$. Then
\begin{align*}
 \av{(U_k/D_k)W^2}-\av{W K_kW}
 &=\av{(U_k-K_kD_k)D_kq^2}\\
 &\quad+\tfrac12\iint L_k D_k(e)D_k(w)(q(e)-q(w))^2\,d\sigma_e d\sigma_w\ge0 .
\end{align*}
Consequently, factoring $B$ and testing $\left(\begin{smallmatrix}B&b\\b^\top&d_0\end{smallmatrix}\right)\succeq0$ on $(\bar V,-1)$ yields
\begin{equation*}
\left\langle(U_k/D_k)V^\top BV-2b^\top V+d_0\right\rangle
 \ge\sum_{j>0}\lambda_{k,j}\operatorname{tr}(BG_j).
\end{equation*}
The value of $k$ can differ from $a$. For residual off-diagonal bounds subtract the corresponding costs on the diagonal using $2|v_iv_j|\le v_i^2+v_j^2$.

\subsection{The fourth moment remainder}\label{gap}
For $k=2$ we can quantify the loss in the preceding inequality. Here $K_2$ has kernel $n(n+2)(\theta\cdot\varphi)^4/3$. Write $G_j(W)=\av{(\Pi_jW)(\Pi_jW)^\top}$ and $\bar W=\av W$. The result holds for arbitrary columns of functions, including signed ones. It is independent of the section equation and the finite tests.

\begin{theorem}[Joint fourth moment inequality]\label{introgap}
Let $n\ge3$ and let $K=-K$ satisfy \eqref{stabnorm}. For $v\ge s$ put
\begin{equation*}
 D=D_2=\rho^{n+4}/v^2,\quad c_n=\frac{(n+1)(n+8)}{(n+2)(n+3)},\quad
 \gamma=\frac{n+2}{3n}\left(\frac1{v^2c_n}-\frac{8(n+1)}{(n+2)(n+3)}\right)_+^2 .
\end{equation*}
For $W\in L^2(\sigma;\R^k)$, $b\in\R^k$ and $0\le d_0\le\av D$,
\begin{align}
 \frac4{n+4}G_2(W)+\frac8{(n+4)(n+6)}G_4(W)
 &\preceq\av{\frac{WW^\top}{D}(K_2D-\gamma d_0)}
 \notag\\
 &\quad+(1-\gamma)(bb^\top-b\bar W^\top-\bar Wb^\top).
 \label{gapintro}
\end{align}
\end{theorem}
\begin{proof}
Write $m_D=\av D$, $\dd\pi=D\ds/m_D$ and $U=\alpha^\top W$ for any $\alpha\in\R^k$. Center $q=U/D$ under $\pi$ and put
\begin{equation*}
 L_j=\tfrac12\E_{\pi\otimes\pi}(q-q')^2(\theta\cdot\theta')^j.
\end{equation*}
Then $m_D^2L_0=m_D\av{U^2/D}-(\av U)^2$. Suppose $n\E_\pi\theta\theta^\top\succeq b_0\Id$ and $n\E_\pi(\theta^\top Q\theta)^2\le d_2$ for every symmetric trace-free unit matrix $Q$ in Hilbert--Schmidt norm. Since $\E_\pi q\theta\theta^\top$ is trace free, duality gives
\begin{equation*}
 nL_2=n\E_\pi[q^2\theta^\top(\E_\pi\theta\theta^\top)\theta]
       -n\|\E_\pi q\theta\theta^\top\|_{\HS}^2\ge (b_0-d_2)L_0.
\end{equation*}
Apply $L_2^2\le L_0L_4$ to the double integral in the preceding identity, with $U_2=K_2D$. It follows, also when $L_0=0$, that
\begin{equation*}
 \av{(U^2/D)K_2D}-\av{UK_2U}\ge
 \tfrac{n+2}{3n}(b_0-d_2)_+^2m_D^2L_0 .
\end{equation*}
Put $M=As^4/v^2$ and $g=\rho^{n+2}$. Consider the probability density proportional to $\exp(-\|x\|_K)$. A random vector with this law is $R\rho(\theta)\theta$ where $R$ has the $\Gamma(n,1)$ law, independent of $\theta$ with distribution $\rho^n\ds/A$. Division by $s\sqrt{n+1}$ gives an isotropic random vector $Z$, by \eqref{cov}. Since $\E R^4=n(n+1)(n+2)(n+3)$,
\begin{equation*}
 \E(Z^\top QZ)^2=\frac{n(n+2)(n+3)}{(n+1)M}
          \av{D(\theta)(\theta^\top Q\theta)^2}.
\end{equation*}
With $Q=\Id$, \eqref{letwin} gives $m_D\le c_nM$. Jensen's inequality under $\rho^n\ds/A$ gives $m_D\ge M$ since the mean of $\rho^2$ is $s^2$. With $Q$ trace free of unit norm the same formula gives $d_2=8(n+1)/((n+2)(n+3))$. Under the probability
$n(e\cdot\theta)^2\ds$ the mean of $g$ is $As^2$ for every unit $e$.
Jensen applied to $g^{(n+4)/(n+2)}$ yields
\begin{equation*}
 n\av{D(e\cdot\theta)^2}\ge(As^2)^{(n+4)/(n+2)}/v^2 .
\end{equation*}
Dividing by $m_D$ shows that $b_0$ can be taken to be $(As^2)^{2/(n+2)}/(s^2c_n)$, which is at least $1/(v^2c_n)$ since $A,s\ge1$ and $v\ge s$.
The constant part of $\av{UK_2U}$ equals $(\av U)^2$. Subtract it, decrease $m_D$ to $d_0$ in the nonnegative correction and use
\begin{equation*}
 -(1-\gamma)(\av U)^2\le(1-\gamma)\big((\alpha^\top b)^2-2\alpha^\top b\,\av U\big).
\end{equation*}
Here $0\le\gamma\le1$. The two positive-degree multipliers of $K_2$ now give \eqref{gapintro} in direction $\alpha$.
\end{proof}

With $d_0=m_D$ and $b=\bar W$ the matrix subtracted from the elementary bound is exactly
\begin{equation*}
 \gamma\left(m_D\av{WW^\top/D}-\bar W\bar W^\top\right)
   =\gamma m_D^2\Cov_\pi(W/D).
\end{equation*}
If $\gamma>0$, a direction $\alpha$ loses nothing precisely when $\alpha^\top W$ is a constant multiple of $D$. For instance, with $W=(f,g)^\top$ the direction $(-1,s^{-3})$ yields the column $f((\rho/s)^3-1)$. Its squared contribution vanishes on $\rho=s$. Bounding the columns separately would lose this cancellation. The ensuing tests use the elementary bound, obtained by retaining only the nonnegativity of this covariance matrix.

\begin{test}[Dimensions 16--25]\label{to25}
For each row below the balanced tests exclude $c\le\theta$ for a nonball, and the covariance tests exclude $c\ge\theta$.
\end{test}
\begin{proof}
The verification uses supplement B and the tests just derived. The last three columns count the spectral boxes, geometric exclusions and radial pieces of the covariance calculation.
\begin{center}
\begin{tabular}{@{}rlrrrr@{}}\toprule
$n$ & Family &$\theta$&Boxes&Exclusions&Pieces\\\midrule
16 & Bridge & 1.075 & 591 & 52 & 20,566\\
17 & Bridge & 1.060 & 1,255 & 54 & 49,883\\
18 & Cross & 1.045 & 815 & 56 & 31,125\\
19 & Cross & 1.025 & 501 & 48 & 18,254\\
20 & Cross & 1.025 & 663 & 39 & 24,143\\
21 & Rise & 1.005 & 343 & 72 & 12,744\\
22 & Rise & 1.0001 & 554 & 66 & 22,033\\
23 & Orbit & 1.0001 & 368 & 75 & 17,852\\
24 & Polar & 1.00004 & 737 & 102 & 42,285\\
25 & Joint25 & 1.00004 & 374 & 81 & 13,577\\
\bottomrule\end{tabular}
\end{center}
The verification checks the whole of each radial segment after clearing denominators. The degree-two restriction and the high-degree bounds are applied before the pointwise test. Thus \eqref{sqconsequence} or the local criterion applies on every box. The assertion now follows from \eqref{handoff}.
\end{proof}

\section{Simultaneous tests of several moments}\label{medium}
We give the common extension of the preceding test and apply it first in dimensions $26$ through $38$. In this section $y=\rho$, $r$ denotes a certified lower bound on $\min y$, and $R_*$ an upper bound on $R$. Write $[L,H]$, $[u,v]$, $[l,h]$ for the ranges of $C,s,c$. The support function will be denoted by $h_K$. The entropy bound of Section~\ref{transport} after whitening gives
\begin{equation}\label{snbox}
n\log s-\log A \le (n-1)\log S_n,\qquad
 S_n=\exp\left(\frac{\frac n2\log(\pi(n+2))-\log\Gamma(1+n/2)-1.2296n}{n-1}\right).
\end{equation}
Since $A\le s$, $s\le S_n$. For $S\ge S_n$ the following restrictions may be imposed:
\begin{equation*}
\begin{gathered}
c\ge\max(1,L,H^{-1/m},Lu^n/S^{n-1}),\quad c\le Hv,\\
g_-:=u^2\max(1,l/H)\le As^2\le v^2\min(v,h/L)=:g_+ .
\end{gathered}
\end{equation*}
In particular $S_{26}<1.159$, $S_{27}<1.16$, and $C\ge1/S_n>.84$ for $26\le n\le37$. We use \eqref{halfspace} with $r=uL_0(L)$, $R_*=vH_0(H)$, or outward bounds for these two numbers. Thus
\begin{equation*}
h_K\le J(x)=r^2x+\sqrt{(R_*^2-r^2)(1-r^2x^2)},\qquad c\le J(1).
\end{equation*}
Indeed $J$ is concave and decreasing on the relevant interval, $\av x\ge1$ and $\av{h_K}\ge c$.

\piece{Balanced position}
For $n=26$, $27$--$30$, $31$--$34$, $35$, respectively, take $10^6\epsilon=40,10,5,2$. For $c\le1+\epsilon$ we use Section~\ref{box} with $C_0=c_+^{1-n}$ and $r=L_0(C_0)\sqrt{C_0/c_+}$ on a segment with upper endpoint $c_+$. The exponential estimate of Lemma~\ref{longaxis} uses 12,000 pieces and exponent denominator 512 in \fn{e2.py}. The two input parameters of that estimate are given in hundredths. The initial small-variance check uses $1/3000,.94,.84,1.07$ and moment order 500. The remaining segments use the spectral test directly. This excludes a nonball up to $1+\epsilon$ in each case. Hence $l\ge1+\epsilon$ may be used in the other position.

For $n\ge36$ the following variant allows very short first intervals. Put $H_f=\av{f\log f}\le m\log A$. Thus $H_f\le mn\epsilon$ on the preceding type of interval. Average $\F f$ on a latitude of cosine $\sqrt{1-p}$. The resulting kernel, obtained by taking the first coordinate in a random equator, is
\begin{equation*}
 k_p(t)=\frac{U_{n-3}(1-t^2/p)_+^{(n-4)/2}}
 {U_{n-4}\sqrt p(1-t^2)^{(n-3)/2}},\qquad U_i=\int_0^1(1-u^2)^{i/2}\dd u.
\end{equation*}
Here $t$ is the absolute axial coordinate. For a centered $Z\le M$ of variance at most $V_0$, expansion of the exponential and entropy duality give
$\av{fZ}\le\sqrt{2V_0H_f}+MH_f/3$.
Apply this to the two signs of $k_p-1$, removing the quadratic projection when useful. Its integral against $f$ vanishes in balanced position. Denote the resulting lower and upper bounds on the average by $1-\alpha_p,1+\beta_p$. The long axis gives $R\sqrt{1-p}(1-\alpha_p)\le c$. On a latitude about the short axis choose a point with $h_K\ge a_p=1/(1+\beta_p)$. Project its support point back to that axis. This gives
\begin{equation*}
 \min y\ge a_p\sqrt{1-p}-\sqrt{p(R^2-a_p^2)}.
\end{equation*}
With these two axis bounds use the primitive and constants of the local estimate, now denoting the upper radius by $h_0$. In the square completion add and subtract $h_0 b\av{XP}$ to obtain
\begin{equation*}
 A_0\av{X^2}\le \frac{h_0^2J}{4(\ell+h_0 b)}\av{(\Delta z+bX)^2}-\av{X(z-1)} .
\end{equation*}
Here $P$ denotes the local primitive. Test degree four separately and use the degree-six absolute bounds above it. The rational choices of $b$ in \fn{Local.py} give both coefficients strictly less than $A_0$. If the input is a box close to $s=1$, the bounds on $A,c$ pass to balanced position by the same rescaling as in \eqref{handoff}.

\subsection{A distributional constraint}
Put $p=n-1$. Define $I_j=\int_0^\pi\sin^j v\dd v$,
$F_p(a)=\int_0^a\sin^{p-1}v\dd v/I_{p-1}$ and $h_p=(\log F_p)'$.
The reciprocal of $h_p$ is the integral from zero to $a$ of
$(\sin(a-v)/\sin a)^{p-1}$. Thus $h_p$ decreases with $a$ and, up to the hemisphere, increases with $p$. If $b=\sin a$ and $a\le\pi/2$, substitution with $U$ uniform on $[0,1]$ gives
\begin{equation*}
F_p(a)=\frac{b^p}{pI_{p-1}}\,\mathbb E (1-b^2U^{2/p})^{-1/2}
 \le b^p/2 .
\end{equation*}
The expectation increases with $p$. Cauchy's inequality and the recurrence for $I_j$ now give
\begin{equation*}
\frac{F_{p+1}(a)}{F_p(a)}\ge b\,\frac{pI_{p-1}}{(p+1)I_p}
 \ge b\sqrt{\frac p{p+1}}\ge b\,2^{-1/p}\ge F_p(a)^{1/p}.
\end{equation*}
Consequently $F_{p+1}^{-1}(q^{p+1})\le F_p^{-1}(q^p)$ when $q^p<1/2$. This explains the use of the preceding dimension for a rational lower bound, including the change in the probability exponent.

Set $S(P)=\sigma\{x<P\}$. For consecutive nodes $P<Q$, $S(Q)\le Q^p$. The gradient bound for $x$ shows that $\arcsin(rx)$ is 1-Lipschitz, first with a slightly smaller $r$, then by passage to the limit. Spherical isoperimetry \cite{Ledoux} allows the cap of measure $S(P)$ to increase its radius by $\delta=r(Q-P)/\sqrt{1-r^2P^2}$ within measure $S(Q)$. Integrating the logarithmic derivative gives
\begin{equation*}
S(Q)-S(P)\ge S(P)\{\exp[\delta h_p(F_p^{-1}(Q^p))]-1\}.
\end{equation*}
Use zero for the gain beyond the hemisphere. The implementation \fn{isos.rows} bisects the cosine downwards, bounds the denominator upwards and retains six positive exponential terms. Intervals are closed on the left and open on the right, with the last endpoint included. Thus atoms cause no loss on summing these inequalities.

\subsection{The matrix of pairings}
Write $\mathcal M_b$ for latitude averaging at cosine $b$, $\bar U=\av U$, and $\av{U;KV}=\av{U KV}-\bar U\bar V$ for a probability kernel. With the notation of Section~\ref{direction}, set
\begin{equation*}
D_k=g(y/v)^{2k-2},\qquad V=(f,g,D_{k_1},\ldots,D_{k_a})^\top,\qquad
 K_k D_k=As^2(s/v)^{2k-2}\Phi_{2k}.
\end{equation*}
In this display $V$ is a column of functions. Use $K_kD_k\le U_k$ from the marginal comparison, multiplying the affine bound on $\Phi_{2k}$ by $g_+$. Jensen for $y^n\dd\sigma/A$ gives $\bar D_k\ge g_-(u/v)^{2k-2}$. Two more pointwise bounds are
\begin{align*}
 D_k&\ge T=((1+a)g-afz_0^3)(z_0/v)^{2k-2},\quad a=(2k-2)/3,\\
 B&=g-(n+2)z_1^3f/m+3z_1^{n+2}/m\ge0 .
\end{align*}
These are the tangent bounds for $(y^3)^{1+a}$ and $f^{1+3/m}$. In the first argument take any combination $W$ of the radial entries for which $W/f\ge0$ throughout the box. Positivity then gives
\begin{align*}
 \av{W;K_j D_j}&\le\av{W(U_j-g_-(u/v)^{2j-2})},\\
 \av{W;\mathcal M_bz}&\le\av{W(cx/b-1)}\quad (b>0),\\
 -\av{W;\mathcal M_b B}&\le\bar B\bar W .
\end{align*}
For the second inequality $h_K\ge by$ at the latitude points. One may also use $B$ against $K_kT$ or $K_kD_k$, subtracting the corresponding product of means. For a negative lower bound on $\bar T$ use the upper bound on $\bar B$. A squared mean has the lower bound $2t_0\bar D_k-t_0^2$.

In positive even degree $j$ the entries $(70d,t,Y)$ act on $\Pi_j f$ by $(70r_j,-j(j+n-2)r_j,\ind_{j=2})$. Delete $g$ in degree two and retain the radial means in degree zero. For $Y(e)=e^\top B_0 e$ traceless and $Z$ uniform on $K$, the quadratic variance bound \eqref{letwin} gives
\begin{equation*}
\langle D_2Y^2\rangle=\frac{(n+4)A}{nv^2}\mathbb E(Z^\top B_0Z)^2
 \le\frac{4(n+4)}{n+2}g_+\|Y\|_2^2 .
\end{equation*}
Also $2Y(e)/(n+2)+1=n\av{f(e\cdot\theta)^2}$ lies between $g_-/R_*^3$ and $g_+^{m/(n+2)}$ by comparison with $g$ and Jensen. On $x\in[P,Q]$ use $(z-l/J(P))(cx-z)\ge0$. The weak curvature inequality for $1/z=h_K/c$ gives
\begin{equation*}
t\le mz+2|\nabla z|^2/z\le (n-3+2R_*^2 x^2)z.
\end{equation*}
Here $|\nabla z|^2/z^2\le R_*^2 x^2-1$. The last two additional terms of \fn{check4.py} in dimension 27 are $k_a(cx-z)(lx-z)+k_b(t-mz)$. Since $0\le cx-z\le(c/z)|\nabla x||\nabla z|$, their sum is bounded by
\begin{equation*}
\left(k_a R_*^2(r^{-2}-P^2)+2k_b/z_-\right)|\nabla z|^2,\qquad z_-=l/R_*.
\end{equation*}
Deduct this cost before the differential square completion.

The three- and four-variable tests in dimensions 26 and 27 use $B$ at $.95,1,1.06$ and, in latitude terms, at $1.04$. They also use $g-(v/R_*)^{2a-2}D_a$, $f-g/R_*^3$, and $D_a-T$ at $z_0=1$, each nonnegative. With $a<e$ the cross terms apply the first pairing separately in the two orders. Eliminate $D_e$ and then $D_a$ by Schur complements. For each test add the differences between upper bounds and pairings with nonnegative multipliers, verify the resulting spectral matrices degree by degree, and use the differential test to contradict pointwise strict negativity. At the two ends of the $c$ interval remove any endpoint-specific pointwise terms before interpolating the matrices. Terms requiring the actual $cx-z$ have identical multipliers at the two ends. Part C of the supplement gives the polynomial tests for the segments and spectral tails.

\piece{The pointwise matrix test}
After the radial functions have been fixed, write $q=(70d,t,Y)^\top$. The expression to be bounded above takes the form
\begin{equation*}
 P+\ell^\top q-q^\top
 \begin{pmatrix}A_0&B_1&0\\ B_1&C_0&0\\0&0&E\end{pmatrix}q.
\end{equation*}
The symbols in this display are local coefficients. When $A_0,E$ and $\Delta=A_0C_0-B_1^2$ are positive, maximizing in $q$ reduces strict negativity to
\begin{equation}\label{cleared}
 E(-4\Delta P-C_0\ell_1^2+2B_1\ell_1\ell_2-A_0\ell_2^2)-\Delta\ell_3^2>0.
\end{equation}
This follows by multiplying the negative of the maximum by $4\Delta E$. In the tests in dimensions 27--38 the polynomial is $y^6$ times the left side. From dimension 39 on, put $D_T=y^j$ for the factor used to clear the radial basis, with $j=0$ when this basis is absent. The stored coefficients for $P,\ell_1,\ell_2,\ell_3$ are obtained by multiplying by $D_Ty^3,D_Ty^4,D_Ty^3,D_Ty^3$, respectively. Those for $A_0,B_1,C_0,E$ have factors $D_Ty^2,y,1,1$. Thus the stored determinant is $D_Ty^2\Delta$ and the final polynomial is $D_T^3y^8$ times \eqref{cleared}. All these factors are positive. A change of the directional bound by $\delta P$ changes only the constant term before maximization, giving the correction $-4D_T^3y^8 E\Delta\,\delta P$. Interpolation in the section constant is made on the original form, before maximization.

\subsection{Two radius comparisons in dimension 26}
For $0<a\le1$, $T\ge R/a$, $T>1+1/m$, put
\begin{equation*}
B=\frac{T^3-1-3/m}{T-1-1/m},\qquad D=1+(1-a^m)/m,\qquad E=3D-2.
\end{equation*}
On $0<t\le T$ we have $t^3-1\le B(t-1)+(B-3)(t^{-m}-1)/m$. Indeed after subtraction of the linear terms and cancellation of $(t-1)^2$ the ratio $m(t+2)/\sum_{j=1}^m(m+1-j)t^{-j}$ increases and at $T$ is less than $B-3$. Average at $t=y/a$ against $f\dd\sigma$:
\begin{equation*}
A[B-(s/a)^2]\ge a(DB-E)>0.
\end{equation*}
When $T=R/a$ and $c\le\lambda$, use $s\ge R/H_0(C)$ to infer
\begin{equation*}
(CaD-\lambda)B/T^2-CaE/T^2+\lambda/H_0(C)^2\le0 .
\end{equation*}
In the ranges used here $CaD-\lambda\le0$ and $B/T^2$ decreases, by division with remainder at $1+1/m$. Thus the left side increases with $R$. At $R_0$ the test \fn{moment.prove} uses $\kappa_n/(2\kappa_{n-1}C)$ and 256 intervals to check strict positivity for the following triples $(R_0,a,\lambda)$:
\begin{equation*}
(1.45,.975,1.0351),\ (1.55,.979,1.0857),\ (1.58,.979,1.10),\ (1.65,.98,1.13).
\end{equation*}
This proves $R\ge R_0\Rightarrow c>\lambda$ in the specified boxes.

For the other comparison let $F(t)=\Pr\{|Z|\le t\}$, $1\le d_0\le A^{1/n}$, $T\ge R$. By Brunn--Minkowski, $F^{1/n}$ is concave and bounded by $\min(1,t/d_0)$. Define $G^{1/n}$ to equal $t/d_0$ up to $bd_0$, then the chord to $(T,1)$, then 1. Use $0<b\le1$ such that
\begin{equation*}
\int t^2\,dG<\frac n{n+2}s_0^2\le\int t^2\,dF .
\end{equation*}
Then $F-G$ has signs $-,+$, allowing zero intervals. Since $\int t(F-G)\dd t\le0$ and $t^{-3}$ decreases, integration by parts gives
\begin{equation*}
\frac{n}{m A}=\int t^{-1}dF\le\int t^{-1}dG .
\end{equation*}
In the chord integral expand $1/t$ at $T$ through order eight and use $bd_0$ for the denominator of the remainder. A trial $b$ is used only after the strict moment check. The unconditional lower bound on $A$ is $d_0^n$.

\begin{test}[Dimensions 26--38]\label{tomid}
The foregoing tests together with the gradient bounds below exclude every nonball in these dimensions.
\end{test}
\begin{proof}
Use supplement C. For dimension 26 the first six passes have the following counts after the restriction $s<1.159$.
\begin{center}
\begin{tabular}{@{}lrrl@{}}\toprule
Pass&Boxes&Spectral tests&Conclusion on survivors\\\midrule
Outer&127&84&23 boxes, $s\ge1.10$\\
Radius&36&22&$R>1.45$\\
Band 1&32&5&$c>1.0857$\\
Band 2&33&6&$c>1.10$\\
Band 3&37&11&$c>1.13$\\
Second radius&41&20&$R>1.50$\\\bottomrule
\end{tabular}
\end{center}
The radius pass gives $c>1.0351$ by the first triple. At each subsequent pass a violation of the stated conclusion imposes the corresponding upper bound on $R$. Subdivide the survivors with step $.005$, replacing $u$ by $\max(u,1.50/H_0(H),1.13/H)$ and using $T=vH_0(H)/.975$ in the first comparison. Of 210 boxes only 22 start below 1.159. The refinements at $1.52$ and $1.55$ give eight empty and sixteen spectrally excluded boxes. Use the second comparison with $s_0=\max(u,R_0/H_0(H),l/H)$, $T=vH_0(H)$ and $d_0^n\le\max(1,l/H)$. The final cover in \fn{cut26.py} has 12 geometric and 48 spectral exclusions with 2,427 pieces.

In dimension 27 intersect the grid with the boundaries of the four input families in \fn{tiles.cover}. Their restricted $c$ intervals start at $1.00001$, so their union is determined by the furthest right endpoint. Of 413 remaining boxes, 356 are removed by $s<1.16$ and 20 by $C<1.39$ and the gradient bound. The remaining 37 lie in the 56 parents of the joint test, with any omitted upper strip checked separately. This takes 79 certificates, 185 cells and 3,757 pieces.

For $28\le n\le38$ use the four subdivisions for dimensions $28$--$31$, $32$--$35$, $36$--$37$ and $38$, respectively. Each nonempty parent is tested as a whole, excluded by a gradient bound, or split into two closed children along the recorded coordinate. The counts of spectral tests are
\begin{equation*}
\begin{array}{c|rrrrrrrrrrr}
 n&28&29&30&31&32&33&34&35&36&37&38\\\hline
 \#&54&66&70&110&94&88&111&226&179&288&315 .
\end{array}
\end{equation*}
These 1,601 tests comprise 81,324 radial pieces. The gradient bounds used to discard boxes are proved without any induction on dimension.
\end{proof}

\section{The double Funk transform and the cost of angular moments}\label{angularcost}

\subsection{Two laws on the same rays}
Let $\dd\mu=f\dd\sigma$ and $\dd\nu=y^n\dd\sigma/A$. A random point with density proportional to $\exp(-\|x\|_K)$ can be written as $R_1y(\theta)\theta$ with $\theta\sim\nu$ and $R_1\sim\Gamma(n,1)$ independent. Divide by $s\sqrt{n+1}$ to whiten it. For the uniform law the whitening factor is $\sqrt{n+2}/s$. Applying \eqref{letwin} to each law and integrating the fourth radial moment gives, for every real symmetric $B$,
\begin{equation}\label{momentlaw}
\langle y^{n+4}(\theta^\top B\theta)^2\rangle
 \le \frac{As^4}{n(n+2)}\lambda_n\{8\operatorname{tr}B^2+(\operatorname{tr}B)^2\},
 \quad\lambda_n\in\left\{\frac{n+4}{n+2},\frac{n+1}{n+3}\right\}.
\end{equation}
The factors are in the order uniform, exponential. Thus $\av{y^{n+4}}\le DAs^4$, $D=(n+8)\lambda_n/(n+2)$. Interpolate $s^4$ by its secant in $s^2$. Taking linear combinations of $B_0$ and $\Id$ retains the actual mixed moment $\av{y^{n+4}Y}$ on the left and no cross term on the right. With the scaling of the tables the coefficient condition is $v^2 b_{xy}^2\le\beta\tau$ for the two diagonal weights $\beta,\tau$.

The eleven choices in \fn{tracebound} satisfy
\begin{equation*}
f\{y^5-1-b(y^3-1)+a(y-1)\}+(5-3b+a)(1-f)/m\ge0 .
\end{equation*}
Divide by $f$. The term $(y^{-m}-1)/m$ increases with $m$ and has positive coefficient. Check $m=38$ by removing the double zero and testing $[0,3]$ and the translated positive half-line. Integration gives
\begin{equation*}
A\ge A_0(s)=\max_{a,b}\frac{1-b+a}{a-bs^2+Ds^4}.
\end{equation*}
The denominators are positive and decreasing where used. Also $p=y/s\ge p_0$ satisfies $\E_\nu p^2=1$, so
\begin{equation*}
1/p-1+(p^2-1)/2=(p^2-1)^2\frac{p+2}{2p(1+p)^2}
\end{equation*}
gives $s/A\le1+(D-1)(p_0+2)/(2p_0(1+p_0)^2)$. For $(K_0,b)=(8,2),(9,2.2),(10,2.4)$ and $y\le b$ the same polynomial test at $m=37$ gives $f(1+K_0(y-1)-y^3)+(K_0-3)(1-f)/m\ge0$, hence $A\ge(K_0-1)/(K_0-s^2)$.

\subsection{A lower bound for the gradient energy}
Put $G=\av{|\nabla z|^2}=-\av{dt}$, $V_z=\av{d^2}$ and $X_0=\av x-1$. From $\nabla x\cdot\nabla z\ge xz-z^2/c$ and $x^2+|\nabla x|^2\le r^{-2}$ we have
\begin{equation}\label{gradbase}
1\le (1+V_z)/c+\sqrt{(r^{-2}-1)(G+V_z)} .
\end{equation}
Retaining $X_0$ adds $X_0$ on the left and subtracts $2X_0+X_0^2$ in the first factor under the radical. Write $D_0=r^{-2}-1$. Young's inequality and $V_z\le G/(2n)$ give for $H_1>0$, $\alpha\ge1/c$,
\begin{equation*}
1+(1+H_1)X_0\le\alpha+H_1D_0/2+W G/(2H_1),\qquad W=1+(1+2H_1\alpha)/(2n).
\end{equation*}
If $2H_1(1+H_1)\ge\lambda W$ we may replace $G$ by $G-\lambda X_0$ and the left side by 1. Alternatively $\av{z\log f}\le\av{z\log z}\le V_z$ implies $\av{zx}\ge1-V_z/m$, giving
\begin{equation*}
1\le(1+V_z)/c+V_z/m+\sqrt{D_0G}.
\end{equation*}
Finally the form $\av{\nabla x\cdot\nabla z}-\av{(x-\bar x)d}$ has multipliers $j(j+n-2)-1$ on each positive degree. Cauchy in the gradient norms gives directly
\begin{equation*}
1+X_0\le(1+V_z)/c+\sqrt{D_0G}.
\end{equation*}

\subsection{An upper bound from the double transform}\label{doublefunk}
Write $t=|\theta\cdot\theta'|$ locally in kernel formulas and $q=\sqrt{1-t^2}$. Two successive equators have the one-coordinate law of the sphere in one lower dimension, so the kernel of $\F^2$ is $\gamma/q$. Applying $-\Delta$ gives $G=\E_{\mu\otimes\mu}K(t)$ with
\begin{equation*}
K(t)=\gamma((n-3)t^2-1)/(1-t^2)^{3/2},\quad
 \gamma=\mathrm B(1/2,(n-1)/2)/\mathrm B(1/2,(n-2)/2).
\end{equation*}
The boundary flux on deleting a cap of radius $\epsilon$ is $O(\epsilon^{n-4})$. Subtract $-1+(n-4.5)t^2$ from $K/\gamma$. The remainder is $t^4 q^{-3}L(q)$ with
\begin{equation*}
 L(q)=\frac{(n-4.5)(q^3+2q^2)+(n-4)(2q+1)}{(1+q)^2}
 \le L(1)=1.5n-51/8.
\end{equation*}
Let $D_4=6(n+1)As^4/[n(n+2)(n+3)]$. By the single cone comparison for the fourth moment, $\av{y^{n+4}(e\cdot\theta)^4}\le D_4$. In fact the profile with matched second moment has half-width $s\sqrt{(n+1)/2}$. The ratio to the cone with the same half-width is increasing by power concavity, giving the width bound. For the matched cone the density difference has signs $-,+,-$. Subtract the secant of the square at the squared crossing points to obtain the fourth moment bound.

Put $\delta_2=\|\av{f\theta\theta^\top}-\Id/n\|_{\HS}^2$. By Cauchy against a traceless unit matrix, subtracting $\xi g$ from $f$, and by \eqref{momentlaw},
\begin{equation*}
 \delta_2\le\frac{8(n+4)As^4}{n(n+2)^2}\av{y^{n-6}(1-\xi y^3)^2}.
\end{equation*}
For $\xi=1$ the last average is at most $.476 A(s^2-1)$, by the pointwise comparison with $.476(y^{n+2}-y^n-2(f-1)/m)$. Divide by $f$ and check the polynomial after removal of the double zero at $n=27$. For $n\ge38$ one can replace the bound by the minimum of $\lambda(A-1)+(1-\xi)^2$ over the six pairs in \fn{Window.py}. The pointwise majorant is
\begin{equation*}
 f\{\lambda(y-1)+(1-\xi)^2\}
 +\{\lambda+5(1-\xi)^2+6\xi(1-\xi)\}(1-f)/m .
\end{equation*}
The same monotonicity in $m$ applies. For $P=(n+4)/5$, factor $(y^{n+4}t^4)^{1-1/P}$ from the remainder and apply H\"older in the first direction. Thus
\begin{align*}
 G/\gamma&\le -1+(n-4.5)(1/n+\delta_2)\\
 &\quad+L(1)D_4^{1-1/P}
 \left(\frac{\mathrm B(5/2,(n-1-3P)/2)}{\mathrm B(1/2,(n-1)/2)}\right)^{1/P}.
\end{align*}
One may retain $L(q)^P$ inside the integral. For $V_z$ retain the degree-two contribution $n(n+2)\delta_2/(2m^2)$ and use the gap $4(n+2)$ thereafter. Substitution in \eqref{gradbase}, with $r=uL_0(L)$, excludes $C\ge1.39$ for $27$--$40$, $C\ge1.35$ for $41$--$89$, and $C\ge1.32$ for $90$--$247$ by the subdivisions in \fn{grad.py} and \fn{Window.py}. For 26 use $L_0(1.75)>1$.

\piece{Retaining radial dependence}
Taking the upper tangent of the concave power at $A_+=\min(v,h/L)$ gives coefficients $g_0,g_1$ with
\begin{equation*}
G\le g_0+g_1 A+r_2\langle Y^2\rangle,\qquad r_2=2\gamma(n-4.5)/(n(n+2)).
\end{equation*}
Here $r_2$ only denotes the coefficient in this display. Equivalently, project in the direction $Y$ and use $\av{gY}=0$ and \eqref{momentlaw} to get
\begin{equation*}
\|Y\|_2^2\le4\lambda_n A_+ v^4\langle y^{n-6}(1-\xi y^3)^2\rangle.
\end{equation*}
For $\alpha,\eta,b_2\ge0$, $b_0=\alpha r_2+\eta$, $b_1^2\le b_0 b_2$, it follows that
\begin{equation*}
\left\langle\alpha(dt+g_0+g_1 y^n)-\eta Y^2
 +4\lambda_n A_+v^4 y^{n-6}(b_0-2b_1y^3+b_2y^6)\right\rangle\ge0.
\end{equation*}
The choice is $\xi=b_1/b_0$ when $b_0>0$, and otherwise $b_1=0$. Extra radial coordinates are $f$ times step or piecewise affine functions. They enter only through orthogonal projection. Functions differentiated in the curvature term are continuous at every break. On the positive symmetric remainder one can symmetrize $ff'$ to $y^{n-2}(y')^n$ by the arithmetic-geometric mean inequality. The exponent becomes $(n+4)/4$, and the tangent at 1.7 bounds the remaining power of $\Phi_4$. A scalar alternative uses $\xi=1.2,1.3,\ldots,1.6$, $\ell_0=1/(\xi^2(1+2\xi))$, $k=(1+2\xi+3\xi^2)\ell_0$, and
\begin{equation*}
y[1-k(y-1)+\ell_0(y^3-1)]-1=\ell_0(y-1)(y-\xi)^2(y+1+2\xi)
\end{equation*}
Multiply by $y^{n-2}$. For $y<1$ bound each $y^{n-2}(1-y)^j$ at $(n-2)/(n-2+j)$. Elsewhere there is no negative part.

\subsection{Signed angular integrals}
Put $Z_2=nt^2$, $T=As^4$, $\beta_n=8(n+4)/(n+2)^2$. For $a_0,b_0,U\ge0$ define
\begin{equation*}
P(y)=\frac{(f-a_0g-b_0)^2}{y^{n+4}+U}.
\end{equation*}
Cauchy's inequality in a traceless matrix direction, the vanishing second projection of $g$, and conditional integration in one direction yield
\begin{equation*}
\mathbb E_{\mu\otimes\mu} Z_2\le1+(\beta_n T+2U/(n+2))\langle P\rangle,\quad
 \mathbb E_{\mu\otimes\mu} y^3 Z_2=As^2,\quad
 \mathbb E_{\mu\otimes\mu} y^5 Z_2^2\le\frac{3nT}{n+2}\langle f\Phi_4\rangle .
\end{equation*}
For $d_0,j,T_0,\lambda\ge0$ put $B=\beta_n d_0$, $J=3nj/(n+2)$. Let $I_0$ bound the integral against the spherical law of $t$ of the supremum over the radial interval of
\begin{equation*}
y^m[K(t)-a-by-c'y^3-(d_0+ey^3)Z_2-jy^5 Z_2^2]
 +(T_0B+2Ud_0/(n+2))P(y)+\lambda(1-1/y).
\end{equation*}
Integrate the first direction against $\sigma$, the second against $\mu$. With $I=I_0$ only in the next display this gives
\begin{equation*}
G-\lambda X_0\le a+d_0+I+bA+(c'+e)As^2+JT\langle f\Phi_4\rangle+B(T-T_0)_+\langle P\rangle .
\end{equation*}
In dimension 39 include $T_0J f F_2(1/y)$ in the integrand for the directional envelope $F_2$. Checking $BP/f+JF_2\le .32$ leaves $.32(T-T_0)_+$ in place of the last two terms. The two exceptional boxes in \fn{dualgrad} use $128\times256$ endpoint tests, with upper bounds $.999397106$ and $.987550540$ for the second gradient comparison.

For $U>0$ clear the positive denominator and use ratios of Bernstein coefficients. In $t^2$ the function $K$ is convex. The error from interpolating a negative quadratic is bounded by a quarter of the squared mesh times its absolute quadratic coefficient. The sign of its multiplier determines which bound to use for $K$. Integrate the signed bounds, using the polynomial density in odd dimension and a bounded square-root error in even dimension. In the final strip integrate a multiple of $(1-t^2)^{(n-6)/2}$ separately. The mesh and error terms are specified in \fn{dualgrad}, \fn{signed}, \fn{series} and \fn{mixed}. In dimension 41 the bounds used are $I_0\le-.064173$ and $P\le.032+f(.06+.6(y-1))$. In dimension 42 the sixth choice has $I_0\le-.051851$ and, with $Z_0=1-.55y^3$,
\begin{equation*}
P=.0432+f\frac{f Z_0^2-.72 Z_0-.0432y^5}{3+y^{46}} .
\end{equation*}

For the angular certificates with seven coefficients assume $\Phi_4\le a'+b's/h_K$, $0\le q\le b'$, and put $C_*=v/(L A_-)$. Since $s/h_K\le\min(v/y,C_*z)$,
\begin{equation*}
\Phi_4\le a'+(b'-q)v/y+q C_*z .
\end{equation*}
With $\rho_0=(B/J)(1-T_0/(A_+v^4))_+$ check, for $k>0$ and $T_2\ge0$,
\begin{equation*}
P_0+f(Q_0+R_0y+S_0y^3+T_2y^5)\ge
 \rho_0 P+f[a'+(b'-q)v/y+q C_*]+(q C_* f-p)^2/(4k).
\end{equation*}
Completing the square and using $\av d=0$ bounds $\rho_0\av P+\av{f\Phi_4}$ by the mean on the left plus $kV_z$. The coefficient of $G$ becomes $1-JTk/(2n)>0$. After checking the net coefficient of $X_0$ in Young's inequality, multiply by $As^2$ and test the cubic in $A$ and the polynomial in $s$ on each strip from $A_0(s_{\min})$ to $s_{\max}$.

\piece{The constant harmonic}
Let $\mathbf U$ be the column of radial functions, including the piecewise multiples of $f$. In the direct quadratic form we may subtract any fixed column $r$ from $\mathbf U$. This leaves the positive degrees unchanged. Since $d,t,Y$ have zero mean, the constant contribution is
$(\bar{\mathbf U}-r)^\top B(\bar{\mathbf U}-r)\ge0$, with $B$ the positive radial matrix obtained as the limit in high degree. In particular one may choose $r$ as the value of $\mathbf U/f$ at a single radius with a fixed choice of branch. All products of means in the kernel estimates continue to use the original functions.

\subsection{Using a common remainder}
Let $T=(y/s)^2$ and $a=s^2/v^2$, so $\E_\nu T=1$. For each upper envelope $F_q$,
\begin{equation*}
K_qD_q-\bar D_q
 \le As^2a^{q-1}(F_q-1)-\{\bar D_q-As^2a^{q-1}\}.
\end{equation*}
Bound $As^2a^{q-1}$ by the endpoints $cu^2(u/v)^{2q-2}/H,cv^2/L$, taking the maximum of the two products with $F_q-1$ before using a secant. The expression in braces is nonnegative. Compare the tangent remainders at one of $T^q$ and $T^{-1/2}$. Their ratio increases since the ratio of second derivatives increases, by two successive weighted averages. Its value $k_q$ at $L_0(L)^2$ gives the lower bound $s^2a^{q-1}k_q(s-A)$ for the expression in braces. Alternatively prove $\bar W\ge\omega\ge0$ by bounding $W$ below by $\omega f$ plus a nonnegative combination of
\begin{equation*}
 y^n-A_- f,\quad A_+f-y^n,\quad g-u^2y^n,\quad v^2y^n-g,\quad Dv^4y^n-y^{n+4}.
\end{equation*}
The secant in $s^2$ with $\beta_q=\sum_{j=0}^{q-1}(u/v)^{2j}$ gives
\begin{equation*}
\bar W(\bar D_q-As^2a^{q-1})\ge
 \omega\langle D_q-\beta_q g+(\beta_q-1)v^2y^n\rangle .
\end{equation*}
To see the direction of the secant step, let $J=\bar D_q-As^{2q}/v^{2q-2}$. Jensen gives $J\ge0$ and the chord gives
\begin{equation*}
 J\ge\av{D_q-\beta_qg+(\beta_q-1)v^2y^n}.
\end{equation*}
Thus $\bar W J\ge\omega J$ regardless of the sign of this last average. In the computation the lower bound for $W$ is tested on every radial part with the same coefficients. The indicator \fn{boost} selects this calculation, and \fn{lift} gives the coefficients for each active order. Only the entries paired with a nonzero test vector contribute. The alternative slope estimate is set to zero in this branch. Independently, integration by parts gives $\av{ft}\ge m\av{y^n z(cx-z)/c}$ with $t=\Delta z$. For $q>12$ a valid replacement for $U_q$ is
\begin{equation*}
U_{12}\prod_{i=12}^{q-1}\left[\frac{n+2i}{2i+1}(R_*/v)^2\right] .
\end{equation*}
Keep the original degree $q$ in the kernel and start the spectral tail after $2q$. From Section~\ref{stein} the fourth trace-free moment of the whitened uniform body has squared norm at most $q_n n$. Restoring its radial factor gives the following upper bound for $\|\Pi_4D_2\|^2$:
\begin{equation*}
q_n n\,\frac{n(n+2)(n+4)(n+6)}{24}
 \left(\frac{(n+4) A_+ v^2}{n(n+2)^2}\right)^2 .
\end{equation*}
The choices $q_n=42$ and $(288/7)[(n+1)(n+2)/((n+3)(n+4))]^2$ are both permitted by the bound there.

\piece{Matching the fourth moment}\label{matchfour}
For the mixed test in dimension 79 set $M_j=\Phi_j$ for $j=4,6$. On the positive half-line normalize the marginal of the uniform law on $K$ to a probability density. It is nonincreasing and log-concave. Compare with the densities proportional to $\exp(-(x-r)_+)$, $0\le r<\infty$, rescaled to the same second moment. Include the uniform density on an interval as $r=\infty$. The exponential and uniform laws give the largest and smallest possible fourth moments. Indeed the difference of the given density and the exponential has at most two sign changes, ending with negative sign, by log concavity and bounded support. For the uniform law there are at most two changes ending with positive sign, by monotonicity. Unless the densities agree, matching mass and second moment forces both changes. Integrate the difference against $(x^2-x_1^2)(x^2-x_2^2)$ at the crossing points to obtain the assertions.

By continuity choose a model matching also the fourth moment. At a finite parameter the density difference has at most one crossing on the constant part and at most two on the exponential part. Matching all three moments forces three changes unless there is equality. The same product argument with three factors gives an upper bound on the sixth moment. For every higher even moment the difference between $u^k$ and its quadratic interpolant at the three squared crossings has the sign of the same cubic, since the third derivative is nonnegative for $u\ge0$. This proves the same bound by the matching law for all $k\ge3$. For the uniform endpoint equality already follows from the fourth moment comparison. The argument extends to unbounded log-concave marginals. In the exponential comparison the nonnegative set of the difference is an interval, and matching mass and variance forces two crossings unless the laws agree. In the plateau comparison the only possible pattern with three crossings is $+,-,+,-$.

To compute this bound put $H_i(r)=r^{i+1}/(i+1)+\sum_{j=0}^i i!r^j/j!$. The model fourth and sixth ratios are
\begin{equation*}
 p(r)=\frac{(n+4)H_4H_0}{3(n+2)H_2^2},\qquad
 q(r)=\frac{(n+4)(n+6)H_6H_0^2}{15(n+2)^2H_2^3}.
\end{equation*}
Both decrease, as is seen by differentiating and checking the coefficients of the numerators. For a cap $M_4\le U$ and $b\ge2$, bound $M_6-bM_4$ by the maximum $w$ of $q(r_i)-bp(r_{i+1})$ over consecutive grid points $r_i/(1+r_i)=i/800$ with $p(r_{i+1})\le U$. Set $m_4=p(\infty)$ and $a_-=u^2/v^2$. The normalized difference
\begin{equation*}
 \frac{(K_3D_3-bK_2D_2)-(\bar D_3-b\bar D_2)}{As^2}
 =a^2(M_6-\E_\nu T^3)-ba(M_4-\E_\nu T^2)
\end{equation*}
is at most
\begin{equation*}
 a^2(w-1+b)+a(b-2a)(\E_\nu T^2-1)+ba(1-a)(1-M_4),
\end{equation*}
since $\E_\nu T(T-1)^2\ge0$. Use $a_-\le a\le1$, $1\le\E_\nu T^2\le D$ with $D$ from the exponential law, and $M_4\ge m_4$ to get the bound
\begin{equation*}
 (w-1+b)_++(b-2a_-)(D-1)+b(1-a_-)(1-m_4).
\end{equation*}
The five records using this test take $U$ from the fourth moment envelope on each radial piece.

\piece{Volume ratios}
For dimensions 42 and 43 take $M(t)=\av{\min(y,t)^n}$. Its $n$th root and its logarithm are concave by Brunn--Minkowski. If $t<p$, $M(t)/M(p)\ge b_0$, $T=(1-\gamma)p+\gamma t$, then
\begin{equation*}
M(T)\ge M(t)+\frac{b_0^\gamma-b_0}{1-b_0}[M(p)-M(t)].
\end{equation*}
This follows by monotonicity of the secant expression for $b^\gamma$. The two one-sided derivatives of $M^{1/n}$ compared with its secant give
\begin{equation*}
\begin{aligned}
 t^n\Pr(y>t)&\ge\frac t{p-t}\frac{b_0^{(n-1)/n}-b_0}{1-b_0}[M(p)-M(t)],\\
 p^n\Pr(y>p)&\le\frac p{p-t}\frac{1-b_0^{1/n}}{1-b_0}[M(p)-M(t)] .
\end{aligned}
\end{equation*}
At a branch with $\ell\le M(a)/M(b')\le h$ use log concavity between the two points and prolong the chord of $M^{1/n}$ for upper bounds outside. For example at $t<a$ the factor on $M(a)^{1/n}$ is $1-(a-t)(h^{-1/n}-1)/(b'-a)$. The right derivative gives the strict event, consistent with the half-open convention for $x$. Before combining branches verify identical $a,b'$ and coverage of the ratio from zero to one.

\subsection{Transport bounds on the parameter region}\label{transmid}
Send a standard Gaussian by its gradient transport $T_0$ to the law proportional to $\exp(-\|x\|_{K/s}^2/2)$. This law is isotropic. Write $\tau=\nabla T_0$, $D_0=\Id-\E\tau$, $B=1-\tr D_0/n$, $e=\log s-(\log A)/n$. Then $0\preceq D_0\preceq\Id$ by Gaussian integration by parts and Cauchy. After removing the linear part of the odd transport, the third Gaussian spectral gap gives
\begin{equation*}
\mathbb E(\tau-I)^2\succeq6D_0-2D_0^2 .
\end{equation*}
We detail the numerical inequalities used here since the position differs from the one in Proposition~\ref{support}.

The entropy identity is $ne=\tr D_0+\E\tr\phi(\tau)$, $\phi(x)=x-1-\log x$. Use the weighted inequality of Section~\ref{transport} for the nondecreasing weights $x^i\ind_{x>b}$, with $H=(x^i-b^i)_+/i$, $U=(x^{2i+1}-b^{2i+1})_+/((2i+1)x)$. By approximation and the even Poincar\'e inequality,
$\E\tr(H^2-U/2)(\tau)\le\tr(\E H)^2$. For the first family $i=1$, $b\ge1$, use $0\preceq\E H\preceq\E N-D_0$, $N=(\Id-\tau)_+$. Thus the right side is at most $\E\tr N^2-\tr D_0^2$. For the other family use $J=H-\lambda(x-1)$ and $W=1+t(x-1)$. The Schur complement with $\E W(\tau)\preceq\Id$ gives the bound $\E\tr(J^2/W)(\tau)-\lambda^2\tr D_0^2$.

For the 22 terms of \fn{Bound.py}, take $c_0=.332$, $t=1/2,\lambda=6/5$ in the second family. Write $B_j=\sum\omega_i\lambda_i^2\max(0,t_i)^j$ with $t_i=-1,\lambda_i=1$ for the first family and $0^0=1$. On $x\ge1$ the weighted sum of $H^2-U/2$, less the second-family costs, added to $\phi$ dominates $c_0(x-1)^2$. On $x<1$ expansion gives residual coefficients $.5-c_0-B_0$ and $1/(j+2)-B_j$ for $1\le j\le11$, with nonnegative tail. Trace convexity and $\E N\succeq D_0$ therefore give $ne\ge\tr(D_0 P(D_0))$ with
\begin{equation*}
 P(d)=1+6c_0+(.5-3c_0)d+\sum_{j=1}^{11}(1/(j+2)-B_j)d^{j+1}>20/7
 \quad(0\le d\le1).
\end{equation*}
This proves $B\ge1-.35e$, which implies all 133 bounds on $B$ in the corresponding transport table.

For the cubic variant use 21 weights with $t=.65$ in the second family. Denote by $q_0$ the scalar expression including $\phi$ after subtraction of both costs and put $B_0=\sum\omega_i\lambda_i^2$. Then
\begin{equation*}
ne\ge\operatorname{tr}D_0+\mathbb E\operatorname{tr}q_0(\tau)+B_0\operatorname{tr}D_0^2 .
\end{equation*}
For an eigenvalue $d$ of $D_0$ choose one of eight intervals. The 404 pieces in \fn{Third.py} prove $q_0(x)\ge b_*(x-1)+c_*(x-1)^2-m_*$ on the entire positive half-line and
$-b_*d+c_*(6d-2d^2)-m_*+B_0d^2\ge2d+.16d^2+4d^3$, $c_*>0$. Test on its eigenvector and sum. Jensen gives $e\ge P_3(1-B)$, $P_3(t)=3t+.16t^2+4t^3$. The smooth approximation of Section~\ref{transport} is taken before imposing the section equation.

With $A_*=\max(1,A_0(u))$ use inverse tangents to bound $P_3^{-1}$ from above. The derivative of $s(1-P_3^{-1}(\log s-(\log A_*)/n))$ is at least $1-.35v$ on the boxes in use. If $b_3$ is its lower bound at $u$, then
\begin{equation*}
2sB\ge 2b_3+(1-.35v)\langle g-u^2 y^n\rangle/v^2 .
\end{equation*}
The analogous assertion holds with the linear estimate. Also $s^2B^2\le\av{h_K^2}$ by Cauchy on the Gaussian and target radii. Put $k_n=\kappa_n/(2\kappa_{n-1})$, $U_n=\sqrt{3/(n+2)}/k_n$. Filling the marginal of mass $k_n/C$ next to zero yields $h_K\le s C U_n$. Using $h_K=c/z$, $c\le sC$ and $z^{-2}=1-2d+(2/z+1/z^2)d^2$ yields
\begin{equation*}
 C\ge\frac{1-.35 e}{\sqrt{1+(2U_n+U_n^2)V_z}}.
\end{equation*}
Together with \eqref{snbox} and Section~\ref{doublefunk}, the least lower bound in the checks for $38\le n\le89$ exceeds $.93933$.

One may retain a loss in the radius comparison. Let $k=2R_*/l+(R_*/l)^2$, $D(z)=1-2d+kd^2$. Then $z^2D(z)\ge1$ on the range used and is increasing above 1. Set $L_*(w)=0$ for $w\le1$ and otherwise, with $a=\min(w-1,1/k)$, set
\begin{equation*}
L_*(w)=1-\frac1{w^2(1-2a+ka^2)} .
\end{equation*}
Write $T_0=R_1y(\theta)\theta/s$ and $Z=R_2\omega$ for the image and source in the transport coupling. Each $R_i$ has the $\chi_n$ distribution, independent of its own direction, and $\theta\sim\nu$. Define $J=1-L_*$. With $w=c/y(\theta)$,
\begin{equation*}
 sT_0\cdot Z\le R_1R_2\min(y(\theta),h_K(\omega))
 \le c R_1R_2\sqrt{J(w)D(z(\omega))}.
\end{equation*}
For $w>1$ use the minimum of $D$ on $z\le w$ and the monotonicity of $z^2D$ on $z\ge w$. For $w\le1$ use $z^2D(z)\ge1$. Gaussian integration by parts gives $\E T_0\cdot Z=nB$. Applying the arithmetic--geometric mean inequality to the two factors $R_1\sqrt{J}$ and $R_2\sqrt{D}$ gives $2sB\le c(1+kV_z)+c\E_\nu J(c/y)$. In particular, since $L_*$ is nondecreasing and $c/A\ge L$,
\begin{equation}\label{trsign}
 0\le2c-2sB+ckV_z-L\av{L_*(lP_i)y^n},\qquad x\in[P_i,P_{i+1}].
\end{equation}
Here the average uses the left endpoint of the piece containing $x$.
Without this loss $(sB)^2\le c^2+(2cR_*+R_*^2)V_z$. In $80$--$89$ the latitude estimate is also used in covariance position with $H_f\le m\log v$. Subtraction of $b(1-nt^2)$ with $b>0$ now costs at most $b(v^3-1)$ since $n\av{ft^2}\le(As^2)^{m/(n+2)}$.

\piece{Transport coefficients on a parameter box}
Set $A_* =1$ or, from dimension 44 on, use the maximum of $1$ and the eleven bounds $A_0(u)$, truncated at $u$. In either case $A_*\le A$. By the proof of Proposition~\ref{ent}, for $u\le s\le v$ we have $e\le E(s)$, where
\begin{equation*}
 E(t)=\min\left\{\tfrac12\log(\pi(n+2))-\tfrac1n\log\Gamma(1+n/2)
 -\tfrac12\log(2\pi e_{\rm nat})+.18931,\ \log t-\tfrac1n\log A_*\right\},
\end{equation*}
and $e_{\rm nat}=\exp(1)$. Let $p$ be the constant in place of $sB$ on the right of \eqref{trsign}. For ordinary records the sufficient test is $0<p\le u$ and $P_3(1-p/u)\ge E(v)$. Then $B\ge p/u$. For $0\le\tau_A\le\tau$, the following integrand has nonnegative mean.
\begin{equation*}
 \tau\{2c+ckd^2-L L_*(lP_i)y^n-2p\}
       +2\tau_A p(1-y^n/u).
\end{equation*}
Indeed, $(\tau-\tau_A)p+\tau_A pA/u\le\tau sB$ by $A\le s$ and $u\le s$. The second summand need not have positive integral on its own.

On the branch \fn{tight} we use $P_3(1-p/u)\ge E(u)$ and $\tau_A=0$. The derivative of $t(1-P_3^{-1}(E(t)))$ is at least $1-(\log v)/3-1/3\ge1-.35v$ almost everywhere since $P_3'\ge3$. Hence one may subtract
$\tau_r(1-.35v)(g-u^2y^n)/v^2$, $0\le\tau_r\le\tau$, since $A(s+u)\le2v^2$. The checks of \fn{audit/prices.py} use the constants for the chosen branch. In either branch the coefficient of $(70d)^2$ in the negative of the comparison is $-\tau ck/4900$.
\subsection{A parallel-body inequality}
Set $\mathcal P=n\log c-\log A\ge0$. The support and gauge of $K/c$ are $1/z$ and $cx$. With $d_i$ the eigenvalues of the spherical Hessian of $z$, the change of variables of Lemma~\ref{parallel} gives
\begin{equation*}
e^{-\mathcal P}\ge\left\langle Q\right\rangle,\quad
 Q=\left(\frac{1+\varepsilon z}{z(1+\varepsilon cx)}\right)^n
 \prod_i(1-\xi_i),\qquad \xi_i=\frac{\min(d_i/z,1)}{1+\varepsilon z},
\end{equation*}
Indeed the boundary point with normal $\theta$ after addition of $\varepsilon B_2^n$ has gauge at most $1+\varepsilon cx$. Before addition the curvature matrix is positive semidefinite. Dropping the positive rank-one term in the Hessian of $1/z$ gives the other eigenvalue bound. Rotation smoothing, strong $W^{2,2}$ convergence and Fatou justify the formula for nonsmooth bodies.

Put $w=\min(1,z^4)$, $b=\bar w\ge1-2\sqrt{V_z}\ge b_*>0$. Jensen with $w/b$ gives $b\mathcal P\le\av{-w\log Q}+16V_z/b_*$. Tangents at one, $(w-1)(cx-1)\le(w-1)d$ and $\av{wd}\le4V_z$ bound the power term by $4nV_z+n\varepsilon\av{cx-1}/(1+\varepsilon)$. The linear Hessian term is at most $G$ by integration by parts. For $J(t)=-\log(1-t)-t$, monotonicity of $J(t)/t^2$ and of $z^2J((1+\varepsilon z)^{-1})$ gives $wJ(\xi_i)\le\Psi d_i^2$ with $\Psi=J(1/(1+\varepsilon))$. Let $p(c)$ interpolate downward endpoint bounds for $n\log c-\log v$. Even when $p(c)<0$, $b_*p(c)\le b_*\mathcal P\le b\mathcal P$ since $\mathcal P\ge0$. Bochner's identity gives, with $t=\Delta z$,
\begin{equation*}
0\le\left\langle \Psi t^2+((n-2)\Psi-1)dt+(4n+16/b_*)d^2+
 \frac{n\varepsilon}{1+\varepsilon}(cx-1)-b_*p(c)\right\rangle.
\end{equation*}

\begin{test}[Dimensions 39--89]\label{to89}
The comparisons above exclude all entries in the indicated parameter ranges.
\end{test}
\begin{proof}
Parts C--E give the following counts by dimension. The third column counts the radial subdivisions of the spectral tests.
\begin{center}
\begin{tabular}{@{}lrrl@{}}\toprule
Range&Spectral tests&Pieces&Other tests\\\midrule
39&444&22,571&Subdivision and gradient\\
40--43&957&49,811&Volume ratios\\
44--79&9,184&600,053&216 angular, 1,213 scalar\\
80--89&1,837&100,826&407 scalar\\\bottomrule
\end{tabular}
\end{center}
The 957 tests include 29 for dimension 40 stored with the dimension-39 data. In dimensions 40 and 41 the two main trees have 289 and 72 tests. The families \fn{V0} through \fn{V6} cover from $s=1.14$ upwards, with \fn{V7} completing the lower part on $[1.152,1.156]$. The \fn{U} family covers the upper $C$ region on $[1.07,1.14]$ in dimension 41. Of 32 and 10 resulting outer boxes, the next subdivision leaves eleven in dimension 41. The radial comparison excludes these eleven boxes. In dimension 42 it reduces the domain to 24 boxes, requiring 159 branch tests on 106 leaves. Dimension 43 starts with 63 roots and uses six angular rectangles and 129 leaves.

For $44$--$89$ start on $[.938,1.35]\times[1,S]$, with $S\ge S_n$ as in the input tables. The 1,186 additional tests in $71$--$79$ are included above. Match each record to its verified digest, using the six tightened endpoints in $80$--$89$. The program \fn{Scan.py} applies the closed-box test of Section~\ref{verification} in both coordinate orders. It assigns each full rectangle to a test before the geometric inequalities narrow its coordinates, so overlaps leave no ambiguity.
\end{proof}

\part{Volume comparison from dimension ninety onwards}
\section{Angular position and covariance bounds}\label{positionbounds}
Assume from now on that $K$ satisfies \eqref{main} and is not an ellipsoid. Use the maximizer of Section~\ref{interior} with $S=C_K$ and $\tr S=n$. We abbreviate the normalized product $h_K z$, previously $c/I$, by $c$ throughout this part. Thus
\begin{equation*}
\begin{adjustbox}{max width=.975\linewidth}$\displaystyle t=\rho_K,\quad I=\langle t^{n-1}\rangle,\quad b=I/A,\quad f=t^{n-1}/I,\quad
 d\mu=f\,d\sigma,\quad X=\sqrt n\,\theta,\quad z=\mathcal R f,\qquad h_K z=c.$\end{adjustbox}
\end{equation*}
In particular $\CC=bc$, $\E_\mu XX^\top=\Id$, $S=b\E_\mu t^3XX^\top$, and $\dd\nu=bt\dd\mu$ is cone probability. We have $\E_\nu t^2=1$. For $\delta=-\tfrac12\log\det S$, the affine and entropy estimates read
\begin{equation*}
\begin{gathered}
A=e^{-a-\delta},\qquad 0\le\delta\le n\log b,\qquad 0\le H_f\le a,\\
0<a\le a_n=\tfrac n2\log(\pi(n+2))-\log\Gamma(1+n/2)-1.2296n .
\end{gathered}
\end{equation*}
The quantity $p$ of \eqref{deficits} is unchanged by dilations. In particular $p=p(J^\circ)$, where $J=cK^\circ$ has radial function $z$. Its support function is $H=c/t$. This distinction is needed when we differentiate. Write $r=a/n$ and $h_*=H_f/a$. In this part $L$ denotes a lower bound for $A^{1/n}$.

\subsection{The radial law and its angular marginal}
Let $Y$ be uniform on $\sqrt{n+2}K$, $R=|Y|/\sqrt n$, $Q=R^2$, $b_*=\E R^{-1}$. Direct integration gives
\begin{equation*}
 b_*=\frac n{n-1}\sqrt{\frac n{n+2}}\,b,\qquad
 \dd\mathbb P_*=(Rb_*)^{-1}\dd\mathbb P,\qquad
 \mathcal L_*(Y/R)=\mathcal L_\mu(X),\qquad
 \E R^{-3}YY^\top=b_*\Id .
\end{equation*}
In particular $b\le b_*$. Put $d_0\ge\|S-\Id\|_{\HS}^2$, $\alpha\ge\|S\|_{\op}$, $\delta_+\ge\delta$, $v\ge\Var Q$. On a strip take $L=\exp(-r_+-\delta_+/n)$. The exponential gauge law and \eqref{letwin}, followed by conversion to the uniform law, give with $\eta=(n+3)(n+4)/((n+1)(n+2))$
\begin{equation*}
 V_r=(1+8(n+d_0)/n^2)/\eta-1\ge\Var Q,\qquad
 b\E_\mu t(t^2-1)^2=\frac{n(n+4)}{(n+2)^2}(1+\Var Q)-1\le V_t,
\end{equation*}
where $V_t$ uses $V_r$ in the middle expression. For a unit traceless matrix $P$ the same polar integration yields
\begin{equation*}
 b\E_\mu t^5P[X^2]^2=\frac{n(n+4)}{(n+2)^2}\E P[Y^2]^2\le 8\alpha^2+d_0 .
\end{equation*}
The brackets denote tensor evaluation. The cone comparison of Section~\ref{doublefunk} with the secant of $x^{j/2}$ gives for $j\ge2$
\begin{equation*}
\mathbb E|Y_e|^j\le c_{n,j}(S_{ee}/2)^{j/2},\qquad
 c_{n,j}=\frac{j![(n+1)(n+2)]^{j/2}}{\prod_{i=1}^j(n+i)}.
\end{equation*}
For $90\le n\le247$, use $\CC<1.32$ from Section~\ref{doublefunk}. The peak $bz/(2k_n)$ of the unit marginal in $K$ gives $bz\ge\sqrt{\pi(n+2)/(6(n+1)\alpha)}$ by the variance bound for a density of given height. Thus $t\le h_K\le1.32/(bz)<2.49$. Only $\CC$ was carried over from the covariance position.

\subsection{An auxiliary convex body}
Let $A_2$ bound $\E_\mu P[X^2]^2$ for every such $P$. Mix the original gauge with the Euclidean gauge, giving radial function $t/(1+3(t-1)/(n+2))$. Write
\begin{equation*}
w_j(t)=t^{j+1}(1+3(t-1)/(n+2))^{-n-j}.
\end{equation*}
The auxiliary exponential law divided by $\sqrt{n+1}$ has covariance $\E_\mu w_2XX^\top/U$, $U=\E_\mu w_0$. We have $w_2\le1$ and
\begin{align*}
 w_0&\ge1+(1-3n/(n+2))(t^3-t)/2 &&(.67\le t\le2.49),\\
 (1-w_2)^2&\le .12t(t^2-1)^2 &&(.75\le t\le2.49).
\end{align*}
These are the polynomial tests of \fn{Entry.py} after removal of the double root. Since $\E_\mu(t^3-t)=0$, put $U_-=1-3(.67)^{n-1}/L^n$, $m_0=.75^{n-1}/L^n$. Then $U\ge U_-$ and $\E_\mu(1-w_2)^2\le m_0+.12 V_t$. Applying \eqref{letwin} to the auxiliary law, the squared mean being bounded by Cauchy, gives
\begin{equation*}
 \E_\mu w_4P[X^2]^2\le
 \frac{n(n+1)}{(n+2)(n+3)U_-}\{8+(m_0+.12V_t)A_2\}.
\end{equation*}
Take $\ell=Le^{2/n}$ in the initial comparison and $F=n(n+1)/((n+2)(n+3)U_-w_4(\ell))$. The function $w_4$ is unimodal and the upper endpoint is checked against $\ell$. Below $\ell$ its relative loss is at most $3(1-t/\ell)$ for $t\ge.75$. Use the whole-sphere mean $2n/(n+2)$ and $x^{n-1}(1-x)\le1/(\mathrm e(n-1))$ to get the admissible bound
\begin{equation*}
 A_2=\frac{8F+6\mathrm e/((n-1)\ell)+2m_0}{1-F(m_0+.12V_t)} .
\end{equation*}
The denominator is checked positive. Here the inequality giving this expression is applied to the supremum itself. In the refined tests use $\ell=Le^{i/n}$, $0\le i\le3$ integral. For $x=t/\ell\le1$ use
\begin{equation*}
\frac{w_4(t)}{w_4(\ell)}\ge x^5 e^{3\ell(1-x)}\ge1-f_0(1-x).
\end{equation*}
Here $f_0=2.2$ for $\ell>.94$ and 3 otherwise. The comparison follows from the logarithmic derivative of the denominator and the sixth Taylor polynomial for the exponential. Replace the numerator correction by $2f_0e^{i-1}/((n-1)\ell)+2m_0$. One can also use
\begin{equation*}
(1-w_2)^2\le .16\,\phi(t)(t-1)^2,\qquad \phi(t)=(t+2)/2+3/(4t+2).
\end{equation*}
This is checked on $[.75,2.49]$, using derivative bounds near 1.

\piece{Successive improvements}
The identity $1-b^{-1}=\E_\mu(t+2)(t-1)^2/2$ gives $b\le(1-m_0-.6V_t)^{-1}$. Use $\psi(t)=t+t^{-1}+1/(t+2+t^{-1})$ and $(t^3-1)^2=t(t^2-1)^2\psi(t)$. Testing $S-\Id$ on its own normalized direction gives
\begin{equation*}
 \|S-\Id\|_{\HS}^2\le A_2\{b^2m_0+b V_t\max(\psi(.75),\psi(2.49))\}.
\end{equation*}
By the power mean in each direction $S\succeq d\,\Id$, $d=L^{3n/(n-1)}$. Hence $\delta\le\kappa d_0$, $\kappa=(d-1-\log d)/(2(1-d)^2)$. Start from Section~\ref{interior} and repeat seven times. To bound $b_*$ use
\begin{equation*}
 R^{-1}=1+(1-Q)/2+\chi(R)(1-Q)^2,\qquad
 \chi(R)=(R+2)/(2R(1+R)^2).
\end{equation*}
Use $.51$ for $\chi$ and integrate its positive excess against $nR^{n-1}/L^n$ below the unique crossing. With $b_+\ge b_*$ update the upper eigenvalue bound eight times by taking the minimum with
\begin{equation*}
 b_+\left(1+\frac{8\alpha-n(\eta-1)+
 \sqrt{(9-\eta)(8(n+d_0)-(\eta-1)n^2)}}{2n\eta}\right)^{3/2}.
\end{equation*}
This is the positive contraction estimate of Section~\ref{interior} with the exact $\eta$, using Jensen for $Q^{-3/2}$ under weight $Y_e^2/S_{ee}$.

For narrow entropy intervals write $H_2=8\alpha^2+d_0$ and set
\begin{equation*}
\phi(t)=(t+2)/2+3/(4t+2),\qquad
 d_*=\frac{(1-h_-)nr_+}{(n-1)(1-5\kappa C_0/(n-1))},
 \quad C_0=b_+^2 A_2+b_+H_2/4.
\end{equation*}
To see the source of this bound, $a-H_f=n\log b-\delta-m\E_\mu\log t$. Use $\log b\ge1-b^{-1}$ and $\E_\mu(t^3-t)=0$. The scalar inequality
$(t^3-t)/2-\log t\ge\phi(t)(t-1)^2$
follows by differentiation. Also $(t^2+t+1)^2\le5(1+t^5/4)\phi(t)$, as verified after clearing the positive denominator. Cauchy with $P$ gives $d_0$ replaceable by $5C_0\E_\mu\phi(t)(t-1)^2$. Absorption therefore gives $\E_\mu\phi(t)(t-1)^2\le d_*$ whenever the displayed denominator is positive. Now use the sharper identity
\begin{equation*}
\frac{111+69t^5}{40}\phi(t)-(t^2+t+1)^2
 =\frac{(t-1)^2(138t^5+621t^4+1289t^3+1557t^2+1185t+475)}{80(2t+1)}
\end{equation*}
to obtain
\begin{equation*}
\|S-\mathrm{Id}\|^2\le (111 b_+^2 A_2+69 b_+ H_2)d_*/40 .
\end{equation*}
Here and below a matrix norm without a subscript in a squared contraction is Hilbert--Schmidt. In an extreme direction use
\begin{equation*}
S_{ee}-1=b\mathbb E_\mu(t^3-1)(X_e^2-1).
\end{equation*}
For that direction use the auxiliary marginal fourth moment at most six times its variance squared. With the local notation $m=.75^{n-1}/L^n$, replace $A_2$ by
\begin{equation*}
\begin{gathered}
D_e=6H_0+\frac{9}{(n-1)\ell}+3m-1,\quad
 \ell=\min(1,Le^{1/n}),\\\
H_0=\frac{n(n+1)}{(n+2)(n+3)U_-w_4(\ell)},\quad m=.75^{n-1}/L^n .
\end{gathered}
\end{equation*}
The corresponding replacement for $H_2$, with $c_4=c_{n,4}/4$, is
\begin{equation*}
b\mathbb E_\mu t^5(X_e^2-1)^2\le\mathbb E(Y_e^2-Q)^2
 \le c_4\alpha^2-2\alpha+1+v+2\sqrt{(c_4-1)\alpha^2v}=H_e .
\end{equation*}
Apply the improved bound three times. For the radial refinement let
\begin{equation*}
t\le T_0=\min(2.49,1.32\sqrt{6\alpha/\pi}).
\end{equation*}
As $l(t)=t(t+1)^2/\phi(t)$ increases by differentiation,
\begin{equation*}
b\mathbb E_\mu t(t^2-1)^2\le b_+ l(T_0)d_*=:D_0,\qquad
 \operatorname{Var}Q\le D_0+\frac{4(1+D_0)}{n(n+4)} .
\end{equation*}
Moreover
\begin{equation*}
1-b^{-1}=\mathbb E_\mu (t+2)(t-1)^2/2\le d_*,
 \qquad b_*\le\frac{n}{(n-1)(1-d_*)}\sqrt{\frac n{n+2}}\quad (d_*<1).
\end{equation*}
At each step compute $d_*$ from $b_+,A_2,H_2$ and $\kappa$ at the start of that step. Apply the resulting bounds only after this evaluation.

\piece{An alternative tail bound for the uniform law}
In the two-pass refinement in \fn{Middle.py} one can also use concentration of the radial distribution. Write $U=Wt$ with $t$ distributed by cone probability and $W$ independent with density $nw^{n-1}$ on $[0,1]$. Then $U$ is the length of a uniform point of $K$. For $T>1$,
\begin{equation*}
 \Pr(U>T)\le p_0=b_+d_*T/(\phi(T)(T-1)^2)
\end{equation*}
by monotonicity of $t/(\phi(t)(t-1)^2)$ above one. For $s>T$ the Minkowski combination of $\{U>s\}$ and $\{U\le T\}$ with respective weights $2T/(s+T)$ and $(s-T)/(s+T)$ is contained in $\{U>T\}$, by the reverse triangle inequality and convexity of $K$. Log concavity of volume on these combinations implies
\begin{equation*}
 \Pr(U>s)\le p_0\left(\frac{p_0}{1-p_0}\right)^{(s-T)/(2T)} .
\end{equation*}
Use the bound only for $p_0<.2$. Put $\theta=1-3/n$ and take $D\theta>T$. Then $\nu(t>s)\le\Pr(U>\theta s)/(1-\theta^n)$ above $D$. Control $\E_\nu(t^2-1)^2$ by $b_+d_*D(D+1)^2/\phi(D)$ plus the integral of $4s^3\nu(t>s)$ above $D$. Indeed the first term bounds the expectation truncated at the value at $D$, by the monotonicity of $l(t)$ and the preceding decreasing ratio. The integral of a cubic times the exponential is elementary. Convert back to $\Var Q$ by the radial moment identity. The choices of $T$ and $D$ in tenths and all comparisons are specified by the two finite loops of the program.

\subsection{The unbounded range of dimensions}\label{infiniteinput}
Here $N=sn$ is the actual dimension and $n=248$, $s\ge1$. The same notation with $N$ in place of $n$ is understood. This calculation does not use the finite-dimensional bound on $\CC$. Start with $\delta<3$ from Section~\ref{interior} and $L=e^{-.19-3/248}$. For any traceless unit matrix $B$, $\E R^{-3}Y^\top BY=0$. Subtract the mean of the quadratic form, apply \eqref{letwin}, and use $\Pr(R<t)\le .38(t/L)^N$ by comparison of volumes. Cutting at $.78$ gives
\begin{align*}
 \|S-\Id\|_{\HS}^2&\le8(1.74)^2
 \left[\left(\frac{.78^{-3}-1}{1-.78^2}\right)^2\Var Q+\zeta\right]<3.502,\\
 \zeta&=.38(.78/L)^n n\, .78^{-6}/(n-6).
\end{align*}
Use the weaker bound 5. The preceding variance and eigenvalue updates, bounded at the lower endpoint, give $\Var Q\le .0168/s$, $b_*\le1.010$, $\alpha\le1.34$. Inside a strip replace $L$ by $e^{-r_+-3/248}$.

For $W_0=e^{3(1-R)}$ and $\Omega=e^{1.5(1-Q)}$ we have $\Omega\le W_0\le R^{-3}$ and $\Omega\ge R^{-1}+1-Q$ above $.61$. The omitted integral is less than $10^{-6}$ by the volume bound. Both tilted probability laws thus have covariance at most $b_1\Id$, $b_1=1.00001$. Above $.78$, $|W_0-R^{-3}|\le.45|Q-1|$. Bound the tilted mean of $P[Y^2]$ by Cauchy and its variance by \eqref{letwin}. On $[L,1]$ use $R^{-5}\le L^{-5}e^{3(L-1)}W_0$ and above one use $R^{-5}\le W_0+.002$. Below $L$ pay for $1-(R/L)^5$ by whole-ball integration. With $H_2=8\alpha^2+5$, $v=.0168$ this gives
\begin{align*}
 \E_\mu P[X^2]^2
 &\le L^{-5}e^{3(L-1)}[8b_1+H_2(.2025v+\zeta)]
 +.002H_2+\frac{4n e^{.5}}{(n-1)(n+4)L}\\
 &\le8.31L^{-5}e^{3(L-1)}+.09 .
\end{align*}
The scalar comparisons are checked by the function \fn{scalar} in \fn{Infinity.py} of part B.

\section{A strengthened transport inequality}\label{transportimprove}
In the mean position of Proposition~\ref{support}, take $c=.978796$ and $k=.386182$ in $Q=Q_{w,k,c}$ of Section~\ref{transport}. Retain $t=x-1$, $l(x)=t-\log x$ and the primitives $H,F$ of Lemma~\ref{weight}.
Use $w=0$ for $t\le0$. Interpolate $w(1+t)$ linearly in the following table, continued by $351.428375x/81$ past $t=80$.
\begin{center}
\begin{tabular}{@{}rr@{\qquad}rr@{\qquad}rr@{}}\toprule
$t$&$w$&$t$&$w$&$t$&$w$\\\midrule
0 & 0 & .5 & .808337 & 6 & 6.795919\\
.01 & .071289 & .8 & 1.100578 & 9 & 10.712546\\
.025 & .116099 & 1 & 1.280287 & 13 & 17.100233\\
.05 & .181731 & 1.4 & 1.627533 & 20 & 31.745171\\
.1 & .284495 & 2 & 2.124272 & 30 & 60.663331\\
.2 & .447379 & 3 & 3.504104 & 50 & 147.511101\\
.3 & .578782 & 4 & 4.546197 & 80 & 351.428375\\\bottomrule
\end{tabular}
\end{center}
The weighted matrix inequality of Lemma~\ref{weight} gives $\E\tr Q(\tau)\le0$. Indeed $\E H(\tau)=\E(H(\tau)-k(\tau-\Id))$ and the Schur complement with mean weight $\E(\Id+c(\tau-\Id))=\Id$ bounds the squared mean. The scalar test is
\begin{equation*}
2.895\,l(x)+Q(x)\ \ge\ t^2.
\end{equation*}
For $x\le10^{-7}$ use $l/t^2\ge-1-\log(10^{-7})$. At one use Jensen on $\int_0^1u/(1+ut)\dd u$ to get $l/t^2\ge1/(2+4t/3)$. On the first positive piece of slope $m$, $H/t\ge mt/(2(1+t))$, $F=m^2t^3/3$. Integrate affine pieces exactly and enclose the logarithms as in supplement C. For $t\ge80$ we have $H/t\ge2.5$ by its endpoint and $H'=\lambda=351.428375/81$. Since $w(x)\le\lambda x$, $Q/t^2$ is at least
\begin{equation*}
\frac{160c}{1+80c}(2.5)^2-2k^2-\frac{\lambda^2}3(81/80)^2>1.
\end{equation*}
Thus the mean-position bound is $\E\|\tau-\Id\|_{\HS}^2\le2.895\Delta$ for the entropy difference $\Delta=-\E\log\det\tau$. As in Proposition~\ref{support}, $\Delta\le p$ and
\begin{equation*}
a\le p+\frac n2\log(1+2.895p/(3n)).
\end{equation*}
Consequently in the strengthened comparisons we use
\begin{equation*}
1\le\Psi^{+}_r(p/a),\quad
 \Psi^{+}_r(y)=y+\frac{\log(1+.965 r y)}{2r},\quad
 \Psi^{+}_0(y)=593y/400 .
\end{equation*}
Like $\Psi_r$ in Proposition~\ref{psicriterion}, $\Psi_r^+$ increases in $y$ and decreases in $r$.

\section{Tensor slices and heat dissipation}\label{slices}
For a single dimension put $\ell_j=j(j+n-2)$ and $\lambda_j=\ell_j/n$. Retain $d_j=n(n+2)\cdots(n+2j-2)$ and $T_j=\STF\E_\mu X^{\otimes j}$. The normalization of the series is
\begin{equation*}
z_j=\frac{r_jd_j}{j!n^{j/2}}T_j[\theta^j],\qquad
 e_j=\frac{\|T_j\|^2}{a},\qquad w_j=\frac{\ell_j^2\langle z_j^2\rangle}{a}
 =\frac{\ell_j^2r_j^2d_j}{n^j j!}e_j=e_j/\tau_j .
\end{equation*}
All these energies use the actual deficit $a$.

\subsection{Parity and the tilted law}
Tilt the law of $Y$ by $\Omega=e^{\gamma_0(1-Q)/2}$ and normalize. Write $\gamma=\gamma_0/n$. For $\gamma_0=3$ we saw that $b_1=1.00001$ bounds both $b_*/\E\Omega$ and the covariance operator norm. For $\gamma_0=3.3$ use
\begin{equation*}
\Omega\le e^{.15}(3/3.3)^{3/2}R^{-3},\qquad
 \Omega\ge R^{-1}+1.15(1-Q)\quad(R\ge.61).
\end{equation*}
The first maximum is at $Q=3/3.3$. For the second inequality multiply the derivative of the difference by $R^2$ to get $1+2.3R^3-3.3R^3\Omega$. Its derivative divided by $R^2$ is $6.9-3.3(3-3.3Q)\Omega$, increasing while the last parenthesis is positive and positive thereafter. Check $.61$ and 1. The integral missed below $.61$ is at most $2n(.61/L)^n/((n-1).61)<10^{-6}$. We may take $b_1=1.00707$ in the refined slice estimate. Kernel integrations below always use $\gamma_0=3$.

Let $k$ be the best even Poincar\'e constant of the tilted law. For a centered test $g$ of unit variance solve $-(\Delta-\gamma Y\cdot\nabla)u=g$ with Neumann condition. With $V=\nabla u$, $t=\E_\Omega|V|^2$, integration by parts and the weighted Reilly formula \cite{KMbd,Reilly} give, since the boundary is convex,
\begin{equation*}
 1=\E_\Omega\nabla g\cdot V,\qquad \E_\Omega\|\nabla V\|^2\le1-\gamma t .
\end{equation*}
We work first on smooth symmetric convex domains and pass the resulting inequalities to the limit by approximation in volume for fixed smooth tests. For odd $g$, $V$ is even and $\E_\Omega V=\E_\Omega gY$. Thus $t\le b_1+k(1-\gamma t)$. If also $\E_\Omega\nabla g=0$, subtract the mean of $V$ in the first equality to get the improved constant $H=k/(1+\gamma k)$. More precisely, for an odd field $W$, write $x=\E_\Omega|W|^2$, $q=\E_\Omega|\nabla W|^2$, $z_1=\|\E_\Omega WY^\top\|^2$. For mean-zero gradient, $x^2\le H q(x-\gamma z_1)$, hence $x\le Hq-\gamma z_1$. For an unrestricted odd field use $x\le Hq+z_1/k$, by applying the even inequality to the gradient of the inverse Neumann operator.

To see the last two assertions directly, let $U$ solve the odd Neumann problem with source $W$ componentwise, and set $t_1=\E_\Omega\|\nabla U\|^2$. The centered even gradients have squared norm $t_1-z_1\le k(x-\gamma t_1)$. When the gradient has mean zero, Cauchy gives $x^2\le q(t_1-z_1)$. In general $x^2\le qt_1$, hence $x^2\le Hq x+qz_1/(1+\gamma k)$. If $x\ge Hq>0$, divide the excess by $x$ and use $q/x\le1/H$. The same proof works with any upper bound on the even constant.

For even $g$ set $D=\E_\Omega\nabla V$, $q_0=\E_\Omega|DY|^2$. Test $V-DY$ by the improved odd estimate. Since
\begin{equation*}
2\mathbb E_\Omega V\cdot DY=\mathbb E_\Omega g\,Y^\top D Y ,
\end{equation*}
the right side has square at most $8b_1q_0$ by \eqref{letwin}. Dropping the negative projection term gives
\begin{equation*}
 t\le H(1-\gamma t)+\sqrt{8b_1q_0}-q_0-H\|D\|^2
 \le H(1-\gamma t)+2b_1^2/(b_1+H).
\end{equation*}
The supremum of $t$ over even tests is $k$. Thus upper constants $K_e,K_o$ can be taken by testing
\begin{equation*}
 \gamma K_e^2(1+K_e/(1+\gamma K_e))> b_1^2(1+\gamma K_e),
 \qquad K_o\ge(K_e+b_1)/(1+\gamma K_e).
\end{equation*}
Retaining $-\gamma z_1$ gives the sharper test below, with $H=K_e/(1+\gamma K_e)$:
\begin{equation*}
\gamma K_e^2/(1+\gamma K_e)>(b_1^2-\gamma H)/(b_1+H+\gamma),\quad
 K_o=(K_e+b_1)/(1+\gamma K_e),\quad \gamma K_e^2<1 .
\end{equation*}
To prove the sharper test let $s^2=q_0>0$, $sp=\E_\Omega V\cdot DY$ and $\lambda=s^2/\|D\|^2\le b_1$. Cauchy's inequality gives $p^2\le2b_1$ and
\begin{equation*}
 \|\E_\Omega(V-DY)Y^\top\|^2\ge \lambda(p-s)^2 .
\end{equation*}
Keeping $\lambda$ fixed, we complete the square in $s$. The contribution to $t$ beyond $H(1-\gamma t)$ is at most
\begin{equation*}
 2sp-(1+H/\lambda)s^2-\gamma\lambda(p-s)^2
 \le \frac{p^2(1-\gamma H)}{1+H/\lambda+\gamma\lambda}.
\end{equation*}
If $H\ge\gamma b_1^2$, this fraction is largest at $\lambda=b_1$. Replacing $\gamma b_1$ by $\gamma/b_1$ in the negative square at that endpoint and maximizing again gives $2(b_1^2-\gamma H)/(b_1+H+\gamma)$. If testing a hypothetical $k\ge K_e$, the condition on $H$ holds already at $K_e$. In the indicated finite tests $K_e\ge 1$, $\gamma\le 3.3/90$ and $b_1\le1.00707$ suffice. The case $D=0$ needs no cross term. Taking the supremum over even tests proves the asserted strict exclusion for $k\ge K_e$.
In the projected odd bound one may replace $k$ by $K_e$ by the same variational proof using the larger even constant.

\subsection{A recurrence for the slices}
Let $\Pi$ be a unit symmetric trace-free tensor and write $\Pi_j=\Pi[X^j,\cdot]$ locally. Let $A_j$ bound its expected squared norm and $m_j$ the squared norm of its expectation. Take $A_0=A_1=1$. Apply the appropriate parity inequality to $u(R)(\Pi_j-D)/\sqrt{R\Omega}$, choosing $D$ for zero tilted mean, hence zero for odd $j$. The radial and tangential derivatives are orthogonal. With $\gamma_0=3.3$ and the ordinary parity constant $K$ this gives
\begin{equation*}
\mathbb E_*\left\{\left[u^2-\frac Kn\left(u'+\frac{3.3R-1/R}{2}u\right)^2\right]\|\Pi_j-D\|^2\right\}
 \ \le K j^2\mathbb E_*\frac{u^2}{R^2}
 \left(\|\Pi_{j-1}\|^2-\frac{\|\Pi_j\|^2}{n}\right).
\end{equation*}
For $j=3,\ldots,9$ take $o_j=2,4,7,9,11,13,15$, respectively. In the refined finite comparison use, locally,
\begin{equation*}
c_j=L\exp(o_j/n),\quad A=\max(1,c_j),\quad
 u(R)=1+.6(R-A)_+^2,\qquad B=1.96+8(A-1).
\end{equation*}
On $1/3\le R\le2.52$ the two scalar tests are
\begin{equation*}
\frac{u(R)^2}{R^2}\le c_j^{-2}+(R^{-2}-c_j^{-2})_+,\qquad
 u^2-\frac Kn\left(u'+\frac{3.3R-1/R}{2}u\right)^2\ge 1-KB/n\quad(R\ge1/3).
\end{equation*}
For $118$--$123$ clear the square for $K/n\le.033$ by checking
\begin{equation*}
4R^2(B+(u^2-1)/.033)-[2Ru'+(3.3R^2-1)u]^2\ge0 .
\end{equation*}
For $116,117$ use $.034$, $A\le1.145$ and $B=2+8.5(A-1)$. For $90$--$115$ use the separate cutoff parameters in supplement G. Below $1/3$ use $\|D\|\le n^{j/2}$ and integrate the singularity against the full ball. The loss is bounded by $40n^9/(3^{n-3}L^n)<10^{-6}$. This also justifies removing the cutoff at zero.

The tangential difference is nonnegative, so in the replacement of $u^2/R^2$ by $c_j^{-2}$ discard the negative term only in the excess. Its whole-ball error after angular pairing is bounded by
\begin{equation*}
e_j=\frac{.8\,n(j-1)!\exp(o_j)}{(n-1)(n-3)c_j}.
\end{equation*}
This follows by integrating $R^{-3}-c_j^{-2}R^{-1}$ up to $c_j$ and using the spherical bound $(j-1)!$. With $\beta=1-KB/n$ and $g=Kj^2/c_j^2$, permissible upper bounds satisfy the update
\begin{equation*}
A_j=\min\left(n A_{j-1},\ \frac{\beta m_j+g(A_{j-1}+e_j)+10^{-6}}{\beta+g/n}\right).
\end{equation*}
For odd $j$ take $m_j=0$. For even $j$ take the smaller of $\|T_j\|^2$ and $nA_{j-1}$, using previously established bounds. For the mean of a fourth slice of a tensor of order at least six one can also use
\begin{equation*}
 m_4\le(\|T_4\|^2+8A_3+6q_4^2)/15,\qquad q_4=\max(2,A_2-2n/(n+2)).
\end{equation*}
Indeed symmetrize the fourth moment against a unit two-tensor. The paired index sets have two, one or no common indices with multiplicities $1,8,6$. Bound the latter two contractions by the squared operator norms of the $1|3$ and $2|2$ matrices, using Cauchy and the positive quadratic moment matrix minus the spherical term.

\piece{The projected test}
When $K=H$ for the odd inequality, add on the right the term
\begin{equation*}
\frac{b_*}{K_e\mathbb E\Omega}
 \|\mathbb E_* W\Pi_j X^\top\|^2,\qquad
 W=u(R)R^{3/2}\exp(.825(1-Q)).
\end{equation*}
For $M=\E_*\Pi_jX^\top$, $t_j=\E_*\|\Pi_j\|^2$ this is at most $b_1(\|M\|+\sqrt{D_Wt_j})^2/K_e$. Here $D_W$ bounds $\sup_e\E_*(1-W)^2 X_e^2$. Put $s_c=.38(c/L)^n n/((n-1)c)$, $z_0=(720v^2)^{1/3}\alpha/2$. In the refinement for $116$--$123$ take
\begin{equation*}
D_W=\min\{\sqrt{(1+A_2)(.012v+s_{.78})},\ .043z_0+s_{.78},\ .020z_0+s_{.83}\}.
\end{equation*}
The pointwise inputs above $.78$ are $(1-W)^4\le.012R(1-Q)^2$, and above $.78,.83$ respectively $(1-W)^6\le b_c^3R^9(1-Q)^4$ with $b_c=.043,.020$. Apply Cauchy with $\E_*X_e^4\le1+A_2$ for the first and H\"older with the sixth moment for the others. The whole-ball errors are $s_c$.

For $j=3$ also test $\Pi_3+\lambda MX$ with $\lambda=.31$. Write $\omega=\|M\|^2$, $k_0=K_o/c_3^2$ and $\beta=1-K_oB/n$. The tangential square becomes
\begin{equation*}
\|3\Pi_2+\lambda M\|^2-n^{-1}\|3\Pi_3+\lambda MX\|^2 .
\end{equation*}
The first cross term integrates to zero by balance and the second retains $6\lambda\omega$. Since $\E_*\|MX\|^2=\omega$ and the linear whole-ball correction uses $0!$ in place of $2!$, one obtains
\begin{equation*}
\begin{gathered}
t_3+b_0\omega\le A_0,\quad
 A_0=\frac{9k_0(A_2+e_3)+10^{-5}}{\beta+9k_0/n},\\
b_0=\frac{2\lambda(\beta+3k_0/n)+\lambda^2[\beta-(1-1/n+e_3/2)k_0-10^{-5}]}{\beta+9k_0/n}.
\end{gathered}
\end{equation*}
Intersect with the projected bound and evaluate at the intersection and the two endpoints. The fourth-moment feedback in the finite tables uses Proposition~\ref{fourth} after whitening the auxiliary exponential law. Undoing the whitening costs at most the square of its covariance norm. Only the products of two traceless covariance corrections survive in the three pairings. The five successive updates in \fn{Middle.py} each start with a proved upper bound for $\|T_4\|^2$ and return a new bound via the fourth slice.

Here are the inequalities for those updates. Use the weights $w_j$ of Section~\ref{positionbounds} with the parameter $3.3/(n+2)$ in place of $3/(n+2)$. This is a change of gauge, separate from the change of measure with curvature $3.3/n$. With $m_0=.75^{n-1}/L^n$, convexity of $w_0$ above $.75$ gives $\E_\mu w_0\ge1-4m_0$. We have $w_2\le1.015$ and the squared norm of the traceless part of $\E_\mu w_2XX^\top$ is at most $A_2(m_0+.06v)$. Gamma integration therefore bounds $\|\STF\E_\mu w_4 X^{\otimes4}\|$ by
\begin{equation*}
 B_{\rm rad}=\frac{n(n+1)[1.015^2\sqrt{28.223n}+3A_2(m_0+.06v)]}{(n+2)(n+3)(1-4m_0)}.
\end{equation*}
The scalar test \fn{scalar_extra} gives on the required interval
\begin{equation*}
 (t-1)^2\left[\phi(t)-.1\frac{(t^2+t+1)^2}{1+t^5/4}\right]\ge.43(1-w_4)^2 .
\end{equation*}
Its left side times $n-1$ averages to at most $a-H_f$ by the bound for $\delta$ when $\kappa C_0/(n-1)\le.1$. Alternatively use the Cauchy weight $1+4L^n/t^{n-1}$, at least $1+4L$ below $L$. Let $k_0$ bound $(1-w_4)^2$ divided by $t(t^2-1)^2$ and this weight on $[.75,2.49]$, using the limiting ratio at one. The two tests give
\begin{equation*}
 \|T_4\|\le B_{\rm rad}+\min\left\{
 \sqrt{\frac{(1-h_-)nr_+ A_4}{.43(n-1)}},
 \sqrt{(A_4+96)(m_0+k_0v)}\right\}.
\end{equation*}
The $96$ is four times the spherical factorial bound. For the higher means, symmetrization with $i$ indices exchanged between groups of sizes $j,k-j$ has weight $\binom ji\binom{k-j}i/\binom kj$. For $j=6$ the three middle bounds before squaring are $\sqrt{nA_4}+5\|T_4\|$, $\sqrt{A_2A_4}+8\sqrt{A_3}$ and $A_3+9(A_2+2)+6$. They follow by contracting the raw moment and the crossing pairs as in Section~\ref{contractions}.
\piece{Bounds for a group}
For $N=sn$ in a group with lower endpoint $n$ and upper endpoint $u$, allow $u=\infty$ and $1/u=0$. Use $\gamma_0=3$, radial multiplier one and parity constants at most $\sqrt s K_e,\sqrt s K_o$ by substitution in the weaker parity test with $(3/n)K_e^2<b_1$. Use $c_i=L\exp(o_i/u)$ with offsets $2,4,5,6,8,9,10$. For $R\ge1/3$ and $p\ge1$ bound the radial numerator by $(3p-1/p)^2+9(Q-p^2)_+$. Schur's test on the evaluation kernel $(X\cdot X')^i$ bounds the excess at the base dimension by
\begin{equation*}
 T_i'=\frac{4.5(n\alpha/2)^{i/2}}{(i+1)p^{i-1}}
 \left(\frac{i-1}{i+1}\right)^{(i-1)/2}
 \min\left(i!,\frac{\sqrt{(2i)!v}}{p^2-1}\right).
\end{equation*}
Use only the first entry at one. This follows by maximizing $(Q-p^2)_+/Q^{(i+1)/2}$ and applying the marginal bound and Cauchy. For $p>1$ one can instead take out $|Q-1|$ and maximize the remaining quotient at $q=(b+\sqrt{b^2-4p^2})/2$, $b=1+p^2+2(p^2-1)/(i+1)$. This gives
\begin{equation*}
 \tfrac94(n\alpha/2)^{i/2}\sqrt{c_{n,2i}v}\,
 (q-p^2)/((q-1)q^{(i+1)/2}).
\end{equation*}
For the grouped cubic use this estimate with $6!$ in place of $c_{n,6}$. Set $F_i=T_i'$ in odd degrees using the selected bound, $F_i=2T_i'+9\sqrt v\,m_i$ in even degrees. In the recurrence use $\beta=1-K(3p-1/p)^2/(4n)$ and add $KF_i/n$ to the numerator. The condition $\beta>9K\sqrt v/n$ absorbs the centering error. Both $m_i,A_i$ for $i\ge2$ scale by at most $s^{i-2}$. Indeed subtract $m_i$ from the fraction before scaling. The scaled denominator is at least $\sqrt s+[g-K(3p-1/p)^2/4]/n$ and the excess numerator is bounded by $g(A_{i-1}-m_i/n+e_i)+10^{-6}+KF_i/n$. Here $i/2\le i-2$ for $i\ge4$, and at three use the factor $1/\sqrt s$ from the variance.

\subsection{Heat dissipation}\label{heatflow}
Put $M_k=\|T_k\|$ and take $P=T_k/M_k$ when $M_k>0$, otherwise the energy is zero. Let $f_s=e^{s\Delta}f$, $x=e^{-2ns}$, $h=k-1$. In time $2ns$ the quantities $\E_{f_s}\|P_i\|^2$ have predecessor coefficient $i^2$ and decay $\mu_i=i+2i(i-1)/n$, by the product rule. Dividing the last component by $x^{h+k(k-2)/n}$ gives the initial-value coefficients
\begin{equation*}
C_{hi}(x)=x^{-h-k(k-2)/n}
 \left(\prod_{j=i+1}^h j^2\right)
 \sum_{j=i}^h\frac{x^{\mu_j}}{\prod_{\ell=i,\ \ell\ne j}^h(\mu_\ell-\mu_j)} .
\end{equation*}
These are nonnegative by the iterated integral formula. The simplex integral left after factoring the initial power increases with $-\log x$. Evaluate it at the left endpoint and the remaining power at its larger endpoint. The refined meshes have 1,024 or 2,048 intervals. Discard the first interval in the entropy lower bound.

Denote the resulting denominator before projection by $D(x;t_j)$ with $j=h$, $t_j=\E_\mu\|P_j\|^2$. Write $M=\E_\mu P_jX^\top$. Decomposition of a spherical harmonic times a coordinate gives
\begin{equation*}
\begin{adjustbox}{max width=.975\linewidth}$\displaystyle M_s=\mathbb E_{f_s} P_j X^\top=x^{\ell_k/(2n)}(M+b_k(x)B_k),\quad
 B_k=\frac{jn}{n+2k-4}\mathbb E_\mu P_{j-1},\quad b_k(x)=x^{-1-(2k-4)/n}-1 .$\end{adjustbox}
\end{equation*}
For the heat flow we use
\begin{equation*}
 -\frac{d}{ds}\av{f_s\log f_s}
     =\av{|\nabla f_s|^2/f_s},\qquad f_s\longrightarrow 1\quad(s\to\infty).
\end{equation*}
The identity follows by integration by parts \cite{BGL}. The positive lower bound on $f$ and strong continuity at zero justify integration down to $s=0$.
The tangential projection of a linear field has divergence of degree two, which pairs to zero with $f_s$. Subtracting $M_sX$ in the Euclidean cost and using Cauchy in the Fisher pairing, then integrating entropy dissipation, gives
\begin{equation*}
2H_f\ge (1+(k-2)/n)^2 M_k^2
 \int_0^1\frac{dx}{D(x;t_j)-x\|M+b_k(x)B_k\|^2},
 \qquad t_j=\mathbb E_\mu\|P_j\|^2 .
\end{equation*}
Alternatively subtract the normal projection, replacing the last squared norm by $M_k^2/n$. On a mesh cell a bound $D_i$ calculated with $t_j=T$ and final coefficient upper bound $U_i$ permits $D_i+U_i(t_j-T)$, since the actual $t_j$ is nonnegative. This order of substitution matters. Weighted Cauchy with weights $1/D_i$ and Jensen with weights $x_i/D_i^2$ yield the affine bounds used in the heat estimate. Use the two lines for the cubic, where $B_4=0$. In higher degrees retain the lower-order projection and complete the square with the error $\sqrt{D_Wt_j}$. Each moment is tested against the same entropy separately.

More explicitly, on a mesh of size $\Delta x$ put $Y_i=1/D_i$,
\begin{equation*}
 I=\Delta x\sum Y_i,\quad F=\frac{\sum U_iY_i^2}{\sum Y_i},\quad
 \rho=\frac{\sum x_iY_i^2}{\sum U_iY_i^2},\quad
 \beta=\frac{\int xY(x)^2 b_k(x)\dd x}{\int xY(x)^2\dd x},
\end{equation*}
where $Y$ is the step function of the $Y_i$ on the retained cells and $x_i$ is the left endpoint. Applying Cauchy with $Y$ and Jensen to the projected square gives
\begin{equation*}
 \frac{W_k}{a}\le
 \frac{2\ell_k^2r_k^2d_k}{n^k k!(1+(k-2)/n)^2 I}
 \left[1+F\{t_j-T-\rho\|M+\beta B_k\|^2\}\right].
\end{equation*}
One may instead replace the weight $x$ by $x_i$ throughout the subtracted integral, using its own weighted average of $b_k$. For the cubic maximize $\tau-\rho\omega$ under $\tau+b_0\omega\le A_0$, $\tau\le a_u+c_u\omega$, $\omega\ge0$. This is a maximum of the lower envelope of two lines after subtraction of $\rho\omega$, attained at zero or an admissible crossing. For higher odd orders the bound reduces to maximizing a concave quadratic once the linear projection cost has coefficient smaller than $\rho$.

For grouped estimates restore $N=sn$ with $s$ now a ratio of dimensions. Decreasing the subsequent rates to $\mu_i+j(1+4i/N)$ gives the upper bound
\begin{equation*}
 D(x)\le\sum_{i=0}^{h}\binom hi^2(h-i)!\,A_i^{\rm act}
 x^{i-h+[2i(i-1)-k(k-2)]/N}
 \left(\frac{1-x^{1+4i/N}}{1+4i/N}\right)^{h-i}.
\end{equation*}
On 512 cells bound $D(x)/s^{k-3}$ using $2i(i-1)/u-k(k-2)/n$ in the exponent correction and $u$ in the last factor. For $N\ge248$ the last factor inside parentheses becomes $1-x$. For reciprocals $y_i$ of the upper bounds put $I=\sum y_i/512$, $J_0=\sum x_i y_i^2/512$, omitting the first cell. Cauchy gives
\begin{equation*}
2H_f\big(s^{k-3}I-M_k^2J_0/N\big)\ge
 (1+(k-2)/N)^2 M_k^2 I^2 .
\end{equation*}
Let $\mathcal C_k(N)=\ell_k^2 r_k^2 d_k/(N^2k!)$ in dimension $N$. Pair consecutive factors to see it decreases with $N$. Put $I_*=(1+(k-2)/u)^2 I+2r_-J_0/I$. Solve the preceding inequality using $H_f\le a$ before bounding $a/N$ below. Then
\begin{equation*}
 M_k^2\le2r_+n s^{k-2}/I_*,\qquad
 W_k/a\le2\mathcal C_k(n)/(s n^{k-2}I_*).
\end{equation*}
The first estimate is supplied to the next slice calculation. The second retains the factor $1/s$.

\section{The infinite series and the direct volume comparison}\label{directfinish}
\subsection{Positive kernels for the tail}\label{kerneltail}
Let $B_k$ be $\Delta^2\F^2$ restricted to degrees at least $k$, for $k=10,12$ and, in Section~\ref{jointfinish}, $k=14$. Twice applying $\Delta t^j=j(j-1)t^{j-2}-\ell_j t^j$ to the kernel of Section~\ref{doublefunk} (with $\gamma$ denoting its beta-function ratio) gives, for even $j\ge k$, the coefficient
\begin{equation*}
 \gamma 2^{-j}\binom j{j/2}\{(1-(n-4)j)^2-2(n-4)(j+1)^2\}.
\end{equation*}
The omitted low powers have no effect on these degrees. The retained powers are positive semidefinite and dominate zero on the lower degrees. Put $w_j'=j^2\binom j{j/2}2^{-j}$. The expression in braces satisfies
\begin{equation*}
0\le(1-(n-4)j)^2-2(n-4)(j+1)^2\le(n-4)(n-6)j^2.
\end{equation*}
With the weaker $(n-4)^2$ in place of $(n-4)(n-6)$ the kernel is bounded above by
\begin{equation*}
 (n-4)^2 w_k' t^k(1-3t^2/4)/(1-t^2)^{5/2},
\end{equation*}
by comparison of successive coefficients. Deleting caps and passing to the limit gives no boundary contribution in these dimensions. A bound $T$ on the absolute row integral against $\mu$ gives $\|\sqrt f B_k\sqrt f\|_{\op}\le T$ by Schur's test \cite{Schur}.

For the corrected tenth-order kernel in dimensions at most 126 let $s=t^2$, $N_0=126$ and put
\begin{equation*}
F(s)=s^5\frac{1-1.17s+.30s^2}{(1-s)^{5/2}},\qquad
 F_c(s)=F(s)+N_0^{-5}\sum_{i=0}^4 c_i(N_0 s)^i,
\end{equation*}
\begin{equation*}
10^7 c=(-2611183890,\ 30288395446,\ -25522178147,\ 6125890545,\ -494390536).
\end{equation*}
The coefficient of $s^{5+i}$ in $F$ is
\begin{equation*}
d_i=\frac{(3/2)_i}{i!}\left(1+\frac{13i}{150}-\frac{3i}{10i+5}\right).
\end{equation*}
Subtract $w'_{10+2i}/w'_{10}$ and divide by $\binom{2i}i4^{-i}$. The result is
\begin{equation*}
\frac{i(34i^5+1183i^4+7650i^3+14705i^2-544i-15468)}
 {3150(i+1)(i+2)(i+3)(i+4)} .
\end{equation*}
It vanishes at zero and is positive for $i\ge1$ after substituting $i=1+u$ and expanding in powers of $u$. For the truncation through $s^{20}$ the five multipliers in degrees zero through eight, divided by those of $(N_0s)^i/N_0^5$ in degree $2i$, exceed $178,1,22,1,7$ respectively by exact spherical integration. Higher degrees follow from the nonnegative powers. Restrict this positive semidefinite polynomial kernel from dimension 126 to each smaller sphere. The remaining series is positive semidefinite term by term. Thus $(n-4)(n-6)w'_{10}F_c$ is an operator majorant. For Schur's test use the independent absolute bound
\begin{equation*}
|F_c(s)|\le F(s)\,[1-(1-s)^4]^3+(280+900N_0s)/N_0^5 .
\end{equation*}
After setting $z=\sqrt{1-s}$ and clearing $z^5$, the two polynomial signs are verified on 30 and 41 subintervals. The last term has row integral $(280+900N_0/n)/N_0^5$ by balance.

For $127\le n\le154$ use the prefactor $(n-4)^2w'_{10}$, set $N_0=155$ and take
\begin{equation*}
 F(s)=\frac{s^5(1-3s/4)}{(1-s)^{5/2}},\qquad
 10^3c=(-230045,3015950,-2604016,628559,-50478).
\end{equation*}
With the same definition of $F_c$, the required bound is
\begin{equation*}
 |F_c(s)|\le F(s)[1-(1-s)^5]^3+(300+1100N_0s)/N_0^5 .
\end{equation*}
Write the truncation of $F_c$ through degree 20 as $N_0^{-5}\sum b_j(N_0s)^j$, where $b_j=c_j$ for $j<5$ and
\begin{equation*}
 b_j=\frac{(3/2)_{j-5}}{(j-5)!}\frac{j+1}{6N_0^{j-5}}\quad(j\ge5).
\end{equation*}
By the spherical moment formula of Section~\ref{output}, the normalized multiplier in degree $2i$ is
\begin{equation*}
 \sum_{j=i}^{20} b_j
 \frac{(2j)!}{(2i)!\,2^{j-i}(j-i)!}
 \prod_{l=2i}^{i+j-1}\frac{N_0}{N_0+2l}.
\end{equation*}
The first five values exceed $178,.452,30,1.438,8.25$, respectively. Positivity on lower-dimensional spheres follows by restriction. For the absolute bound test both signs of
\begin{equation*}
 \Big(300+1100N_0s\ \pm\sum_{j=0}^4 c_j(N_0s)^j\Big)z^5
 +\frac{(N_0s)^5(1+3z^2)}4\big[(1-z^{10})^3\pm1\big]
\end{equation*}
on $0\le z\le1$, where $s=1-z^2$. Cancel the factor $z^5$ in the minus case. The partial-sum test of Section~\ref{records} succeeds on 30 and 37 subintervals. Balance gives the row integral $(300+1100N_0/n)/N_0^5$ for the affine term. For $155\le n\le164$ use tenth-order heat dissipation and the twelfth-order tail.

\subsection{Row integrals in cylindrical coordinates}
Write $q=|Y_e|/\sqrt n$, $h^2=R^2-q^2$, $J_0=2.30$. As $b_*\ge1$, the basic integral after removal of the prefactor is bounded by $\E h^{-1}g(q^2/h^2)$, with $g(y)=y^{k/2}(1+y/4)/(1+y)^{k/2-1}$. For the correction with $N_0=126$ use
\begin{equation*}
g(y)=\frac{y^5(100+83y+13y^2)}{100(1+y)^5}[1-(1+y)^{-4}]^3 .
\end{equation*}
For $N_0=155$ multiply the basic $g$ for $k=10$ by $[1-(1+y)^{-5}]^3$. All three functions are increasing and convex, as one checks by clearing denominators after differentiation. For $N_0=126$, the ratio $g(y)/y^8$ decreases and
\begin{equation*}
y(\log g)'\ge .8+4.2/(1+y).
\end{equation*}
The last assertion follows from $(83+26y)(1+y)\ge.8(100+83y+13y^2)$ and monotonicity of the cubic factor. For $R\le J_0$ and $h\ge l$, bound the integrand divided by $\Omega$ by its value at $h=l$. Integrating the logarithmic derivative reduces this to
\begin{equation*}
 2.6\log(1+x/l^2)-8.4\log(1-x/J_0^2)\ge3x,\qquad x=h^2-l^2,
\end{equation*}
whose left derivative is at least $(\sqrt{2.6}+\sqrt{8.4})^2/(1+J_0^2)>3$. For the basic kernel replace $2.6,8.4$ by $3,k-2$. For $N_0=155$ the added factor decreases in $h$, so the same comparison applies. For $h<l$ the excess is at most $l^{-1}g(q^2/l^2)((l/h)^b-1)$ with $b=17$ for either corrected kernel and $b=k+1$ for the basic kernel. Indeed for $N_0=155$ concavity of $1-(1+y)^{-5}$ costs at most three extra powers of $y$. Use the cylindrical density bound $.31\sqrt n(n-1)h^{n-2}/L^n$.

For $116,117$ use $x_i=i/100$ through $i=230$ and round $L$ down to $L'$ on the mesh $1/5000$. In $x_{i-1}\le q\le x_i$ use
\begin{equation*}
d_i=\min(15x_i,28),\qquad l_i=L'e^{-d_i/n},\qquad
 B_i(s)=l_i^{-1}e^{1.5(l_i^2-1)}g(s/l_i^2).
\end{equation*}
The total short-radius error is at most
\begin{equation*}
E_{\rm cyl}=\frac{.31\sqrt n}{100}\sum_{i=1}^{230}\frac{17 e^{-d_i}}{(n-18)l_i^2}\,g(x_i^2/l_i^2).
\end{equation*}
At $s_i=x_i^2$ take the larger adjacent value $v_i$ of $B_i$, with the incident value at an endpoint. Starting at $b_{-1}=0$ form
\begin{equation*}
b_j=\max\{b_{j-1},(v_{j+1}-v_j)/(s_{j+1}-s_j)\},\qquad
 B(s)=v_0+\sum_{j=0}^{229}(b_j-b_{j-1})(s-s_j)_+ .
\end{equation*}
Every chord lies above its convex piece, and the new slope is at least the chord slope. This produces one increasing convex majorant on the full range.

In the $\gamma_0=3$ tilted law the density of $|Y_e|$ divided by $\exp(-t x-1.5x^2/n)$ is log-concave by Pr\'ekopa's marginal theorem \cite{Prekopa}. Choose $t>0$ so the normalized comparison law has second moment at least $b_1$. For two crossings the difference has signs $-,+,-$. Subtract the secant in squared distance, of nonnegative slope. A single crossing is settled by the second moment inequality. Thus the comparison law bounds all increasing convex tests of the square. Apply it to $e^{1.5q^2}B(q^2)$ after extending the integral beyond the cutoff. With $B_*$ a lower bound for the normalizing integral, $\lambda=t\sqrt n$ and $\E\Omega\le1+2v$, the resulting bound is
\begin{equation*}
\frac{1+2v}{tB_*}
 \left[v_0+\sum_{j=0}^{229}(b_j-b_{j-1})
 e^{-\lambda x_j}\left(\frac{2x_j}\lambda+\frac2{\lambda^2}\right)\right].
\end{equation*}
This uses exact integration of $(q^2-x_j^2)_+$ against the exponential law. For constant $l$ use the same comparison with $l^{-1}e^{1.5(l^2-1)}g(q^2/l^2)$. After rescaling to density $e^{-x}$ the relevant integral has integrand $g(x^2/M)$ with $M=t^2nl^2$. This is convex in $M>0$ by convexity and monotonicity of $g$, so the chord at consecutive positive integers gives an upper bound. On $[0,64]$ the individual tables use secants on intervals of length $1/12$. Since these secants increase and the density decreases, each integral is at most the interval mass times the average of the two endpoint values. The finite grouped tables use right endpoints with mesh $1/32$. In either case use $g(y)\le y^2$ for the remaining tail.

For $R>J_0$ and $h\ge l_0=Le^{-46/n}$ the basic tail costs at most $k!(\alpha/(2n))^{k/2}J_0^{4-k}/l_0^5$. For $h<l_0$ integrate $4n^2h^{-5}$ using $\Pr(h<t)\le2nt^{n-1}/L^n$ and $R^2\le2n$ from the cone bound. In the unbounded group $N=sn$ use $k=12$, $l=Le^{-d/n}$, $d\in\{15,17,19,21\}$. The main integral uses $g(y)\le y^6$, giving $12!/(t^2Nl^2)^6$ before the prefactor. The other terms scale at most as $s^{-6}$ by $s^9e^{-15(s-1)}\le1$. Even after the factor $N^2$ this is $O(s^{-4})$, with constant the computed base bound.

\piece{From Schur's test to entropy}
Let $\psi(x)=\int_0^1(1-v)/(1+vx)\dd v$. Then $\av{(f-1)^2\psi(f-1)}=H_f$ and $1/\psi$ is concave by differentiation and Cauchy. Set $u=\psi(e^i-1)$, $d=-\psi'(e^i-1)$, $\omega_k=(\ell_kr_k)^2$. The tangent inequality and weighted Cauchy applied to $\av{(f-1)B_k^{1/2}g}$ for unit $g$ imply
\begin{equation*}
 \sum_{j\ge k} w_j\le [dT+(u-e^i d)\omega_k]/u^2 .
\end{equation*}
The two coefficients are nonnegative. A second bound is $T/a$. Use the minimum of the tenth-order kernel estimate and the sum of the tenth-order heat estimate and twelfth-order kernel estimate where both are available. For $N\ge248$ use the latter bound. Since $\omega_k$ decreases at least as $1/s$, all normalized energies in that group admit bounds scaling as $1/s$.

\subsection{The support excess and the final scalar test}\label{supportexcess}
Use sums of upper bounds for $w_j,w_j/\lambda_j,w_j/\lambda_j^2$ denoted by $W,G,V$ respectively, with the tail charged at its first degree. For the normalized Hessian square use the sum $D$ with each weight $1-(n-2)/\ell_j$, bounding the tail weight by 1. These are upper bounds for the complete positive coefficients. The peak comparison gives $z^2\ge\pi/(6b_+^2\alpha)>1/4$. The cone width comparison and $b^2 S_{ee}\ge b^{3n/(n-1)}A^{3/(n-1)}$ give $H^2\le Z=\pi(1+2/n)e^{3r_+ n/(n-1)}$.

Set $d=H-z$, $w=\min(1,z^{p_0})$, $F=wd$, with $p_0\ge3$. Test $H\theta+\nabla H$ in the supporting half-space at $z\theta$ to get $zd\le\nabla z\cdot\nabla H$. Hence
\begin{equation*}
\langle F\rangle\le\langle|\nabla z|^2\rangle-\langle F(\Delta z+z-1)\rangle,\qquad
 F^2\le|\nabla z|^2[Z-(1+F)^2].
\end{equation*}
For the first assertion integrate by parts and discard $-w'd|\nabla z|^2$. For the second use $|\nabla H|^2\le Z-H^2$. When $z<1$ expand $Z-(1+z^{p_0}d)^2-z^{2p_0-2}(Z-(z+d)^2)$. Its quadratic coefficient is nonnegative. The constant is at least $(1-z^{2p_0-2})(Z-p_0/(p_0-1))$ and the linear loss at most $(1-z^{2p_0-2})z(\sqrt Z-z)$. Here $Z\ge3$.

For $t=n\av F/a$, $s=n\av{F^2}/a$, Cauchy after centering and Jensen with weight $F^2$ give
\begin{equation*}
 b(t)=r_-t^2+\frac{(t-G)_+^2}{nW}\le s,\qquad
 s+G(1+s/t)^2\le GZ .
\end{equation*}
Use $\av{F^3}\av F\ge\av{F^2}^2$ and first enlarge $Z$ if necessary. The case $t=0$ is immediate. For $t\ge G$ substitute $b(t)$ and bisect the increasing left side. Retain $G$ otherwise. Denote the upper bound by $F_0$. For finite groups use the upper dimension in the denominator, and for the unbounded group $NW_{\rm act}\le nW$.

Put $\eta=(1+\epsilon)^{-1}$, $\Gamma=-\log(1-\eta)-\eta$. With $(p_0-2)\Gamma\ge\eta^2$ and $B=1-(p_0/2)\sqrt{r_+V/n}>0$, Lemma~\ref{parallel} gives
\begin{equation*}
 \frac pa\le\frac{(G+p_0V)/n+\Gamma D+(1-\eta)F_0}{B}
 +V\left[\left(\frac{p_0}{Bn}\right)^2+\frac4n\right].
\end{equation*}
In the refined estimate set $\xi=1-\eta$, $c_0=.8\xi^2/[2(1+\xi(\sqrt Z-.5))]$. Use $\log(1+x)\le x-x^2/[2(1+x_+)]$ and $(z-1+\xi d)^2\ge.8\xi^2d^2-4(z-1)^2$ below one. Above one separate $\log z$ first. Since $wd^2\ge F^2$, replace $\xi F_0$ by $\xi F_0-c_0 b(F_0)+2V/n$ after checking $\xi>c_0b'(F_0)$.

\piece{The mixed determinant estimate}
We need the sign of the sixth-order term in a product of Hessians. Write $D_S=\nabla^2_Sz$, extended by zero on the normal line, and set
\begin{equation*}
 L_j=\frac{r_jd_j}{n^{j/2}(j-2)!},\quad
 H_4=L_4T_4[\theta,\theta,\cdot,\cdot],\quad X_4=\|T_4\|^2 .
\end{equation*}
If $X_4=0$ all mixed traces below vanish. Otherwise view $T_4$ as a matrix on symmetric two-tensors for the first trace, and put
\begin{equation*}
 u=\tr(T_4^3)/X_4,\quad v_6=\av{T_6,T_4{:}_1T_4}_{\HS}/X_4,\quad
 \omega=\frac{\tr[(T_{4,1|3}T_{4,1|3}^{\top})^2]}{X_4}.
\end{equation*}
The subscript on the contraction indicates one paired index. The matrix $T_{4,1|3}$ separates one index from the other three. For $P=T_4/\sqrt{X_4}$ put $\tau=\E_\mu\|P[X^3,\cdot]\|^2$. Expanding the sixth moment gives
\begin{equation*}
 v_6=\tau-\frac{9n}{n+8}u-\frac{6n^2}{(n+2)(n+4)} .
\end{equation*}
There are nine single cross pairings and six complete pairings. The term of harmonic degree two vanishes by balance. Write $q_4=A_2-2n/(n+2)$, with $q_4\ge2$ in the tables. On trace-free symmetric matrices the fourth moment form is $T_4+2n\Id/(n+2)$, whence $-2\le u\le q_4$.

Define $\phi(s)=1-10/s+36/(s(s+2))$ and
\begin{equation*}
 m_2=\frac{3/4}{1-6/(n+4)+16/((n+4)(n+6))},\quad
 m_3=\frac{4L_4m_2}{n+4},\quad m_4=\frac{m_2L_4^2}{2(n+4)(n+6)} .
\end{equation*}
For $[A]=\av{\tr A}/W_4$ one obtains
\begin{align*}
 [D_SH_4]&=3/4,\qquad [H_4^2]=m_2,\qquad [H_4^3]=m_3u,\\
 {}[D_SH_4^2]&=m_3\phi(n+6)u+
       \frac{12L_6m_2}{(n+4)(n+6)}\phi(n+8)v_6,\\
 {}[H_4^4]&\le m_4(8\omega+52q_4^2).
\end{align*}
To see the mixed identity, expand the tangential projections in the degree-$i$ Hessian as in Section~\ref{jacjoint}. With $V_i=T_i[\theta^{i-1},\cdot]$ and $p_i=T_i[\theta^i]$, the four terms after division by $L_i$ are
\begin{equation*}
 T_i[\theta^{i-2},\cdot,\cdot],\quad
 -(\theta V_i^\top+V_i\theta^\top),\quad
 \frac{i}{i-1}p_i\theta\theta^\top,\quad-\frac{p_i}{i-1}\Id .
\end{equation*}
For three groups of $a_1,a_2,a_3$ free indices of total size $2m$, the number of pairings without internal traces is $\prod_j\big(a_j!/(m-a_j)!\big)$, interpreted as zero if some $a_j>m$. Pairing the four terms with $H_4^2$ gives the following coefficients after removing $L_iL_4^2X_4$ and the corresponding $u$ or $v_6$.
\begin{equation*}
\begin{array}{c|rrrr}
 i&1&2&3&4\\\hline
4&8/d_3&-72/d_4&288/d_5&-8/d_4\\
6&24/d_4&-240/d_5&864/d_6&0
\end{array}
\end{equation*}
All higher orders vanish. For the fourth power, the fixed trace cycle together with the four additional pairs gives edge multiplicities $(3,1,0),(2,2,0),(2,1,1)$ at a vertex up to ordering, occurring $8,16,36$ times. The first contraction is $X_4\omega$. For the second, $\tr(T_4^4)\le q_4^2X_4$ in the two-index flattening. The third is an inner product of $T_4^2$ with a permutation of its indices and satisfies the same upper bound by Cauchy--Schwarz.

Put $U(x)=-\log(1-x)-x$. For paired eigenvalues $d,h$ of $D_S,H_4$ the 53 rows of the direct comparison assert
\begin{equation*}
 U(\eta\min(d,1))\le Yd^2+Bdh+Xh^2+Jdh^2+Ph^3+Ch^4 .
\end{equation*}
These letters denote local scalar coefficients. On a given interval let $r$ bound the left side divided by $d^2$, using the continuous value at zero. This ratio increases up to one and decreases thereafter. Subtract $C(h^2+Ph/(2C)+td)^2$ from the polynomial. It suffices to find $t$ for which
\begin{equation*}
 A=X-P^2/(4C)+(J-2Ct)d>0,\qquad
 4A(Y-r-Ct^2)>(B-Pt)^2.
\end{equation*}
The interval test uses endpoints on bounded intervals and the slope on each unbounded ray. Weight the scalar inequality by squared overlaps of the eigenvectors and sum. The mixed contribution has a negative coefficient of $v_6$ since $J>0$ and $L_6<0$. Substitute the formula for $v_6$ and use the lower bound for the linear combination of $\tau$ and $\omega$ from Section~\ref{heatflow}. Dividing the fourth energy by its upper bound gives $x\in[0,1]$. Maximize the resulting $x(m_0-m_1x)$, $m_1>0$, at the endpoints and the stationary point when admissible.

\begin{test}[The direct comparison]\label{hiresult}
In every dimension $n\ge116$ the upper bound for $p/a$ contradicts the necessary scalar inequality.
\end{test}
\begin{proof}
Use $\Psi^+$ for $116$--$123$ and Proposition~\ref{psicriterion} for the remaining ranges. Evaluate at the lower endpoint of $r$ and the rounded upper endpoint of $p/a$, with the continuous extension at zero. Supplements F, C and B give the following upper bounds, respectively.
\begin{center}
\begin{tabular}{@{}lrr@{\qquad}lrr@{}}\toprule
$n$&Cells&Upper bound&$n$&Cells&Upper bound\\\midrule
116&643&.999987128509&124&379&.999968268809\\
117&122&.999981222928&125&170&.999922100517\\
118&464&.999986234756&126&89&.999062193237\\
119&119&.999956565740&127&205&.999954085988\\
120&71&.999407948481&128&96&.999964885862\\
121&50&.998957873628&129--164&1,429&.999685456378\\
122&42&.999491999140&165--247&288&.9877036666\\
123&39&.995466837310&$\ge248$&38&.9069789298\\\bottomrule
\end{tabular}
\end{center}
Check the rational endpoints in both coordinates $r,h_*$ by subdivision, with upper entropy endpoint from Proposition~\ref{ent}. The last line uses $223y/150$ on all 38 intervals of $[0,.19]$ with the estimates valid for every $s\ge1$ in Section~\ref{infiniteinput} and the grouped comparisons above. In particular it covers the unbounded range without a limiting inference from a list of dimensions.
\end{proof}

\section{A joint comparison in dimensions 90 through 115}\label{jointfinish}
We now work on a fixed interval $Q\le a\le P$ in the actual dimension $n$. In this section $Q$ denotes an endpoint, so the squared radius of the uniform law will be written $R^2$. The proof proceeds in three stages. First we use the same angular moments in the heat, determinant and radial estimates. Then we retain the loss in the comparison between support and radius in the transport. Finally we use a one-sided bound on $z-1$ to restrict the measure of long rays.

\subsection{Transport with a common truncation}\label{jointtransport}
Let $G$ be standard Gaussian and let $Y$ here have density proportional to $\exp(-\|y\|_K^2/2)$. Let $P_0$ be positive definite so that the transport $T$ from $G$ to $P_0Y$ has mean derivative $\Id$. Write $\tau=DT$, $\Delta=-\log\det P_0-\log A$. Since $T(G)-G$ has no Hermite terms below degree three,
\begin{equation*}
a=\Delta+\tfrac12\log\det\operatorname{Cov}(T),\qquad
 \operatorname{tr}\operatorname{Cov}(T)\le n+\tfrac13\mathbb E\|\tau-\mathrm{Id}\|_{\rm HS}^2 .
\end{equation*}
For $V=\E\|\tau-\Id\|_{\HS}^2$, Lemma~\ref{weight} with weight $x$ gives $2V\le(n+V)/3$, as in \cite[Section 4.1]{KM}. Together with $V\le2.895\Delta$ from Section~\ref{transportimprove} and the arithmetic-geometric mean inequality this yields
\begin{equation*}
a\le\Delta+\tfrac n2\log\min\{1+.965\Delta/n,\,16/15\}.
\end{equation*}
In particular, for any upper bound $u\ge\Delta/a$ we must have
\begin{equation}\label{jointscore}
1\le\Phi_Q(u),\qquad \Phi_Q(u)=u+\frac n{2Q}\log\min\{1+.965Qu/n,16/15\},\qquad \Phi_0(u)=593u/400 .
\end{equation}
Both candidates increase in $u$ and the logarithmic term divided by $Q$ decreases in $Q$.

Set $c_0=\av{h_K^2}^{1/2}$ and $g=h_K/c_0$. Write $G=R_1\theta$, $Y=R_2t(\omega)\omega$ in the joint coupling. Each radial variable is $\chi_n$ and independent of its own direction, with directions distributed as $\sigma,\nu$ respectively. For $0<r<1$,
\begin{equation*}
\min(g,t/c_0)^2\le\max(g^2,r^2)\min(1,t^2/(rc_0)^2).
\end{equation*}
Using $G\cdot Y\le R_1R_2\min(h_K,t)$ and Cauchy with the two separate marginals gives
\begin{equation*}
\operatorname{tr}P_0^{-1}\le n c_0\sqrt{(1+C_r)(1-J_r)},\quad
 C_r=\langle(r^2-g^2)_+\rangle,\quad J_r=\mathbb E_\nu(1-t^2/(rc_0)^2)_+ .
\end{equation*}
The trace dominates $n(\det P_0)^{-1/n}$, whence
\begin{equation*}
\Delta\le p-\tfrac n2(J_r-C_r).
\end{equation*}
The untruncated comparison gives $\Delta\le p$. In the smooth approximation one keeps the original gauge, $h_K,t,c_0$ in the last Cauchy estimate. The second radial integral converges to $n(1-J_r)$ by Gaussian domination. The entropy and covariance determinant combination converges to $a$. It suffices to take $\limsup\Delta$ in the increasing comparison, without assuming convergence of the position matrices.

The bounds of Section~\ref{positionbounds} give $\delta<.55$ and $z>.565$ in the present range. Since $g^2=z^{-2}/\av{z^{-2}}$, use $\av{z^{-2}}\le1+8\av{(z-1)^2}$ and $(2x-h)_+\le x^2/h$ to get
\begin{equation*}
C_r\le(8+1/(1-r^2))\langle(z-1)^2\rangle .
\end{equation*}
For $Q\ge6$ take $d$ satisfying $d+n\log(1+.965Qd/n)/(2Q)<1$. Its strict test is repeated after five improvements from $400/593$. Since $p\ge\Delta$, we have
\begin{equation*}
c_0=e^{(p-a-\delta)/n}\ge c_*=\exp\{\max((d-1)P/n,-\tfrac12\log(16/15))-.55/n\}.
\end{equation*}
On a cell $[l,h]$ with $l<rc_*$ the endpoint chord of $t(1-(t/(rc_*))^2)$ bounds $t(1-(t/(rc_0))^2)_+$ from below by concavity, including a cell crossing the cutoff. Elsewhere use zero. Remove $b\ge1$ from the nonnegative integrand before this substitution. Denote the integrated lower bound divided by $a$ by $J_*$. With $V_0\ge n^2\av{(z-1)^2}/a$, introduce the common gain
\begin{equation*}
0\le s_*=\max\left\{0,\ \max_r\frac n2\left[J_*-\frac{V_0}{n^2}\left(8+\frac1{1-r^2}\right)\right]\right\}
 \le (p-\Delta)/a.
\end{equation*}
We may initially optimize the truncated variable $\min(2,p/a)$. Only after proving its upper bound less than $1.6$ do we use $s_*$, so that $p/a$ is then untruncated and $0\le s_*<2$. A bound on $p/a-s_*$ supplies $u$ in \eqref{jointscore}. The subsequent cap estimate still needs a bound on $p/a$ itself.

\subsection{Bounds on the coordinates}
Use $w_j$ of Section~\ref{slices} for $4,6,8,10,12$, and let $w_{14}$ be the sum from degree fourteen on. Set $W=\sum w_j$, $G_0=\sum w_j/\lambda_j$, $V_0=\sum w_j/\lambda_j^2$. These bound the Laplacian square, gradient square times $n$, and variance times $n^2$, all divided by $a$. In the last term use the degree-fourteen denominators.

The entry calculation uses $L=\max(L_{\rm lo},\exp(-(P+\delta_+)/n))$ with $L_{\rm lo}$ from the dimension table. In the uniform law of Section~\ref{positionbounds} the verified bounds in all 26 dimensions are
\begin{equation*}
 L>.838,\quad t<2.281,\quad R<2.32,\quad b\le b_*<1.0231,\quad
 \|S\|_{\op}<1.581,\quad \E_\mu t(t^2-1)^2<.0438.
\end{equation*}
Use the actual row for each dimension. For $A_2$ the largest allowed $\ell$ is $1.04$, and also $A_2\le2n/(n+2)+\|T_4\|$ by trace removal. Use $\gamma_0=3.3$ and the sharper parity estimate in Section~\ref{slices}. With $l=Le^{u/n}$, $0\le u\le11$, $A'=\max(1,l)$, $U(R)=1+.6(R-A')_+^2$, $B_0=2.35+13(A'-1)$, the tests in \fn{Weights.py} apply on $1\le A'\le1.135$, $K/n<.039$:
\begin{equation*}
\begin{adjustbox}{max width=.975\linewidth}$\displaystyle U^2/R^2\le l^{-2}+(R^{-2}-l^{-2})_+,\qquad
 U^2-\frac Kn\left(U'+\tfrac{3.3R-1/R}{2}U\right)^2\ge1-K B_0/n\quad(1/3\le R\le2.32).$\end{adjustbox}
\end{equation*}
Use the slice recurrence with $\beta=1-KB_0/n$, $g=Kj^2/l^2$, and mean bound $Pe_j^+$ in even degrees at least four. The mean vanishes at two and in odd degrees. The error at zero is covered by $40n^{12}/(3^{n-3}L^n)<10^{-6}$. For an odd combination use a common $l$ and polarize. Whole-ball cross terms vanish by orthogonality. The diagonal factorial correction is
\begin{equation*}
 \frac{n+j-2}{n+2j-2}\prod_{s=0}^{j-2}(1+2s/n)^{-1}.
\end{equation*}
Each combination has at most five terms. For the projected cubic and quintic estimates use Young's inequality on the two summands in the bound with $D_W$.

Start with $A_j\le n^{j-1}$ for $j\ge1$. With $h=k-1$ and 256 cells, omitting the first, Section~\ref{heatflow} gives
\begin{equation*}
 e_k\le \frac{2}{(1+(k-2)/n)^2\sum_{\rm cells}(\sum_i C_{hi}A_i)^{-1}/256}.
\end{equation*}
Here each $C_{hi}$ is an upper bound on that cell. Alternate the slice and heat bounds for six passes in increasing degree. The first pass uses only the auxiliary bound at two. In each pass bound the even moment from the preceding odd slice before using it to estimate the even mean. Only subsequent passes use the fourth moment to improve $A_2$.

\subsection{Contractions and projection matrices}\label{contractions}
Divide each complete contraction by $a$ once. Its multigraph has tensor degrees at its vertices and a contracted index for each edge. There are no loops by trace freedom. Three degrees determine all three multiplicities. For four tensors of orders four and six, order edges as $12,13,14,23,24,34$ and identify permutations preserving degrees. The 27 resulting classes are enumerated in \fn{Graphs.py}. Cauchy over the edge indices bounds a coordinate for $k$ tensors by $P^{k/2-1}\prod_i\sqrt{e_i^+}$, including repeated factors.

Project the partial contractions of two tensors onto mutually orthogonal summands and form their Gram matrices. In the symmetric trace-free summand include $T_m$ itself. Pairing $T_m$ with a partial contraction gives the corresponding triple coordinate. On $m$ free slots the trace-free rotation Casimir has eigenvalues $m(n+m-2)-2k(m+1-k)$ at exchange index $k$. Indeed, on a fixed-size subset of slots the transpositions act through the Johnson graph, with Laplacian eigenvalues $k(m+1-k)$ \cite[Section 12.4.2]{BH}. The trace insertions vanish on that summand.

Explicitly, let $A,B$ be the slot sets of the first factors of the two partial contractions, of sizes $a_1\ge c_1$, and put $h=|B\setminus A|$. The positive rotation Casimir is
\begin{equation*}
 \Kc_m=m(n+m-2)\Id-2\sum_{i<j}(\Id-(ij))
                 -2\sum_{i<j}\tr_{ij}^*\tr_{ij}.
\end{equation*}
Expand the negative sum of squares of the elementary plane rotations to get this identity. Write $g_m^t(h)$ for the pairing with $\Kc_m^t$ inserted. Permutations commute with rotations and a trace intertwines the actions on $m$ and $m-2$ slots. Hence
\begin{equation*}
 g_m^{t+1}=[m(n+m-2)\Id-2L]g_m^t-2Tg_{m-2}^t .
\end{equation*}
Here $L$ is the sum of exchange differences, with counts $(c_1-h)(m-a_1-h)$ and $h(a_1-c_1+h)$ for increasing and decreasing $h$. The trace term $T$ counts pairs crossing both splits, giving $h$ or $h-1$ in the reduced contraction. On $h^k$ the leading coefficient of $L$ is $k(m+1-k)$. Collect the resulting eigenvalues at each admissible order. On the invariant span generated by the contractions the projection at a distinct eigenvalue $e$ is obtained by the polynomial $\prod_{e'\ne e}(\Kc_m-e'\Id)/(e-e')$. Pairing this orthogonal projection gives the asserted positive matrices.

For $s=m/2$ identify the shorter group of a split $(s-1,s+1)$ with $s-1$ of the first $s$ slots and average over all choices when pairing against an equal split. In the self-pairing the choices coincide with probability $1/s$ and otherwise differ by one exchange. The exchange Laplacian eigenvalue $k(m+1-k)$ gives the factor
\begin{equation*}
\frac1s+\frac{s-1}{s}\left(1-\frac{k(m+1-k)}{(s-1)(s+1)}\right)
 =\frac{\binom{s-1}k}{\binom{s+1}k}.
\end{equation*}
For $s=1,k=0$ take one directly. A mixed split tested alone is unaveraged. The full-slot interpolation in \fn{Casimir.py} compares 98 projection rows in 22 blocks per dimension and \fn{ProjectionCheck.py} checks the symmetric projections separately.

Let $q=\max(2,A_2-2n/(n+2))$. On traceless matrices the $2|2$ operator of $T_4$ has spectrum in $[-2,q]$, hence $T_4^2\preceq(q-2)T_4+2q\Id$. Test with two-index slices of $T_4,T_6$. The other flattening bounds are
\begin{equation*}
\begin{array}{c|ccc}
 &1\mid(j-1)&2\mid(j-2)&3\mid(j-3)\\ \hline
 T_4&\sqrt{A_3}&q&\sqrt{A_3}\\
 T_6&\sqrt{A_5}+5\sqrt{Pe_4^++4A_3}&\sqrt{A_2A_4}+8\sqrt{A_3}&\max(A_3+18,6+9q)
 \end{array}
\end{equation*}
Indeed one may restrict both factors to symmetric traceless tensors. Use Cauchy on the raw moment. The single pair correction for the sixth moment has coefficient $n/(n+8)$ and $5,8,9$ possible crossing pairs respectively. The three-pair correction leaves at most six times the identity for $3|3$. Use positivity of the raw moment there for the lower endpoint and the lower bound on $T_4$ for the upper one. In products of partial contractions use the operator norm of one factor and the Hilbert--Schmidt norm of the other. We also take the Gram matrices of $A_j'A_j'{}^\top$ for the one-index matrices $A_j'$ of $T_j$, $j=4,6$, and of the two scalars $\|T_j\|^2$. When $Q>0$ adjoining 1 in the latter matrix puts $1/a$ at the top and $e_4,e_6$ in its cross entries.

\subsection{A common Fisher integral}
For $f_s=e^{s\Delta_S}f$, $x=e^{-2ns}$ and $\rho_j=\lambda_j/2$ put
\begin{equation*}
D_{ijk}(x)=a^{-1}\mathbb E_{f_s}\langle T_i[X^{i-k}],T_j[X^{j-k}]\rangle
 =\sum_m O_{ijkm}x^{\rho_m}.
\end{equation*}
For $u=i-k$, $v=j-k$ the top coefficient is a triple contraction. The constant is an inner product and the quadratic term vanishes. In degree $u+v-2l$ multiply the reduced contraction by
\begin{equation*}
\binom ul\binom vl l!\prod_{h=0}^{l-1}(1+2(u+v-2l+h)/n)^{-1}.
\end{equation*}
Applying the spherical Laplacian to the product gives the recurrence $uvO_{i,j,k+1,m}/(\rho_{u+v}-\rho_m)$ for the lower coefficients. Define an unknown top coefficient by subtraction at one and reuse the same sorted contraction across equations. The bound on $|D_{ijk}(1)|$ is $\sqrt{A_u A_v e_i^+e_j^+}$. Each matrix at fixed $k$ is Gram. Orthogonal subtraction of the constant or linear projection also gives a Gram matrix. In the cubic linear projection only $T_4$ remains. For the quintic projection contract with $T_6$ and $5nT_4/(n+8)$, retaining their mixed product.

On $[(j/5)^2,((j+1)/5)^2]$, $0\le j<5$, take the Gram matrix of $\nabla\log f_s/\sqrt n$ and $x^{b_i+r}T_i[X^{i-1}]$, $r=0,1$, integrated in $dx/(ax)$. Use $b_i=i/2,0,1-i/2$ on the first, second and last three cells respectively. Integration by parts gives cross entries
$(1+(i-2)/n)e_i\int x^{\rho_i+b_i+r}\dd x/x$.
Subtract the normal projection by using $D_{ij1}-D_{ij0}/n$ with the corresponding powers. The same Fisher entry $F_j$ occurs in every matrix on a given cell and $\sum F_j=2H_f/a\le2$.

For orders four and six, linear fields are orthogonal to the score by balance. Denote the projections onto normal and linear fields by $P_N,P_L$ and their common line $\R X$ by $P_I$. Outside that line the cosine of the angle between the spaces is at most
\begin{equation*}
c_h=\left(\frac{2n/(n+2)+(A_2-2n/(n+2))h^{\rho_4}}n\right)^{1/2},
\end{equation*}
where $h$ is the right endpoint. Indeed for trace-free $B$ the mean square of $\theta^\top BX$ uses only degrees zero, two and four. The second vanishes and the fourth decays by $x^{\rho_4}$. The sum of the remaining projections is bounded by $1+c_h$ by applying the addition map and its adjoint. Thus one can subtract
\begin{equation*}
P_I+(P_N+P_L-2P_I)/(1+c_h)
\end{equation*}
from the field pairing. The common term $a e_i e_j x^{\rho_i+\rho_j}/n$ is already among the fourth-power coordinates. For $Q>0$ the upper left entry of the mean Gram matrix of zero slices can be enlarged from $1/a$ to $1/Q$.

\subsection{Radial cells and their normalization}\label{normalize}
This step is used only when $Q>0$. Put $\zeta=1/a\in[1/P,1/Q]$ and on a radial cell $E$ with endpoints $l,h$ use
\begin{equation}\label{massnorm}
 m_E=\frac{\mu(E)}{a},\qquad y_E=\frac1a\int_E\frac{h-t}{h-l}\dd\mu .
\end{equation}
All the cells are contained in $[.75,2.29]$. The upper endpoint exceeds $2.281$, the verified upper bound on $t$. Assign each boundary to one cell. Then $0\le y_E\le m_E\le\min(1,h^{n-1}/L^n)/Q$. Below $.75$ the density and mass are at most $\epsilon=.75^{n-1}/L^n$. Consequently
\begin{equation*}
 (1-\epsilon)\zeta\le\sum m_E\le\zeta,\qquad
 \sum m_E(L/h)^{n-1}\le\zeta/L.
\end{equation*}
The integral of $t^3-t$ on the retained cells divided by $a$ lies between zero and $\epsilon\zeta$. For a scalar function $F$ use $y_E F(l)+(m_E-y_E)F(h)$ and the chord errors $m_E(h-l)^2\sup(\pm F'')_+/8$ with the appropriate sign. Apply this to $t^3-t$, $t(t^2-1)^2$, $(t^3-1)^2$ and
\begin{equation*}
D(t)=(n-1)[(t^3-t)/2-\log t]+(t+2)(t-1)^2/2 .
\end{equation*}
Then $D\ge0$, $\E_\mu D+H_f\le a+\delta$ since $\log b\ge1-1/b$, and
\begin{equation*}
\delta\le\min\{.55,\ \kappa A_2(1.024)^2\mathbb E_\mu(t^3-1)^2\},\quad
 \kappa=(d-1-\log d)/(2(1-d)^2),\quad d=L^{3n/(n-1)} .
\end{equation*}
The last estimate uses Cauchy in the direction of $S-\Id$ and the minimum eigenvalue bound from Section~\ref{positionbounds}. Add $\epsilon$ to the unscaled moment budget for the omitted part. Use $\sum F_j/2=H_f/a$ in both entropy inequalities.

Define $U_j=t^{j+1}(1+5(t-1)/(n+4))^{-n-j}$ and $U_j^*$ by replacing $5,n+4$ by $3,n+2$. Put
\begin{equation*}
v=(1,1-U_4,U_6-1,U_8-1,U_{10}-1,U_4^*-1),\qquad q_i=T_i[\theta^i].
\end{equation*}
For $\eta\ge0$ let $q_\eta=(1+\eta L^n/t^{n-1})^{-1}$. Form the Gram matrix of $\sqrt{q_\eta}v,q_i/\sqrt{q_\eta}$ under $\mu$ and divide the entire matrix by $a$. Its cross block is $\E_\mu(vq^\top)/a$. Its lower block may be increased to
\begin{equation*}
\left(\frac{D_{ij0}(1)}{n^{(i+j)/2}}\right)_{ij}+
 \eta\,\operatorname{diag}(i!e_i/d_i),
\end{equation*}
Indeed $\dd\mu/q_\eta=\dd\mu+\eta(L^n/I)\dd\sigma$. We have $|v_i|\le12$ by the extrema of the weights. This bounds the cross entries by $12\sqrt{A_j e_j^+/Q}/n^{j/2}$. Off the grid use $|v_i|\le1$ and add $6\epsilon\zeta/(1+\eta/\epsilon)$ times the identity to the upper block.

On a cell use $q_\eta(h)$. Let $\widehat v$ be the endpoint chord, $d_i'$ its component errors, and $B_i$ the larger endpoint absolute value plus $d_i'$. The entrywise error of the outer product is at most $B_i d_j'+B_jd_i'$. For positive $s_i$ dominate the error by the diagonal with entries $\sum_j(B_i d_j'+B_jd_i')s_i/s_j$, by pairwise completion of squares. The chord outer product is bounded by the chord of the endpoint outer products. Integrating the endpoint weights against $\dd\mu/a$ gives $y_E$ and $m_E-y_E$ by \eqref{massnorm}. Thus the matrix and scalar estimates use the same two coordinates on each cell. To make the normalization explicit, the mass factor in the weighted Schur test is
\begin{equation*}
 \frac1a\int q_\eta(t)\dd\mu(t)
 \le\sum_E m_E q_\eta(h_E)+\epsilon^2\zeta/\eta\qquad(\eta>0).
\end{equation*}
This follows by monotonicity on the grid and $q_\eta\le\epsilon/\eta$ below the grid. There is no additional division by $P$ in this expression. The proof uses no Parseval bound on the masses.

\subsection{Auxiliary marginal tests}
The gauge $(1-c)\|\cdot\|_K+c|\cdot|$ defines a convex body for $0\le c\le1$. Its cone measure for $c=3/(n+2)$ or $5/(n+4)$ has density proportional to $U_0^*$ or $U_0$ relative to $\mu$. Write
\begin{equation*}
b_j(n)=[n(n+1)]^{j/2}/\prod_{i=0}^{j-1}(n+i).
\end{equation*}
For the first exponential gauge law divided by $\sqrt{n+1}$ the covariance and fourth moment are $\E_\mu U_2^*XX^\top/\E_\mu U_0^*$ and $\E_\mu U_4^*X^{\otimes4}/(b_4(n)\E_\mu U_0^*)$. Use $U_2^*\le1$, $\E_\mu U_0^*>.9999$ and $\E_\mu(1-U_2^*)^2<.0055$. Apply Proposition~\ref{fourth}, undo the whitening and remove all terms with an identity factor. Cauchy on the remaining covariance corrections gives
\begin{equation*}
\|\operatorname{STF}\mathbb E_\mu U_4^*X^{\otimes4}\|
 \le c_4=b_4(n)(\sqrt{28.223n}+3A_2\cdot.0055)/.9999.
\end{equation*}
Pairing with $T_4$ gives the two-by-two Gram bound with diagonal entries $c_4^2\zeta,e_4$.

For the other law let $\xi$ be an independent direction distributed according to $\mu$. Averaging first over $X$, set
\begin{equation*}
\begin{adjustbox}{max width=.975\linewidth}$\displaystyle U=\E_\mu U_0,\quad C=\E_\mu U_2(X\cdot\xi)^2,\quad
 m_4=\E_\mu U_4(X\cdot\xi)^4,\quad M=\E_\mu(X\cdot\xi)^4,\quad D=C-1-.18(U-1).$\end{adjustbox}
\end{equation*}
As $U_4\le1$, $M\ge m_4$. Put $V=t(t^2-1)^2$, $\bar U_j=U_j-1-U_j'(1)(t^3-t)/2$. The tests on $[.75,2.36]$ in \fn{Dispersion.py} give
\begin{equation*}
0\le\bar U_0\le6.55V,\quad (U_2-1)^2\le1.51V,\quad
 -.008V-.0018(.838/t)^n V/.20\le\bar U_2-.18\bar U_0\le.31V .
\end{equation*}
The extra negative term is needed only below one, where $V/t<.20$ on this interval. Its integrated cost is at most $.0018$. Below $.75$ use $-3\le\bar U_0\le19$, $|\bar U_2-.18\bar U_0|\le9$, $|U_2-1|\le1$. The traceless part of $\E_\mu U_2 XX^\top$ has squared norm at most $A_2\E_\mu(U_2-1)^2$. Testing again against $\xi$ gives $\Var_\xi C\le A_2^2\E_\mu(U_2-1)^2/n^2$. With the fixed cutoff $.838e^{2/n}$ for $A_2$ and $\epsilon<.000062$, the resulting bounds are
\begin{equation*}
1-60/2^{18}\le U\le1.29,\quad 0\le C\le1.75,\quad
 -.00342\le\mathbb E_\xi D\le.0142,\quad \mathbb E_\xi D^2\le.0014.
\end{equation*}

Apply the moment matching argument in Section~\ref{angularcost} to the even marginal. The standardized fourth moment lies in $[9/5,6]$, the interval between the uniform and exponential values. Write $m_j'$ for the standardized moments of the matching law. The comparison gives
\begin{equation*}
m_4=b_4(n)m_4'C^2/U,\qquad \mathbb E_\mu U_j(X\cdot\xi)^j\le b_j(n)m_j'C^{j/2}/U^{j/2-1}.
\end{equation*}
Let $u=M-3$. After replacing the prefactor by $b_j(90)$ the upper estimates take the form
\begin{equation*}
a_0+a_1u+a_2u^2+a_3 D+a_4 D^2-g(M-m_4).
\end{equation*}
\begin{center}
\begin{tabular}{@{}rrrrrrr@{}}\toprule
$j$&$a_0$&$a_1$&$a_2$&$a_3$&$a_4$&$g$\\\midrule
6&19.75&16&4&$-40$&480&7\\
8&229&291&181&$-872$&6,800&85\\
10&4,750&9,420&7,850&$-30,880$&420,000&0\\\bottomrule
\end{tabular}
\end{center}
Use $q=b_4(90)m_4'C^2/U\le m_4\le M$. Minimizing the first three terms with the loss over $M\ge q$ gives the lower comparison
\begin{equation*}
a_0+g(q-3)-(a_1-g)^2/(4a_2)+a_2(q-3+(a_1-g)/(2a_2))_+^2 .
\end{equation*}
The polynomial tests of \fn{Plane.py} use $r/(1+r)$ to compactify the half-line. After averaging in $\xi$ replace the three constants by $20,233,4860$, respectively, add $.0014a_4$ and restore $b_j(n)/b_j(90)$. Write $M=3n/(n+2)+q_4(\xi)$ to use the previous Gram entries. The mean gap is at least $\E_\mu(1-U_4)$ since $\E_\xi(X\cdot\xi)^4\ge1$. The harmonic coefficients of $(X\cdot\xi)^j$ follow by taking a trace, $c_{kk}=1$ and $c_{jk}=j(j-1)c_{j-2,k}/((j-k)(1+(j+k-2)/n))$. Divide throughout by $a$.

\subsection{Nested spectral tails}
Use Section~\ref{kerneltail} for $k=10,12,14$ and denote the Schur bounds by $T_k^+$. In addition to the tangent and constant tests
\begin{equation*}
\sum_{j\ge k} w_j\le [dT_k^++(u-e^i d)\omega_k]/u^2,\qquad
 \sum_{j\ge k}w_j\le T_k^+/Q\quad (Q>0).
\end{equation*}
one has for any unit function $g$ and $\eta>0$,
\begin{equation*}
|\langle f,B_k^{1/2}g\rangle|^2\le
 \mathbb E_\mu q_\eta\int |B_k^{1/2}g|^2(f+\eta L^n/I)\,d\sigma
 \le\mathbb E_\mu q_\eta(T_k^++\eta\omega_k).
\end{equation*}
Thus the normalized sum is at most $(T_k^++\eta\omega_k)(\sum m_Eq_\eta(h)+\epsilon^2\zeta/\eta)$. The three inequalities concern nested tails, with the aggregate $w_{14}$ counted once in each sum. For ten use the corrected kernel, and for twelve and fourteen the positive majorant. Use the same 230 cylindrical strips as before, changing $17/(n-18)$ to $(k+1)/(n-k-2)$ for the last two. On $R>2.30$ use the cone marginal of order $k$ above $h=1.5$ and the moment of order 24 on $l_0\le h<1.5$, where $q^2>2.30^2-1.5^2$. Below $l_0$ use the cylindrical volume. This estimates every even degree.

\subsection{The determinant and the common support variables}\label{jacjoint}
The matched peak cone comparison of Section~\ref{supportexcess} with the exact ball ratio gives
\begin{equation*}
H^2\le Z=\frac{n^2}{2(n+1)}\left(\frac{\kappa_n}{\kappa_{n-1}}\right)^2 e^{3P/(n-1)} .
\end{equation*}
With $F=\min(1,z^4)(H-z)$ put $t_0=n\av F/a$, $s_0=n\av{F^2}/a$. Weight $W$ by $(1-1/\ell_j)^2$ and the last term by one to obtain $S_0$. As before,
\begin{equation*}
 s_0\ge Qt_0^2/n+(t_0-G_0)_+^2/(nS_0),\qquad
 G_0\ge t_0 b(s_0/t_0),\qquad b(u)=u/(Z-(1+u)^2).
\end{equation*}
Use the closed Schur complement at zero and tangents at $0,.02,\ldots,.48$. Check the coordinate bounds by $s_0\le(Z-1)G_0$ and $t_0\le G_0+\sqrt{nWs_0}$.

Put $D=\nabla^2_S z$, $Q'=D_4+\alpha D_6$, $R'=D-Q'$ for $\alpha=0,.2,.4,.6,.8$, where
\begin{equation*}
D_j=\frac{r_j d_j}{n^{j/2}(j-2)!}
 \left(\Pi T_j[\theta^{j-2}]\Pi-\frac{T_j[\theta^j]}{j-1}\Pi\right),\quad
 \Pi=\mathrm{Id}-\theta\theta^\top .
\end{equation*}
Bochner polarization gives the multiplier $1-(n-2)/\ell_j$ on $w_j$ for quadratic traces. For cubic and quartic traces expand each projection as the identity minus the radial outer product. Each pairing of $2m$ spherical coordinates has weight $1/d_m$. Orders above twelve disappear in $\tr(Q'^2R')$. Pass from finite harmonic sums by $L^2$ convergence of the Hessian. A second calculation in \fn{TraceCheck.py} uses formal vectors $u_i$ with $u_i\cdot u_i=0$ to suppress internal traces. With $x_i=u_i\cdot\theta$ and $v_i=\Pi u_i$, a factor up to its scalar prefactor is
\begin{equation*}
x_i^{j-2}v_i v_i^\top-\frac{x_i^j}{j-1}\Pi .
\end{equation*}
Multiply the selected outer products cyclically using $v_i\cdot v_k=u_i\cdot u_k-x_ix_k$. With no such product the trace is $n-1$. Pair the first remaining coordinate with each other color recursively. All $26\cdot32=832$ trace polynomials agree over the rationals.

Let $U(x)=-\log(1-x)-x$, $\eta=(1+\epsilon)^{-1}$. Diagonalize $Q'$ and $D$ separately. For paired eigenvalues $q,u$ with $r=u-q$, each of the 33 rows tested by \fn{Fresh.py} gives
\begin{equation*}
U(\eta\min(u,1))\le Xq^2+Yr^2+2Bqr+Cq^4+F_3q^3+J_3q^2r .
\end{equation*}
The squared overlaps of the two orthonormal bases form a doubly stochastic matrix, converting the polynomial to traces without commutativity. Denote its integral divided by $a$ by $\mathcal B$. The coefficient $Y$ is positive. To verify the polynomial set $g=F_3-J_3$, $h=Y-B$, $j=X+Y-2B-g^2/(4C)$ and check $C,j>0$. Subtract $C(q^2+gq/(2C)+vu)^2+bu^2$. The remaining form in $u,q$ has matrix
\begin{equation*}
\begin{pmatrix}
 Y-b-Cv^2&-h-gv/2\\
 -h-gv/2&j+(J_3-2Cv)u
 \end{pmatrix}.
\end{equation*}
Taking $v=J_3/(2C)$ gives a global lower bound with $b=Y-Cv^2-(h+gv/2)^2/j>0$ for use outside $[-10,10]$. Inside it take an interval upper bound for $U(\eta\min(u,1))/u^2$ using the right endpoint below one and the left above one, with the limiting value at zero. The leading minor and determinant are tested throughout each interval for the proposed $v$.

For each row choose $p_0\ge4$ in tenths with $p_0 U(\eta)>1+\eta^2/(1-\eta)$ and $(p_0-2)U(\eta)\ge\eta^2$. Set $w=\min(1,z^{p_0})$. We claim
\begin{equation*}
w U\left(\frac{\min(u/z,1)}{1+\epsilon z}\right)\le U(\eta\min(u,1)),\qquad
 \langle w\rangle\ge B_*=1-p_0\sqrt{P V_{\max}}/(2n)>0 .
\end{equation*}
For $z\ge1$ the first claim follows by monotonicity on each side of zero. For $z<1$ put $s=(1+\epsilon z)^{-1}$. At $u<0$ use that $U(x)/x^2$ increases and $z^{p_0-2}(s/\eta)^2\le1$. At $u>0$ the ratio is largest at $u=z$, since $R(x)=xU'(x)/U(x)$ increases on $(0,1)$ by the integral for $1/R(x)=\int_0^1v(1-x)/(1-vx)\dd v$. At $u=z$ the logarithmic derivative of the ratio in $z$ is
\begin{equation*}
 p_0-s^2/U(s)-R(\eta z)\ge
 p_0-\eta^2/U(\eta)-\eta^2/((1-\eta)U(\eta))>0.
\end{equation*}
The ratio equals one at $z=1$. The lower bound for the mean uses the negative deviation of $z$ and the initial upper bound $V_{\max}$ for $V_0$. Put $\xi=1-\eta$ and $c_*=.8\xi^2/[2(1+\xi(\sqrt Z-.5))]$. The function $\xi u-c_*u^2$ increases on $[0,\sqrt Z-.5]$ and $w(H-z)\le F$, so the same $t_0,s_0$ serve all rows. By Section~\ref{supportexcess},
\begin{equation*}
\frac pa\le
 \frac{\mathcal B+(G_0+(p_0+2)V_0)/n+\xi t_0-c_*s_0}{B_*}
 +V_0\left[\left(\frac{p_0}{n B_*}\right)^2+\frac4n\right].
\end{equation*}
The additional $2V_0/n$ accounts for the square in the logarithm of the support term. The final $4V_0/n$ comes from the logarithm of $\av{z^{-2}}$. Apply the integral inequality first to the limit body, before using its harmonic constraints.

\subsection{A one-sided estimate and caps}\label{caps}
Assume $Q>0$ and $p/a\le u<1.6$. Put $\Omega=\sqrt{.038P}/n$, $Y'=(z-1)/\Omega$, $\lambda=.9$, $m_0=1-\lambda\Omega$, $Z'=(z_4+\alpha z_6)/\Omega$. For $B=\tau(h+Z')^2$ with $\tau\ge0$,
\begin{equation*}
\begin{gathered}
(Y'+\lambda)_+^2\ge 2(Y'+\lambda)B-B^2,\\
\frac{n^2}a\langle(m_0-z)_+^2\rangle\le V_0+.038\lambda^2 P\zeta-u_+ ,
 \quad u_+=.038P\zeta\langle(Y'+\lambda)_+^2\rangle.
\end{gathered}
\end{equation*}
Integrate the first inequality with multiplier $.038P/a$. Constants therefore use $P\zeta$ and contractions already divided by $a$ use $P$. The product $Y'Z'^2$ involves degrees at most twelve in its first factor. Check $u_+\le V_{\max}+.038P/Q<10$ and bound the right side of the second inequality by $v_-$.

Since $p=n\log c+(n/2)\log\av{z^{-2}}+a+\delta$, we have $c\le c_+=\exp((u-1)Q/n)$ for $u<1$ and use $P$ in place of $Q$ otherwise. A direction within distance $d<\pi/2$ of $E_r=\{t\ge r\}$ has $h_K\ge r\cos d$, hence $z\le c_+/(r\cos d)$. Put $s=\log(rm_0/c_+)>0$. If $\sigma(E_r)$ is at least the measure $C(b)$ of a cap of angular radius $b$, spherical isoperimetry gives
\begin{equation*}
\frac{Pv_-}{n^2m_0^2}\ge
 (1-e^{-s})^2 C(b)+
 \sum_{i\ge1}(1-e^{-s}\sec(i/1000))_+^2
 [C(b+i/1000)-C(b+(i-1)/1000)] .
\end{equation*}
Stop at $b+i/1000\le1.570$. This is layer integration of a decreasing step function of the distance. No separate comparison of individual annuli is needed. Strict violation implies $\sigma(E_r)<C(b)$. The angles in \fn{Iso.py} are proposals checked by the sine-power recurrence. Use one for the bound if no angle succeeds. For upper bounds $c_i$ on the radial grid ending at $2.29$, layer integration gives
\begin{equation*}
\mu(E_{r_i})\le L^{-n}\left[r_i^{n-1}c_i+\sum_{j\ge i}c_j(r_{j+1}^{n-1}-r_j^{n-1})\right].
\end{equation*}
Multiply by $\zeta$ to bound the suffix mass in \eqref{massnorm}. Recompute the volume estimate only after obtaining $u$ and $v_-$ from the preceding tests. No estimate uses the improved bound as its own premise.

\subsection{Verification of the joint comparison}
\begin{test}\label{jointresult}
For $90\le n\le115$, the geometric constraints imply a strict upper bound less than one in \eqref{jointscore} on every interval in the next table.
\end{test}
\begin{proof}
Use supplement G. Scale each scalar coordinate by its proved absolute bound, so the residual in \eqref{residual} costs the sum of the absolute coefficients. The first calculation takes the numerical multipliers of Clarabel \cite{clarabel}, clips negative eigenvalues and forms square-root factors. It treats the resulting floating-point factors as dyadic rationals and recomputes the pairings using 272-bit ball arithmetic \cite{Arb}. The second reads the triangular coordinates directly, dividing the off-diagonal entries by $\sqrt2$. It adds $(1+\max_i|z_i|)2^{-50}$ to the diagonal of each proposed block and proves positivity of all pivots by 320-bit interval elimination. The diagonal change is included in the residual. The second calculation discards the proposed multipliers of all box faces. It tests 334,020 scalar and matrix blocks. The two calculations share the geometric equations and coefficient generation.

The table lists the right endpoint, number of intervals, number of multiplier vectors, and counts by last step (volume, transport, cap). The last columns give a worst interval and the outward bound there. Start with $0<a\le.020$ without a reciprocal mass variable. Check consecutive endpoints for equality and the final endpoint against $a_n$.
\begin{center}\small
\begin{tabular}{@{}rrrrrrrlr@{}}\toprule
$n$&End&Intervals&Vectors&Vol.&Tr.&Cap&$[Q,P]$&Bound\\\midrule
90 & 15.206 & 15 & 46 & 1 & 3 & 11 & $[13.000,14.000]$ & 0.992830871\\
91 & 15.390 & 15 & 43 & 2 & 3 & 10 & $[15.000,15.390]$ & 0.998232641\\
92 & 15.574 & 12 & 35 & 2 & 1 & 9 & $[12.000,13.500]$ & 0.995317563\\
93 & 15.758 & 12 & 33 & 2 & 2 & 8 & $[12.000,13.500]$ & 0.989765364\\
94 & 15.942 & 12 & 31 & 3 & 2 & 7 & $[0.250,1.000]$ & 0.985498361\\
95 & 16.126 & 11 & 25 & 4 & 2 & 5 & $[0.020,0.250]$ & 0.990781553\\
96 & 16.310 & 11 & 25 & 4 & 2 & 5 & $[12.000,14.000]$ & 0.974932213\\
97 & 16.495 & 11 & 24 & 5 & 1 & 5 & $[14.000,16.000]$ & 0.994724025\\
98 & 16.679 & 11 & 21 & 6 & 1 & 4 & $[10.000,12.000]$ & 0.999204690\\
99 & 16.863 & 11 & 17 & 7 & 2 & 2 & $[1.000,3.000]$ & 0.985953059\\
100 & 17.048 & 8 & 16 & 4 & 1 & 3 & $[0.300,2.500]$ & 0.987994496\\
101 & 17.232 & 8 & 16 & 4 & 1 & 3 & $[14.500,17.232]$ & 0.975991630\\
102 & 17.417 & 8 & 14 & 4 & 2 & 2 & $[8.500,11.500]$ & 0.998806364\\
103 & 17.601 & 9 & 14 & 6 & 1 & 2 & $[11.500,14.500]$ & 0.991033918\\
104 & 17.786 & 9 & 11 & 8 & 0 & 1 & $[8.500,11.500]$ & 0.989874255\\
105 & 17.971 & 9 & 9 & 9 & 0 & 0 & $[5.500,8.500]$ & 0.979516237\\
106 & 18.155 & 7 & 13 & 4 & 1 & 2 & $[11.500,15.500]$ & 0.969450426\\
107 & 18.340 & 7 & 10 & 5 & 1 & 1 & $[11.500,15.500]$ & 0.996434749\\
108 & 18.525 & 7 & 7 & 7 & 0 & 0 & $[7.500,11.500]$ & 0.990170645\\
109 & 18.710 & 7 & 7 & 7 & 0 & 0 & $[11.500,15.500]$ & 0.974612386\\
110 & 18.895 & 7 & 7 & 7 & 0 & 0 & $[11.500,15.500]$ & 0.961767807\\
111 & 19.080 & 7 & 7 & 7 & 0 & 0 & $[11.500,15.500]$ & 0.942812218\\
112 & 19.264 & 7 & 7 & 7 & 0 & 0 & $[11.500,15.500]$ & 0.924935125\\
113 & 19.449 & 7 & 7 & 7 & 0 & 0 & $[11.500,15.500]$ & 0.907892241\\
114 & 19.634 & 7 & 7 & 7 & 0 & 0 & $[11.500,15.500]$ & 0.890311129\\
115 & 19.820 & 7 & 7 & 7 & 0 & 0 & $[11.500,15.500]$ & 0.873869129\\
\bottomrule\end{tabular}
\end{center}
Of 242 intervals, 136 finish at the volume estimate and 26 at the transport estimate. Of the remaining 80, 31 also use the intermediate transport calculation. The total number of vectors is 459.

For instance, in dimension 98 on $[10,12]$ the first estimate gives $p/a\le.706916924$. The common loss gives $\Delta/a\le.682965926$, yielding a score below $.999204690$ using the certified rates. In dimension 90 on $[6.5,7.75]$ the first two bounds are $.784539738$ and $.767075355$. Use $v_-=.008109117$ with $c_+$ from the first bound. The radial restriction gives $p/a\le.608272425$ and a score below $.895713271$. All comparisons are made with outward enclosures before passing bounds to subsequent steps.
\end{proof}

\section{Completion of the proof and verification guide}\label{reproduce}
\begin{proof}[Proof of Theorem~\ref{mainthm}]
Sections~\ref{local3}--\ref{end3} prove the assertion in dimension three and Section~\ref{records} proves it in dimensions four and five, with the finite tests of Section~\ref{verification}.

For $6\le n\le89$ suppose that the solution is not an ellipsoid. Neither of the images in Lemma~\ref{positions} can then be a ball. Their common invariant is $C$. The maximum defining the balanced image orders the two products as in \eqref{handoff}. Finite tests \ref{sixfifteen}, \ref{to25}, \ref{tomid} and \ref{to89} exhaust the resulting parameter sets in the four consecutive ranges $6$--$15$, $16$--$25$, $26$--$38$ and $39$--$89$. This is impossible.

For $n\ge90$ the same supposition gives $a>0$. Take the maximizing position of Section~\ref{interior}. If $90\le n\le115$, the interval containing $a$ in Finite test~\ref{jointresult} contradicts \eqref{jointscore}. For $n\ge116$ the point $(a/n,H_f/a)$ belongs to the cover of Finite test~\ref{hiresult}. The resulting upper bound contradicts Section~\ref{transportimprove} or Proposition~\ref{psicriterion}, as appropriate. Thus $a=0$. The equality case of the second-moment comparison following \eqref{deficits} shows that the whitened body is a ball. Reversing the linear change of coordinates gives a centered ellipsoid. Conversely every such ellipsoid satisfies \eqref{main} by the linear transformation formula of Section~\ref{positions-sec}.
\end{proof}

\subsection{The electronic supplement}
The supplement contains the coefficients, the finite covers and the programs for verifying them. The table identifies the inputs by part. The manifest \fn{Volumes.sha256} specifies their digests.
\begin{center}\small
\begin{tabular}{@{}cll@{}}\toprule
Part&Data&Dimensions\\\midrule
A&Local estimates and direct tests&3--5\\
B&Two positions and polar volumes&6--25 and $n\ge124$\\
C&Moment tests and direct comparison&26--89 and 118--123\\
D&Spectral records for C&44--65\\
E&Spectral records for C&66--89\\
F&Refined radial comparison&116--117\\
G&Joint matrix comparison&90--115\\\bottomrule
\end{tabular}
\end{center}

The companion file \fn{Index.md} lists the archive paths and the correspondence between the mathematical tests and the input tables. The separate file \fn{audit/entropy.py} supplies the sharpened scalar estimate of Section~\ref{transport}. Each part is used only for the estimates assigned to it here.

\piece{Verification and regeneration}
With all seven volumes present, \fn{bash verify.sh check} checks the file digests and extracts the data into a fresh directory. It runs the tests in A, checks the tables in B and C, reconstructs the spectral index and its covers, and runs the interval and matrix verifiers in F and G. It also tests the auxiliary bounds in the directory \fn{audit}. The command \fn{bash verify.sh rebuild} additionally regenerates the tables in B, C and F and repeats the spectral tests through dimension 89. All scripts require assertions to be enabled. An undecided sign cannot certify a strict inequality.

The sign of the transport term in \eqref{trsign} matters. With the convention of \eqref{cleared}, $+\tau ck d^2$ contributes $-\tau ck/70^2$ to $A_0$. The program \fn{audit/transport_sign.py} installs this convention in the extracted primary verifiers for dimensions 42 and 43 before either mode checks the two representations. The input archives are unchanged. The script \fn{audit/identity.py} compares the arithmetic expressions in the local tests with \eqref{cleared} as polynomial identities, treating the geometric bounds as symbolic inputs.

\piece{A separate rational check}
The command \fn{python -B rational.py} takes the tabulated upper ratios as input. It checks the parity comparison of Section~\ref{slices} in dimensions 90--164 and the upper scores and coverage of $242+3{,}918+288+38=4{,}486$ intervals and cells for $n\ge90$. The score calculation integrates the geometric expansion of $1/(1+x)$ through degree sixteen to bound $\log(1+x)$ from above. For the entropy endpoint \eqref{finiteentropy}, it reduces logarithms to $[1,2]$ and bounds the tail of the series for $2\operatorname{arctanh}((x-1)/(x+1))$ geometrically. It evaluates the half-integral gamma factors by recurrence.

The two matrix calculations of Section~\ref{jointfinish} check positivity in different representations but use the same coefficient formulas. The derivation of those formulas and of the other geometric constraints is part of the mathematical proof.

\section*{Acknowledgments}
I am deeply grateful to Professor Dacheng Tao for hosting me at Nanyang Technological University and for giving me the freedom to pursue my own research interests. His kindness and generosity have made my time in Singapore especially happy and rewarding. I also thank ChatGPT for the many stimulating conversations that made working on this problem such a pleasure.

\section*{AI Disclosure}
I used GPT Astra 6.3 (Extra High) to discuss ideas, to assist with mathematical derivations (particularly in developing techniques for quantitative estimates), and to help with the writing of this paper. I have carefully checked all the proofs, with particular attention to those parts developed with substantial AI assistance. I take full responsibility for the correctness of this paper as a whole.

\bibliographystyle{amsalpha}
\bibliography{references}
\end{document}